\documentclass{mcom-l}

\usepackage{graphicx}
\usepackage{enumitem}
\usepackage{bbm}
\usepackage{amssymb}
\usepackage{booktabs}
\usepackage[scr=dutchcal]{mathalpha}
\usepackage{multirow}
\usepackage{siunitx}
\usepackage{adjustbox}

\usepackage{aliascnt}
\usepackage[hidelinks]{hyperref}
\usepackage{xr-hyper}
\usepackage[sort&compress,nameinlink,capitalise,noabbrev]{cleveref}

\newcommand{\R}{\mathbb R}
\newcommand{\C}{\mathbb C}

\newcommand{\N}{\mathbb N}

\newcommand{\LL}{\mathcal L}

\newcommand{\KK}{\mathcal K}

\DeclareMathOperator{\Ls}{L}
\DeclareMathOperator{\LLs}{\mathbf L}

\DeclareMathOperator{\Hs}{H}
\DeclareMathOperator{\HHs}{\mathbf H}

\DeclareMathOperator{\CCs}{\mathbf C}

\newcommand{\paren}[1]{\left({#1}\right)}
\newcommand{\norm}[1]{\left\lVert{#1}\right\rVert}

\newcommand{\abs}[1]{\left\vert{#1}\right\vert}

\newcommand{\inprod}[2]{\left\langle{#1}, {#2}\right\rangle}

\newcommand{\vertiii}[1]{{\left\vert\kern-0.25ex\left\vert\kern-0.25ex\left\vert #1 
    \right\vert\kern-0.25ex\right\vert\kern-0.25ex\right\vert}}
    
\newcommand{\bm}[1]{\boldsymbol{#1}}

\newcommand{\curlt}{\textbf{\textup{curl}}}

\newcommand{\gm}{\gamma}
\newcommand{\Gm}{\Gamma}
\newcommand{\om}{\omega}
\newcommand{\Om}{\Omega}

\newcommand{\xb}{\bm{x}}
\newcommand{\yb}{\bm{y}}

\newcommand{\eb}{\bm{e}}

\newcommand{\vb}{\bm{v}}
\newcommand{\ub}{\bm{u}}
\newcommand{\wb}{\bm{w}}

\newcommand{\tv}{\textbf{t}}

\newcommand{\ds}{\,\mathrm{d}s}

\newcommand{\q}{\quad}
\newcommand{\qq}{\qquad}
\newcommand{\qqq}{\qquad\quad}

\theoremstyle{plain}
\newtheorem{theorem}{Theorem}[section]

\newaliascnt{lemma}{theorem}
\newtheorem{lemma}[lemma]{Lemma}
\aliascntresetthe{lemma}

\newaliascnt{proposition}{theorem}

\aliascntresetthe{proposition}

\newaliascnt{corollary}{theorem}
\newtheorem{corollary}[corollary]{Corollary}
\aliascntresetthe{corollary}

\theoremstyle{definition}
\newaliascnt{definition}{theorem}
\newtheorem{definition}[definition]{Definition}
\aliascntresetthe{definition}

\newaliascnt{example}{theorem}
\newtheorem{example}[example]{Example}
\aliascntresetthe{example}

\newaliascnt{xca}{theorem}

\aliascntresetthe{xca}

\theoremstyle{remark}
\newaliascnt{remark}{theorem}
\newtheorem{remark}[remark]{Remark}
\aliascntresetthe{remark}

\newcommand*{\DeclareReferenceNames}[3]{%
  \crefname{#1}{#2}{#3}%
  \Crefname{#1}{#2}{#3}%
}
\DeclareReferenceNames{theorem}{Theorem}{Theorems}
\DeclareReferenceNames{lemma}{Lemma}{Lemmas}
\DeclareReferenceNames{proposition}{Proposition}{Propositions}
\DeclareReferenceNames{corollary}{Corollary}{Corollaries}
\DeclareReferenceNames{definition}{Definition}{Definitions}
\DeclareReferenceNames{example}{Example}{Examples}
\DeclareReferenceNames{xca}{Exercise}{Exercises}
\DeclareReferenceNames{remark}{Remark}{Remarks}

\numberwithin{equation}{section}
\allowdisplaybreaks

\makeatletter
\newcommand{\assumption@name}{}
\theoremstyle{plain}
\newtheorem{assumptionblock}{Assumption}
\renewcommand{\theassumptionblock}{\assumption@name}

\newcounter{assumptionfamily}
\newenvironment{assumption}[2][]{%
  \def\assumption@name{#2}%
  \def\assumption@title{#1}%
  \addtocounter{assumptionblock}{9}%
  \ifcsname assumption@family@#2\endcsname\else
    \expandafter\xdef\csname assumption@family@#2\endcsname
      {\number\numexpr\value{assumptionblock}+1\relax}%
  \fi
  \setcounter{assumptionfamily}{\csname assumption@family@#2\endcsname}%
  \ifx\assumption@title\@empty
    \assumptionblock
  \else
    \assumptionblock[#1]%
  \fi
}{%
  \endassumptionblock
}

\newlist{assumptionitems}{enumerate}{1}
\setlist[assumptionitems,1]{%
  label=\normalfont\assumption@name.\arabic*,
  ref=\assumption@name.\arabic*,
  labelindent=\parindent,
  leftmargin=*,
  labelsep=0.75em,
  align=left,
  itemsep=0.35\baselineskip,
  topsep=0.35\baselineskip,
  before={%
    \ifcsname assumption@last@\assumption@name\endcsname
      \setcounter{assumptionitemsi}{%
        \csname assumption@last@\assumption@name\endcsname}%
    \else
      \setcounter{assumptionitemsi}{0}%
    \fi
  },
  after={%
    \global\expandafter\xdef
      \csname assumption@last@\assumption@name\endcsname
      {\number\value{assumptionitemsi}}%
  }%
}

\DeclareReferenceNames{assumptionblock}{Assumption}{Assumptions}
\crefalias{assumptionitemsi}{assumptionblock}

\newcounter{proofseries}
\newcounter{proofpart}[proofseries]
\renewcommand{\theproofpart}{\alph{proofpart}}

\newlength{\proofpartlabelsep}
\newcommand{\proofpart@label}[1]{%
  \refstepcounter{proofpart}%
  \ifx\relax#1\relax\else\label{#1}\fi
  {\normalfont(\theproofpart)}\hspace{\proofpartlabelsep}%
}
\newcommand{\firstproofpart}[1][\relax]{%
  \stepcounter{proofseries}%
  \proofpart@label{#1}%
}
\newcommand{\nextproofpart}[1][\relax]{%
  \par\smallskip\noindent\hspace*{\parindent}%
  \proofpart@label{#1}%
}

\DeclareReferenceNames{proofpart}{Part}{Parts}
\creflabelformat{proofpart}{(#2#1#3)}

\newcounter{lvcrefphase}
\DeclareReferenceNames{appendix}{Appendix}{Appendices}
\DeclareReferenceNames{subappendix}{Appendix}{Appendices}
\DeclareReferenceNames{subsubappendix}{Appendix}{Appendices}
\AddToHook{cmd/appendix/after}{%
  \setcounter{lvcrefphase}{1}%
  \crefalias{section}{appendix}%
  \crefalias{subsection}{subappendix}%
  \crefalias{subsubsection}{subsubappendix}%
}
\let\lvc@original@cref@resetby\cref@resetby
\def\cref@resetby#1#2{%
  \cref@ifstreq{#1}{assumptionitemsi}{%
    \def#2{assumptionfamily}%
  }{%
    \cref@ifstreq{#1}{proofpart}{%
      \def#2{proofseries}%
    }{%
      \cref@ifstreq{#1}{section}{%
        \def#2{lvcrefphase}%
      }{%
        \lvc@original@cref@resetby{#1}{#2}%
      }%
    }%
  }%
}
\newif\iflvc@instatement
\AddToHook{env/theorem/begin}{\lvc@instatementtrue}
\AddToHook{env/lemma/begin}{\lvc@instatementtrue}
\AddToHook{env/proposition/begin}{\lvc@instatementtrue}
\AddToHook{env/corollary/begin}{\lvc@instatementtrue}
\AddToHook{env/definition/begin}{\lvc@instatementtrue}
\AddToHook{env/example/begin}{\lvc@instatementtrue}
\AddToHook{env/xca/begin}{\lvc@instatementtrue}
\AddToHook{env/remark/begin}{\lvc@instatementtrue}
\let\lvc@previous@cref@resetby\cref@resetby
\def\cref@resetby#1#2{%
  \cref@ifstreq{#1}{enumi}{%
    \iflvc@instatement
      \def#2{theorem}%
    \else
      \lvc@previous@cref@resetby{#1}{#2}%
    \fi
  }{\lvc@previous@cref@resetby{#1}{#2}}%
}
\makeatother

\creflabelformat{equation}{#2(#1)#3}
\AtBeginDocument{%
}

\begin{document}


\title[GMRES for preconditioned weakly T-coercive equations]{Convergence of GMRES for preconditioned weakly T-coercive operator equations with an application to operator preconditioning}


\author{Huy Q. Nguyen}
\address{IDLab, Department of Information Technology, Ghent University -- imec, 9000 Ghent, Belgium; and Faculty of Mathematics and Informatics, Hanoi University of Science and Technology, 11657 Hanoi, Vietnam}
\curraddr{}
\email{quanghuy.nguyen@ugent.be}
\thanks{}

\author{Kristof Cools}
\address{IDLab, Department of Information Technology, Ghent University -- imec, 9000 Ghent, Belgium}
\curraddr{}
\email{kristof.cools@ugent.be}
\thanks{}

\author{Chien V. Le}
\address{IDLab, Department of Information Technology, Ghent University -- imec, 9000 Ghent, Belgium}
\curraddr{}
\email{vanchien.le@ugent.be}
\thanks{}
 


\date{}

\dedicatory{}

\thanks{This work was supported by the European Research Council (ERC) under the European Union's Horizon 2020 Research and Innovation Program under Grant 101001847.}

\begin{abstract}
This work derives convergence estimates for GMRES applied to the preconditioned weakly $T$-coercive operator equation and its discretization. Under appropriate assumptions, the squared preconditioned operator is an invertible compact perturbation of a coercive operator, leading to a 2-step Q-linear or 2-step Q-superlinear convergence estimate for GMRES applied to the preconditioned problem. At the discrete level, a mesh-independent convergence estimate follows when a relevant coercive operator has the linear reduction factor uniformly bounded below one, the squared preconditioned operator has a uniformly bounded inverse, and approximation numbers of the corresponding perturbation decay uniformly to 0. The resulting estimate gives a mesh-independent bound for weighted GMRES, while the corresponding bound for Euclidean GMRES depends on the Euclidean condition number of the Gram matrix of a chosen basis. The theory and its assumptions are then specialized to operator preconditioning. We analyze a canonical preconditioner for the system arising from the Maxwell source problem in a bounded Lipschitz polyhedron and two variants of the Calder{\' o}n preconditioner, with positive and purely imaginary wavenumbers, for that arising from the electric field integral equation on a closed polyhedral surface. Our estimates complement the known uniform bound on the spectral condition number of the preconditioned matrix. Numerical experiments illustrate the predicted convergence behavior under mesh refinement.
\end{abstract}

\maketitle

\section{Introduction}
\label{sec: Introduction}

A wide range of boundary value problems and boundary integral equations give rise to non-coercive operators \cite{Hiptmair2002, BHVS2003, Ciarlet2012, CC2013, CJ2025}, motivating the use of $T$-coercivity \cite{Ciarlet2012} and its weak variants \cite{BCS2002, BACC2018, Halla2021}. Let $V$ be a complex separable Hilbert space and $V^\prime$ be its anti-dual space. Following the notation of \Cref{subsec: Notation}, we consider $A\in \LL\paren{V, V^\prime}$ that is weakly $T$-coercive in the sense that
\begin{equation}
    \label{eq: weakly T coercive}
    T^{\, t} A = B - K,
\end{equation}
where $T\in \LL\paren{V}$ is an isomorphism, $T^{\, t}\in \LL\paren{V^\prime}$ is its (Banach) adjoint, $B\in \LL\paren{V, V^\prime}$ is coercive, and $K\in \LL\paren{V, V^\prime}$ is compact. In other words, $A$ satisfies the generalized G{\aa}rding inequality
\begin{equation}
    \label{eq: generalized garding inequality}
    \abs{\inprod{A v}{Tv}_{V^\prime, V} + \inprod{K v}{v}_{V^\prime, V}} = \abs{\inprod{B v}{v}_{V^\prime, V}}\ge c\norm{v}^2_V \qqq \forall v\in V,
\end{equation}
and hence is a Fredholm operator of index 0 \cite[Thm.~4]{BH2003}. Due to \cite[Thms.~4.3 and 4.5]{ACE2022}, \eqref{eq: generalized garding inequality} is equivalent to the existence of a compact $K^\dagger\in \LL\paren{V, V^\prime}$, possibly different from $K$, such that
$$
\abs{\inprod{A v}{Tv}_{V^\prime, V}} + \abs{\inprod{K^\dagger v}{v}_{V^\prime, V}} \ge c\norm{v}^2_V \qqq \forall v\in V.
$$
Given an isomorphism $P\in \LL\paren{V^\prime, V}$ and $b\in V^\prime$, we aim to establish convergence estimates for GMRES \cite{SC1986, EE2001} applied to the problem
\begin{equation}
    \label{eq: problem statement}
    PAu=Pb
\end{equation}
and its discretization, particularly those that are mesh-independent.

\subsection*{Relevant literature}
\label{subsec: Relevant literature}

Operator preconditioning provides a systematic way to construct preconditioners from operators acting between suitable spaces. Early works focused on boundary integral equations \cite{SW1998, CN2000}. Hiptmair \cite{Hiptmair2006} later established an abstract framework in which uniform boundedness and uniform inf-sup stability of relevant sesquilinear forms, including the duality pairing, yield a uniform bound on the spectral condition number of the preconditioned matrix. The approach was subsequently applied to problems on open curves \cite{HJU2014}, pseudo-differential boundary problems \cite{GSU2021}, problems with operators of negative and positive order \cite{SV2020, SV2020b}, and a combined field integral equation \cite{LC2024B}. An important instance is Calder{\' o}n preconditioning, whose application to a discretization of the electric field integral equation (EFIE) was rigorously analyzed by Christiansen and N{\' e}d{\' e}lec \cite{CN2002}. Under suitable assumptions, they showed that for any fixed iteration, the discrete Krylov space and the corresponding iterate converge to their continuous counterparts under mesh refinement. This, however, does not by itself yield mesh-independent convergence estimates. Further developments include the multiplicative \cite{ACB+2008}, the fast \cite{EJ2019}, and the accelerated \cite{KBH+2022} Calder{\' o}n preconditioning. Nevertheless, a uniformly bounded spectral condition number alone does not guarantee mesh-independent convergence estimates for either weighted \cite{MS2026} or Euclidean \cite{GPS1996, ZOE2003} GMRES applied to the preconditioned system.

Several approaches have been developed to establish convergence estimates for GMRES. For a diagonalizable matrix, a classical bound involves the optimal value of the polynomial min-max approximation problem over the spectrum and the Euclidean condition number of an eigenmatrix \cite{SC1986}. Another direction relies on Elman's bound when the numerical range excludes the origin \cite{EES1983}. In the context of operator preconditioning, Escapil-Inchausp{\' e} and Jerez-Hanckes \cite{EJ2021} derived a mesh-independent convergence estimate for restarted weighted GMRES applied to the preconditioned system when numerical ranges of the preconditioned matrix and its inverse are uniformly separated from the origin. More recently, \cite{Embree2025, HC2026} extended Elman's bound to cases where the numerical range contains the origin. However, these approaches do not apply directly, as it remains unclear whether the required assumptions or any suitable alternatives hold. A different way exploits compact perturbations. Moret \cite{Moret1997} established a Q-superlinear convergence estimate for GMRES applied to second-kind operator equations. Based on this, Axelsson et al. \cite{AKM2018, AKM2023} derived mesh-independent convergence estimates for weighted GMRES applied to preconditioned systems arising from problems with non-coercive underlying operators, including applications to Helmholtz problems. Related results for operator preconditioning were obtained in \cite{EJ2021}. Extending \cite{Moret1997}, Blechta \cite{Blechta2021} proved a Q-linear or Q-superlinear convergence estimate for GMRES applied to operator equations whose underlying operators are invertible compact perturbations of isomorphisms having linear reduction factors smaller than one. This is particularly relevant to our setting, as weak $T$-coercivity makes the preconditioned operator an isomorphism up to a compact perturbation. However, this property alone does not ensure that the relevant linear reduction factor is smaller than one.

\subsection*{Contributions and outline} 
\label{subsec: Contributions and outline}

To apply Blechta's result, we turn to the squared preconditioned operator and determine sufficient conditions under which it is an invertible compact perturbation of a coercive operator, as coercivity guarantees the linear reduction factor smaller than one. Under suitable assumptions, \Cref{theo: gmres convergence continuous level} provides a 2-step Q-linear or 2-step Q-superlinear convergence estimate for GMRES applied to the preconditioned problem, without solving the corresponding squared problem. In particular, Problem \eqref{eq: problem statement} need not be an operator equation of the second kind. A closely related idea appeared in \cite{SS2008}, where a non-coercive operator was shown to have a coercive square.

The analysis then proceeds to the discrete level. Following \cite{Chaaban2025}, we obtain the well-posedness of the discrete problem. A main ingredient is uniform weak $T_h$-coercivity, which follows from the compatibility between $T$ and $T_h$ \cite{Halla2021}. Applying Blechta's result at each mesh level then yields explicit convergence estimates at even iterations, which are not yet mesh-independent. To establish such results, we show that the discrete coercive operator has the linear reduction factor uniformly bounded below one, the squared preconditioned discrete operator has a uniformly bounded inverse, and approximation numbers of the corresponding perturbation decay uniformly to 0. These properties are obtained under \Cref{ass: B,ass: V,ass: T,ass: P} and the injectivity of $A$. The main challenge is to prove a uniform decay of approximation numbers to 0. We exploit the generalized Ritz operator to bound approximation numbers of discrete operators in terms of those of compact continuous ones, while handling the remaining  $\norm{\Delta_h}_{\LL\paren{V_h}}$ separately. This extends the argument in \cite{AKM2018, AKM2023} to the present setting. Consequently, \Cref{theo: gmres convergence discrete level} establishes a mesh-independent convergence estimate for GMRES applied to the preconditioned discrete problem on sufficiently fine meshes. Thus, the number of iterations needed for the relative residual norm to not exceed any prescribed tolerance is uniformly bounded. At the algebraic level, \Cref{cor: gmres convergence matrix level,cor: euclidean gmres} give corresponding results for weighted and Euclidean GMRES. The former is mesh-independent, while the latter, derived by the norm comparison in \cite{SS2007, EJ2021}, involves the Euclidean condition number of the Gram matrix of a chosen basis.

We specialize the results to operator preconditioning \cite{Hiptmair2006}, where $P= D^{-1}SD^{-t}$ with isomorphisms $D\in \LL\paren{V, W^\prime}$ and $S\in \LL\paren{W, W^\prime}$. Besides the injectivity of $A$, all sufficient conditions are consolidated in \Cref{ass: OP}, with those involving $P$ and its discrete counterpart verified or reduced to assumptions on $D, S$, and their Galerkin discretizations. A key step is the reduction of \Cref{ass: P7}. We split the relevant term into three parts, two of which are treated by compactness and strong convergence, while the third one is handled using the $D$-adjoint of $T$ \cite{Goldstein1994} and its discrete counterpart. The concluding result is \Cref{coro: gmres for OP}, which complements the known uniform bound on the spectral condition number of the preconditioned matrix \cite{Hiptmair2006}. \Cref{ass: OP} is then verified in two applications: a canonical preconditioner for the system arising from the Maxwell source problem in a bounded Lipschitz polyhedron and two variants of the Calder{\' o}n preconditioner, with positive and purely imaginary wavenumbers, for that arising from the EFIE on a closed polyhedral surface. The verification builds on space decompositions \cite{Buffa2001, BCS2002B}, the gap property \cite{Buffa2005}, and the establishment of well-posedness \cite{Hiptmair2002, BHVS2003}. In both cases, $T$ and $T_h$ are sign-flip operators defined through suitable space decompositions. \Cref{lem: GAP properties} proves that, in particular, the aforementioned compatibility between $T$ and $T_h$ is equivalent to the gap property. Finally, by \Cref{lem: euclidean condition number for maxwell source,lem: euclidean condition number for the EFIE}, the Euclidean condition numbers of the Gram matrices of the respective canonical bases are $\mathcal{O}\paren{h^{-2}}$ on sufficiently fine quasi-uniform meshes.

This paper is organized as follows. \Cref{sec: Preliminaries} introduces notation and preliminary results. \Cref{sec: GMRES convergence result} provides convergence estimates for GMRES applied to Problem \eqref{eq: problem statement}, and \Cref{sec: Discretization and mesh-independent convergence estimates} establishes their counterparts at discrete and algebraic levels. \Cref{sec: Operator preconditioning} specializes the theory and its assumptions to operator preconditioning, while \Cref{sec: Examples from Maxwell problems} verifies \Cref{ass: OP} in two applications. \Cref{sec: Numerical experiments} presents numerical experiments, and \Cref{sec: Conclusions} concludes the paper.

\section{Preliminaries}
\label{sec: Preliminaries}

This section introduces essential notation and collects preliminary results. While main results of the paper are formulated in complex Hilbert spaces, some notions used below are naturally defined for complex Banach spaces. Throughout this section, unless a Hilbert structure is explicitly invoked, all spaces are Banach. 

\subsection{Notation}
\label{subsec: Notation}

We write $\N$ for the set of positive integers (without $0$). For a space $Y$, its norm is written as $\norm{\cdot}_{Y}$. The anti-dual of $Y$ is denoted by $Y^\prime$, and $\inprod{\cdot}{\cdot}_{Y^\prime, Y}$ stands for the duality pairing between $Y^\prime$ and $Y$. For any $h\in \mathcal{H}:= \paren{0, h_0}$, where $h_0>0$, let $Y_h\subset Y$ be a finite-dimensional subspace equipped with the norm inherited from $Y$. We write $\iota_{Y_h}: Y_h\hookrightarrow Y$ for the inclusion map; in particular, $\norm{\iota_{Y_h}}_{\LL\paren{Y_h, Y}} \le 1$. To simplify the notation, we leave $\iota_{Y_h}$ implicit when no ambiguity arises and write it explicitly where useful. Here, for two spaces $Y$ and $Z$, $\LL\paren{Y, Z}$ denotes the space of all bounded linear operators from $Y$ to $Z$, and we abbreviate $\LL\paren{Y}:= \LL\paren{Y, Y}$. 

When $Y$ is a Hilbert space, $\paren{\cdot, \cdot}_{Y}$ denotes the inner product inducing $\norm{\cdot}_{Y}$. The corresponding Riesz map $\mathrm{R}_Y\in \LL\paren{Y, Y^\prime}$ is defined as
$$
\inprod{\mathrm{R}_Y x}{y}_{Y^\prime, Y} := \paren{x, y}_{Y}\qqq \forall x, y\in Y.
$$ 
An operator $\mathcal{A}\in \mathcal{L}\paren{Y, Y^\prime}$ is called coercive if there exists $c>0$ such that
$$
\abs{\inprod{\mathcal{A}\, y}{y}_{Y^\prime, Y}}\ge c\norm{y}_Y^2 \qqq \forall y\in Y.
$$
For operators in $\mathcal{L}\paren{Y}$ when $Y$ is a Hilbert space, coercivity is understood with $\paren{\cdot,\cdot}_Y$ in place of $\inprod{\cdot}{\cdot}_{Y^\prime, Y}$.

Consider $\mathcal{A}\in \LL\paren{Y, Z}, \mathcal{B}\in \LL\paren{Y}$, and $\mathcal{C}\in \LL\paren{Z}$. In what follows, we shall frequently use the generalized commutator
$$
\delta_{\mathcal{B}, \mathcal{C}}\paren{\mathcal{A}} := \mathcal{AB} - \mathcal{CA} \in \LL\paren{Y, Z}.
$$
If $\mathcal{A}$ is an isomorphism, then
\begin{equation}
    \label{eq: generalized derivation 1}
    \delta_{\mathcal{C}, \mathcal{B}}\paren{\mathcal{A}^{-1}} = -\mathcal{A}^{-1}\delta_{\mathcal{B}, \mathcal{C}}\paren{\mathcal{A}}\mathcal{A}^{-1} = \mathcal{A}^{-1}\mathcal{C} - \mathcal{B}\mathcal{A}^{-1}\in \LL\paren{Z, Y}.
\end{equation}
On the other hand, if $\mathcal{B}$ and $\mathcal{C}$ are isomorphisms, then
\begin{equation}
    \label{eq: generalized derivation 2}
    \delta_{\mathcal{B}^{-1}, \mathcal{C}^{-1}}\paren{\mathcal{A}} = -\mathcal{C}^{-1}\delta_{\mathcal{B}, \mathcal{C}}\paren{\mathcal{A}}\mathcal{B}^{-1} = \mathcal{A}\, \mathcal{B}^{-1} - \mathcal{C}^{-1}\mathcal{A}\in \LL\paren{Y, Z}.
\end{equation}

Next, we introduce adjoint notation. For $\mathcal{A} \in \LL\paren{Y, Z}$, its (Banach) adjoint is denoted by $\mathcal{A}^{\, t}\in \LL\paren{Z^\prime, Y^\prime}$ and is defined as\footnote{If $Z$ is reflexive and $\mathcal{A} \in \LL\paren{Y, Z^\prime}$, identifying $Z^{\prime \prime}$ with $Z$ yields $\mathcal{A}^{\, t}\in \LL\paren{Z, Y^\prime}$. The definition then becomes $\inprod{\mathcal{A}^{\, t} z}{y}_{Y^\prime, Y} = \overline{\inprod{\mathcal{A}\, y}{z}_{Z^\prime, Z}}$ for all $\paren{y, z}\in Y\times Z$.}
$$
\inprod{\mathcal{A}^{\, t} z^\prime}{y}_{Y^\prime, Y} := \inprod{z^\prime}{\mathcal{A}\, y}_{Z^\prime, Z} \qqq \forall \paren{y, z^\prime}\in Y\times Z^\prime.
$$
When $Y$ and $Z$ are Hilbert spaces, the (Hilbert) adjoint $\mathcal{A}^\ast \in \LL\paren{Z, Y}$ is given by
$$
\paren{\mathcal{A}^\ast z, y}_{Y} := \paren{z, \mathcal{A}\, y}_{Z} \qqq \forall \paren{y, z}\in Y\times Z,
$$
which exhibits the relation
\begin{equation}
    \label{eq: relation between two adjoints}
    \mathcal{A}^\ast = \mathrm{R}_{Y}^{-1}\mathcal{A}^{\, t}\mathrm{R}_{Z}.
\end{equation}

Finally, we use the notation $\mathcal{G}_h\paren{\mathcal{A}} \in \LL\paren{Y_h, Z_h^\prime}$ for the Galerkin discretization of $\mathcal{A}\in \LL\paren{Y, Z^\prime}$, namely
$$
\inprod{\mathcal{G}_h\paren{\mathcal{A}} y_h}{z_h}_{Z_h^\prime, Z_h} := \inprod{\mathcal{A}\, y_h}{z_h}_{Z^\prime, Z} \qqq \forall \paren{y_h, z_h}\in Y_h\times Z_h,
$$
which is equivalent to
\begin{equation}
    \label{eq: galerkin discretization}
    \mathcal{G}_h\paren{\mathcal{A}} = \iota^{\, t}_{Z_h}\mathcal{A}\, \iota_{Y_h}.
\end{equation}
Clearly, $\mathcal{G}_h\paren{\mathcal{A}}$ is uniformly bounded. Throughout the paper, we denote by $c$ and $C$ generic positive constants that are independent of $h$. Their values may change between different contexts.

\subsection{Approximation numbers and compactness}
\label{subsec: Approximation numbers and compactness}

Consider $\mathcal{A}\in \LL\paren{Y, Z}$. For any $i\in \N$, the $i^{\text{th}}$ approximation number of $\mathcal{A}$ is defined as
\begin{equation}
    \label{eq: approximation numbers}
    s_i\paren{\mathcal{A}} := \inf \left\{\norm{\mathcal{A} - \mathcal{S}}_{\LL\paren{Y, Z}}\mid \mathcal{S}\in \LL\paren{Y, Z}, \operatorname{rank} \mathcal{S} < i\right\}.
\end{equation}
The following lemma collects essential properties of approximation numbers \cite[Sect. 2.2.1 and Thm. 2.3.3]{Pietsch1987}.

\begin{lemma}
    \label{lem: approximation number}
    Let $X, Y, Z, U$ be complex Banach spaces. For any $\mathcal{A}, \mathcal{B}\in \LL\paren{Y, Z}$ and any $ \mathcal{E}\in \LL\paren{Z, U}, \mathcal{F}\in \LL\paren{X, Y}$, we have
    \begin{enumerate}[label=(\alph*), ref=\thelemma(\alph*)]
        \item \label[lemma]{lem: approximation number: a}
        $\norm{\mathcal{A}}_{\LL\paren{Y, Z}} = s_1\paren{\mathcal{A}}\ge s_2\paren{\mathcal{A}}\ge \ldots \ge 0$.
        \item \label[lemma]{lem: approximation number: b}
        $s_i\paren{\mathcal{EAF}} \le \norm{\mathcal{E}}_{\LL\paren{Z, U}}s_i\paren{\mathcal{A}}\norm{\mathcal{F}}_{\LL\paren{X, Y}}$ for all $i\in \N$.
        \item \label[lemma]{lem: approximation number: c}
        $s_{i+j-1}\paren{\mathcal{A} + \mathcal{B}}\le s_i\paren{\mathcal{A}} + s_j\paren{\mathcal{B}}$ for all $i, j\in \N$.
    \end{enumerate}
\end{lemma}

Next, we denote by $\KK\paren{Y, Z}$ the space of all compact operators in $\LL\paren{Y, Z}$. In particular, $\KK\paren{Y}:= \KK\paren{Y, Y}$. Moreover, if $\mathcal{A}, \mathcal{B}\in \LL\paren{Y, Z}$ and $\mathcal{A} - \mathcal{B}\in \KK\paren{Y, Z}$, we may also write
$$
\mathcal{A} = \mathcal{B} \q \mod \KK\paren{Y, Z}.
$$
Compact operators play an important role in the subsequent analysis. We first recall from \cite[Def. 2.11.3]{Pietsch1987} and the proof of \cite[Thm. 2.11.9]{Pietsch1987} that for $\mathcal{A}\in \KK\paren{Y, Z}$ between Hilbert spaces,  approximation numbers coincide with singular values, i.e., 
$$
s_i\paren{\mathcal{A}} = 
\sqrt{\lambda_i\paren{\mathcal{A}^\ast\mathcal{A}}} \qqq \forall i\in \N,
$$
where $\lambda_1\paren{\mathcal{A}^\ast\mathcal{A}} \ge \lambda_2\paren{\mathcal{A}^\ast\mathcal{A}} \ge \ldots > 0$ are all positive eigenvalues of $\mathcal{A}^\ast\mathcal{A}$, counted with multiplicity. This sequence is extended with zeros when $\mathcal{A}$ has finite rank. Together with \cite[Chap. V, Sect. 2.3]{Kato1995}, this implies $s_i\paren{\mathcal{A}}\to 0$ as $i\to \infty$.

Another application of compact operators is that they turn strong convergence into  convergence in operator norm. Based on \cite[Chap. III, Sect. 3.1, Lem. 3.7]{Kato1995}, we have the following result:

\begin{lemma}
    \label{lem: compact uniform covergence}
    Let $X, Y, Z$ be complex Banach spaces and consider $\mathcal{A}\in \LL\paren{Y, Z}$ and $\mathcal{A}_i\in \LL\paren{Y, Z}$ for all $i\in \N$. If $\mathcal{A}_i\to \mathcal{A}$ strongly as $i\to \infty$, i.e., $\norm{\mathcal{A}_i\, y - \mathcal{A}\, y}_Z\to 0$ as $i\to \infty$ for all $y\in Y$, then for any $\mathcal{Q}\in \KK\paren{X, Y}$, we have
    $$
    \lim_{i\to \infty}\norm{\paren{\mathcal{A}_i - \mathcal{A}}\mathcal{Q}}_{\LL\paren{X, Z}} = 0.
    $$
\end{lemma}

\subsection{GMRES}
\label{subsec: GMRES}

Let $Y$ be a complex Hilbert space. Given $\mathcal{A}\in \LL\paren{Y}$ and $f\in Y$, consider the problem \begin{equation}
    \label{eq: operator equation on Y}
    \mathcal{A}\, x = f.
\end{equation}
For $x_0 \in Y$, denote by $r_0 = f - \mathcal{A}\, x_0\in Y\setminus \left\{0_Y\right\}$ an initial residual. For any $i\in \N$, define the Krylov subspace
$$
\KK_i\paren{\mathcal{A}, r_0} := \operatorname{span}\left\{r_0, \mathcal{A}\, r_0,\ldots, \mathcal{A}^{i-1}\, r_0\right\}.
$$
GMRES chooses $x_i\in x_0 + \KK_i\paren{\mathcal{A}, r_0}$ such that the $i^{\text{th}}$ residual $r^{\mathcal{A}, r_0}_i := f- \mathcal{A}\, x_i$ has the minimal norm, i.e.,
\begin{equation}
    \label{eq: GMRES definition}
    \norm{r^{\mathcal{A}, r_0}_i}_{Y} := \min_{x \in x_0 + \KK_i\paren{\mathcal{A}, r_0}} \norm{f - \mathcal{A}\, x}_Y = \min_{p\in \mathcal{P}_i,\, p\paren{0} = 1} \norm{p\paren{\mathcal{A}}r_0}_{Y} \qq \forall i\in \N,
\end{equation}
where $\mathcal{P}_i := \left\{p\in \mathbb{C}\left[z\right]\mid \operatorname{deg} p \le i\right\}$. The first equality is equivalent to the orthogonality condition \cite[Eq. (2)]{EE2001}
\begin{equation}
    \label{eq: gmres orthogonality condition}
    r_i^{\mathcal{A}, r_0} \perp \mathcal{A\, K}_i\paren{\mathcal{A}, r_0} \qqq \forall i\in \N.
\end{equation}
Here, $\perp$ denotes orthogonality with respect to  $\paren{\cdot, \cdot}_Y$. Throughout, convergence of GMRES refers to $\norm{r_i^{\mathcal{A}, r_0}}_Y\to 0$ as $i\to \infty$. For any $j\in \left\{0\right\}\cup \N$ and any $\ell\in \N$, define
$$
q_{\mathcal{A}, r_0}\paren{\ell, j}:= \inf \left\{q\in \left[0, \infty\right)\mid \norm{r^{\mathcal{A}, r_0}_{i+\ell}}_{Y}\le q\norm{r^{\mathcal{A}, r_0}_i}_{Y}\text{ for all } i\ge j\right\},
$$
with $r^{\mathcal{A}, r_0}_0 :=r_0$. Regarding the rate of convergence, we introduce the following definition, adapted from \cite[Defs. 1.4 and 1.5]{HS2015}:

\begin{definition}
    \label{def: gmres convergence rate}
    Let $r_0\in Y\setminus \left\{0_Y\right\}$. Assume that $\norm{r_i^{\mathcal{A}, r_0}}_Y\to 0$ as $i\to \infty$. The $\ell$-step Q-factor is defined as
    $$
    q_{\mathcal{A}, r_0}\paren{\ell} := \inf_{j\in \left\{0\right\}\cup \N} q_{\mathcal{A}, r_0}\paren{\ell, j}.
    $$
    The convergence is $\ell$-step Q-linear if $q_{\mathcal{A}, r_0}\paren{\ell} \in \paren{0, 1}$, and $\ell$-step Q-superlinear if $q_{\mathcal{A}, r_0}\paren{\ell} = 0$. When $\ell=1$, we simply say Q-linear and Q-superlinear, respectively. The R-factor is given by 
    $$
    r_{\mathcal{A}, r_0} := \limsup_{i\to \infty} \norm{r^{\mathcal{A}, r_0}_i}^{1/i}_{Y}.
    $$
    The convergence is R-linear if $r_{\mathcal{A}, r_0}\in \paren{0,1}$, and R-superlinear if $r_{\mathcal{A}, r_0} = 0$.
\end{definition}

Thus, $\ell$-step Q-linear convergence implies R-linear or R-superlinear convergence, whereas $\ell$-step Q-superlinear convergence implies R-superlinear convergence. 

Based on \cite[Eq. (1.1)]{Blechta2021} and the proof of \cite[Prop. 3.1]{Blechta2021}, let us define the linear reduction factor 
$$
M_{\mathcal{A}} := \sup_{r_0 \in Y\setminus \left\{0_Y\right\}} q_{\mathcal{A}, r_0}\paren{1, 0} = \inf_{\tau\in \mathbb{C}} \norm{I_Y - \tau \mathcal{A}}_{\LL\paren{Y}},
$$
where $I_Y\in \LL\paren{Y}$ is the identity operator. Notably, $M_{\mathcal{A}}$ is the smallest $q$ such that
$$
\norm{r^{\mathcal{A}, r_0}_{i+1}}_{Y}\le q\norm{r^{\mathcal{A}, r_0}_i}_{Y}\qqq \forall i\in \left\{0\right\}\cup \N, \forall r_0\in Y\setminus \left\{0_Y\right\}.
$$
If $\mathcal{A}$ is an isomorphism, then \cite[Prop. 3.3]{Blechta2021} gives
\begin{equation}
    \label{eq: linear reduction factor}
    M_{\mathcal{A}} = \min_{\tau\in \mathbb{C}} \norm{I_Y - \tau \mathcal{A}}_{\LL\paren{Y}}.
\end{equation}
In particular, if $\mathcal{A}$ is coercive, then Elman's bound \cite[Sect. 1]{Blechta2021} yields 
\begin{equation}
    \label{eq: coercive implies M_A<1}
    M_{\mathcal{A}}\le \sqrt{1-\paren{\dfrac{\alpha_{\mathcal{A}}}{\norm{\mathcal{A}}_{\LL\paren{Y}}}}^2} < 1,
\end{equation}
where $\alpha_{\mathcal{A}}:= \inf_{\norm{y}_Y = 1}\abs{\paren{\mathcal{A}\, y, y}_Y}$. We shall frequently use the following reformulation of Blechta's result \cite[Thm. 1.1]{Blechta2021}:

\begin{lemma}
    \label{lem: blechta result}
    Let $Y$ be a complex separable Hilbert space. Assume that $\mathcal{A}\in \LL\paren{Y}$ is injective and let $\mathcal{B}\in \LL\paren{Y}$ be any isomorphism such that $\mathcal{A} = \mathcal{B} \mod \KK\paren{Y}$ and $M_{\mathcal{B}} < 1$. Then, for any $r_0\in Y\setminus \left\{0_Y\right\}$, the residuals generated by applying GMRES to Problem \eqref{eq: operator equation on Y} satisfy
    $$
    \paren{\dfrac{\norm{r_i^{\mathcal{A}, r_0}}_{Y}}{\norm{r_0}_{Y}}}^{1/i} \le M_{\mathcal{B}} + \paren{1+M_{\mathcal{B}}}\norm{\mathcal{A}^{-1}}_{\LL\paren{Y}}\paren{\dfrac{1}{i}\sum_{j=1}^i s_j\paren{\mathcal{A} - \mathcal{B}}} \qq \forall i \in \N,
    $$
    and
    $$
    q_{\mathcal{A}, r_0}\paren{1} \le M_{\mathcal{B}}.
    $$
    Therefore, the convergence of residual norms is $Q$-linear or $Q$-superlinear, where the Q-factor is bounded by $ M_{\mathcal{B}}$.
\end{lemma}

\section{GMRES convergence result}
\label{sec: GMRES convergence result}

This section derives convergence estimates for GMRES applied to Problem \eqref{eq: problem statement}. We first fix the Hilbert structure used throughout the paper.

\begin{assumption}{B}
    \label{ass: B}
    Throughout the paper, assume that $\inprod{Bv}{v}_{V^\prime, V}\ge 0$ for all $v\in V$.
\end{assumption}

This assumption implies $B= B^{\, t}$ \cite[Chap. VI, Sect. 1.1]{Kato1995}. Together with the coercivity of $B$ in \eqref{eq: generalized garding inequality}, we henceforth endow $V$ with the inner product
\begin{equation}
    \label{eq: inner product in V}
    \paren{u, v}_V := \inprod{B u}{v}_{V^\prime, V} \qqq \forall u, v\in V, 
\end{equation}
whose induced norm is equivalent to the original one. For convenience, denote
$$
\Theta:= PT^{\, t}P^{-1},\qq L := PA,\qq G:= PB,\qq Q := PK.
$$
Then $\Theta, L, G \in\LL\paren{V}$ and $Q\in \KK\paren{V}$, with $\Theta$ and $G$ being isomorphisms. A natural way to obtain convergence estimates for GMRES applied to Problem \eqref{eq: problem statement} is to use \Cref{lem: blechta result} directly. This requires an isomorphism $F\in \LL\paren{V}$ satisfying
$$
L=F\mod \KK\paren{V}, \qqq M_{F}<1.
$$
By \eqref{eq: coercive implies M_A<1}, the latter holds if $F$ is coercive. However, it is unclear whether such an $F$ exists, or what assumptions would ensure its existence; see also \Cref{ex: Blechta's result cannot be applied directly}.

Instead, motivated by \cite[Thm. 3.2]{SS2008}, where a non-coercive operator was shown to have a coercive square, we find an isomorphism $F\in \LL\paren{V}$ and the assumptions ensuring that
\begin{equation}
    \label{eq: requirment on F}
    L^2=F\mod \KK\paren{V}, \qqq M_F < 1.
\end{equation}
Since $\Theta L = PT^{\, t}P^{-1} PA = PT^{\, t} A = P\paren{B-K} = G - Q$, we have
\begin{equation}
    \label{eq: equation of L}
    L= \Theta^{-1}G - \Theta^{-1}Q,
\end{equation}
and hence
$$
L^2= \Theta^{-1}G\Theta^{-1}G \mod \KK\paren{V}.
$$
If $\delta_{\Theta^{-1}, \Theta}\paren{G}\in \KK\paren{V}$, then $\Theta^{-1}\delta_{\Theta^{-1}, \Theta}\paren{G}G = \Theta^{-1}G\Theta^{-1}G - G^2\in \KK\paren{V}$. Consequently,
\begin{equation}
    \label{eq: L^2=G^2+compact}
    L^2 = G^2 \mod \KK\paren{V}.
\end{equation}
Under this condition, \eqref{eq: requirment on F} is equivalent to
\begin{equation}
    \label{eq: requirement on F through G^2}
    G^2=F\mod \KK\paren{V}, \qqq M_F < 1.
\end{equation}
Therefore, $F$ can be chosen through $G^2$, so that $M_F$ depends only on $G$, rather than on $L$. In view of \Cref{theo: gmres convergence continuous level} below, GMRES applied to problems sharing $P$ and $B$ thus admit a common upper bound on the $2$-step Q-factor, even when $A$ and $K$ differ.

The following lemma derives compactness of $\delta_{\Theta^{-1},\Theta}\paren{G}$ from that of generalized commutators involving $T, P$, and $B$.

\begin{lemma}
    \label{lem: compact of P and B implies compact of G}
    If $\delta_{T^{\, t}, T}\paren{P}\in \KK\paren{V^\prime, V}$, then $\Theta -T \in \KK\paren{V}$. In addition, if $\delta_{T, T^{-t}}\paren{B}\in \KK\paren{V, V^\prime}$, then $\delta_{T, T^{-1}}\paren{G}\in \KK\paren{V}$. Consequently, $\delta_{\Theta^{-1}, \Theta}\paren{G}\in \KK\paren{V}$.
\end{lemma}

\begin{proof}
    We have $\Theta - T = PT^{\, t}P^{-1} - T = \delta_{T^{\, t}, T}\paren{P}P^{-1}\in \KK\paren{V}$. Consequently, $\Theta^{-1} - T^{-1} = \Theta^{-1}\paren{T-\Theta}T^{-1}\in \KK\paren{V}$. Next, we use \eqref{eq: generalized derivation 2} to get $\delta_{T^{-t}, T^{-1}}\paren{P} \in \KK\paren{V^\prime, V}$. This, combined with $\delta_{T, T^{-t}}\paren{B}\in \KK\paren{V, V^\prime}$ and
    $$
    \delta_{T, T^{-1}}\paren{G} = PBT - T^{-1}PB = P\delta_{T, T^{-t}}\paren{B} + \delta_{T^{-t}, T^{-1}}\paren{P}B,
    $$
    gives the second assertion. Using \eqref{eq: generalized derivation 2} once again, we have $\delta_{T^{-1}, T}\paren{G}\in \KK\paren{V}$. The third assertion follows from that
    $$
    \delta_{\Theta^{-1}, \Theta}\paren{G} = G\Theta^{-1}-\Theta G = G\paren{\Theta^{-1} - T^{-1}} + \delta_{T^{-1}, T}\paren{G} + \paren{T-\Theta}G.
    $$
    The proof is finished.
\end{proof}

Turning to \eqref{eq: requirement on F through G^2}, we first seek conditions under which $G^2$ itself is coercive. Since $G$ is an isomorphism, a natural condition is $G=G^\ast$. Indeed, in this case,
$$
\paren{G^2v, v}_{V} = \paren{Gv, G^\ast v}_V = \norm{Gv}_V^2 \ge c\norm{v}_V^2 \qqq \forall v\in V.
$$
By \Cref{ass: B}, we have $G^{\, t} = BP^{\, t}$ and $\mathrm{R}_V=B$. Together with \eqref{eq: relation between two adjoints}, this gives
$$
G^\ast = B^{-1}G^{\, t}B = P^{\, t}B.
$$
Thus, $G=G^\ast$ if and only if $P=P^{\, t}$, in which case $F=G^2$ satisfies \eqref{eq: requirement on F through G^2}.

To extend this argument, we relax the condition $G=G^\ast$ to $G-G^\ast\in \mathcal{K}\paren{V}$, or equivalently, $P-P^{\, t}\in \KK\paren{V^\prime, V}$. Under this weaker condition, the Hermitian part $H:= \frac{1}{2}\paren{G+G^\ast}\in \LL\paren{V}$ satisfies
$$
G-H=\dfrac{1}{2}\paren{G-G^\ast}=\frac{1}{2}\paren{P-P^{\, t}}B \in \KK\paren{V},
$$
and so $G^2-H^2 \in \mathcal{K}\paren{V}$. Moreover, since $H=H^{\ast}$, we have
\begin{equation}
    \label{eq: almost coercive of H^2}
    \paren{H^2v, v}_{V} = \paren{Hv, H^\ast v}_V = \norm{Hv}_V^2 \qqq \forall v\in V.
\end{equation}
Next, we estimate
$$
\norm{H v}_{V} \ge \norm{Gv}_{V} - \norm{\paren{G-H}v}_{V}\ge c\norm{v}_V - \norm{\paren{G-H}v}_{V} \qqq \forall v\in V.
$$
Since $s_i\paren{G-H}\to 0$ as $i\to \infty$, for any $\delta >0$, there exists $i\in \N$ such that $s_i\paren{G - H} < \delta$. By \eqref{eq: approximation numbers}, we may choose $\mathcal{S}\in \LL\paren{V}$ such that
\begin{equation}
    \label{eq: definition of singular number of G-H}
    \operatorname{rank} \mathcal{S} <i, \qqq \norm{\paren{G - H} - \mathcal{S}}_{\LL\paren{V}} < 2\delta.
\end{equation}
An orthogonal decomposition of $V$ now becomes useful. Since $\operatorname{ker} \mathcal{S}$ is closed, we have
$$
V = \operatorname{ker} \mathcal{S} \oplus \paren{\operatorname{ker} \mathcal{S}}^{\perp}.
$$
On the first component, $\paren{G-H}v = \left[\paren{G-H}-\mathcal{S}\right]v$, and hence
$$
\norm{H v}_{V} \ge c\norm{v}_{V} - \norm{\paren{G-H}v}_{V}\ge \paren{c-2\delta}\norm{v}_V \qqq \forall v\in \operatorname{ker} \mathcal{S}.
$$
By choosing $\delta < \frac{c}{2}$, we conclude that
\begin{equation}
    \label{eq: uniform bounded from below of H}
    \norm{H v}_{V} \ge c\norm{v}_V\qqq \forall v\in \operatorname{ker} \mathcal{S}.
\end{equation}
Together with \eqref{eq: almost coercive of H^2}, this ensures the coercivity of $H^2$ on $\operatorname{ker} \mathcal{S}$, which suggests a correction on the complement $\paren{\operatorname{ker} \mathcal{S}}^{\perp}$. We therefore consider
\begin{equation}
    \label{eq: formula of F}
    F= H^2 + \varrho \Pi_{\paren{\operatorname{ker} \mathcal{S}}^{\perp}},
\end{equation}
where $\varrho>0$ will be chosen sufficiently large and $\Pi_{\paren{\operatorname{ker} \mathcal{S}}^{\perp}}\in\LL\paren{V}$ is the orthogonal projection onto $\paren{\operatorname{ker} \mathcal{S}}^\perp$.

\begin{lemma}
    \label{lem: M(H^2)<1}
    Assume that \Cref{ass: B} holds and $P-P^{\, t}\in \KK\paren{V^\prime, V}$. Then, the operator $F$ in \eqref{eq: formula of F} satisfies \eqref{eq: requirement on F through G^2}.
\end{lemma}

\begin{proof}
    Since $\operatorname{rank} \mathcal{S} <i$, the range of $\mathcal{S}^\ast$ is finite-dimensional and hence closed. By \cite[Chap. IV, Thm. 5.13]{Kato1995}, this means that $\paren{\operatorname{ker} \mathcal{S}}^\perp = \operatorname{ran} \mathcal{S}^\ast$, and thus
    $$
    \operatorname{rank}\paren{\Pi_{\paren{\operatorname{ker} \mathcal{S}}^{\perp}}} = \operatorname{dim} \paren{\operatorname{ker} \mathcal{S}}^\perp = \operatorname{rank} \mathcal{S}^\ast = \operatorname{rank}\mathcal{S} < i,
    $$
    i.e., $\Pi_{\paren{\operatorname{ker} \mathcal{S}}^{\perp}}$ has finite rank and is therefore compact. Together with $G^2- H^2 \in \KK\paren{V}$, this implies 
    $$
    G^2-F = \paren{G^2-H^2} - \varrho \Pi_{\paren{\operatorname{ker} \mathcal{S}}^{\perp}} \in \KK\paren{V},
    $$
    and hence $G^2 = F \mod \KK\paren{V}$. 
    
    It remains to prove that $F$ is coercive. Consider $v\in V$. We write $v=v^0 + v^\perp$ with $v^0\in \operatorname{ker} \mathcal{S}$ and $v^\perp \in \paren{\operatorname{ker}\mathcal{S}}^\perp$. By using \eqref{eq: almost coercive of H^2} and \eqref{eq: uniform bounded from below of H}, we have
    \begin{align*}
        \paren{F v, v}_V = \paren{H^2 v, v}_V + \varrho \paren{\Pi_{\paren{\operatorname{ker}\mathcal{S}}^\perp} v, v}_V &= \norm{H\paren{v^0+v^\perp}}^2_V + \varrho \paren{v^\perp, v^\perp}_V\\
        &\ge \paren{\dfrac{1}{2}\norm{H v^0}^2_V - \norm{H v^\perp}^2_V} + \varrho \norm{v^\perp}^2_V\\
        &\ge c\norm{v^0}^2_V +\paren{\varrho - \norm{H}^2_{\LL\paren{V}}}\norm{v^\perp}^2_V.
    \end{align*}
    We hence choose $\varrho > \norm{H}^2_{\LL\paren{V}}$ to get $\paren{F v, v}_V \ge c\norm{v}^2_V$. The conclusion follows by varying $v$ over $V$ and then invoking \eqref{eq: coercive implies M_A<1}.
\end{proof}

Under the hypotheses of \Cref{lem: compact of P and B implies compact of G,lem: M(H^2)<1}, the operator $F$ in \eqref{eq: formula of F} satisfies \eqref{eq: requirment on F}. In addition, if $L$ is injective, then \Cref{lem: blechta result} yields
$$
\paren{\dfrac{\norm{r_i^{L^2, r_0}}_{V}}{\norm{r_0}_{V}}}^{1/i} \le M_{F} + \paren{1+M_{F}}\norm{L^{-2}}_{\LL\paren{V}}\paren{\dfrac{1}{i}\sum_{j=1}^i s_j\paren{L^2-F}} \q \forall i \in \N
$$
for GMRES applied to the problem $L^2 u = LPb$ with initial residual $r_0\in V\setminus \left\{0_V\right\}$. Our interest, however, is in GMRES applied directly to Problem \eqref{eq: problem statement}. With the same initial residual, \eqref{eq: GMRES definition} gives
$$
\norm{r^{L, r_0}_{2i}}_{V} = \min_{p\in \mathcal{P}_{2i},\, p\paren{0} = 1} \norm{p\paren{L}r_0}_{V} \qq \forall i\in \N.
$$
By restricting the minimization to polynomials of the form $p\paren{z} = q\paren{z^2}$ where $q\in \mathcal{P}_i$ and $q\paren{0} = 1$, we have
\begin{equation}
    \label{eq: relation between L^2 and L}
    \norm{r_{2i}^{L, r_0}}_{V} \le \min_{q\in \mathcal{P}_{i},\, q\paren{0} = 1} \norm{q\paren{L^2}r_0}_{V} = \norm{r_i^{L^2, r_0}}_V \qqq \forall i\in \N.
\end{equation}
Altogether, these imply the first bound in the following theorem, where
$$
r_i:=r_{i}^{L, r_0} \qqq \forall i\in \N.
$$

\begin{theorem}
    \label{theo: gmres convergence continuous level}
    Let $A$ and $F$ be the operators in \eqref{eq: weakly T coercive} and \eqref{eq: formula of F}, respectively. Assume that \Cref{ass: B} holds, $\delta_{T^{\, t}, T}\paren{P}\in \KK\paren{V^\prime, V}$, $\delta_{T, T^{-t}}\paren{B}\in \KK\paren{V, V^\prime}$, $P-P^{\, t}\in \KK\paren{V^\prime, V}$, and $A$ is injective. Then, for any $r_0\in V\setminus \left\{0_V\right\}$, the residuals generated when GMRES is applied to Problem \eqref{eq: problem statement} satisfy
    $$
    \paren{\dfrac{\norm{r_{2i}}_{V}}{\norm{r_0}_{V}}}^{1/i} \le M_{F} + \paren{1+M_{F}}\norm{L^{-2}}_{\LL\paren{V}}\paren{\dfrac{1}{i}\sum_{j=1}^i s_j\paren{L^2-F}} \qq \forall i \in \N,
    $$
    and
    $$
    q_{L, r_0}\paren{2}\le M_{F}.
    $$
    Thus, the convergence of residual norms is $2$-step $Q$-linear or $2$-step $Q$-superlinear, where the 2-step Q-factor is bounded by $ M_{F}$.
\end{theorem}

\begin{proof}
    By \eqref{eq: equation of L}, $L$ is a Fredholm operator of index 0. Since $P$ is an isomorphism, the injectivity of $A$ yields that of $L$. The first estimate follows.
    
    We prove the second estimate. The first estimate ensures $\norm{r_{2i}}_V\to 0$ as $i\to\infty$. Combining with the non-increasing property of residual norms, i.e., $\norm{r_{2i+1}}_V\le \norm{r_{2i}}_V$ for all $i\in \left\{0\right\}\cup\N$, we find $\norm{r_{2i+1}}_V\to 0$ as $i\to\infty$, and thus 
    $$
    \lim_{i\to \infty} \norm{r_{i}}_V = 0.
    $$
    If $\norm{r_{i}}_V= 0$ for some $i\in \N$, then $\norm{r_{i+1}}_V = \norm{r_{i+2}}_V = \ldots = 0$, so $q_{L, r_0}\paren{2, i}= 0$. The desired estimate is immediate. Hence assume that $\norm{r_{i}}_V \ne 0$ for all $i\in \N$. For any $i\in \N$, take the polynomial $\paren{1-\tau^\ast z^2}p_i\paren{z}$, with $\tau^\ast\in \mathbb{C}$ satisfying
    $$
    M_{F} = \norm{I_V - \tau^\ast  F}_{\LL\paren{V}},
    $$
    and $p_i\in \mathcal{P}_i$ such that $p_i\paren{0}=1$ and $r_i = p_i\paren{L}r_0$. Due to \eqref{eq: GMRES definition}, this choice gives
    $$
    \norm{r_{i+2}}_{V} \le \norm{\paren{I_V- \tau^\ast L^2}r_{i}}_{V} \le \norm{I_V - \tau^\ast F}_{\LL\paren{V}}\norm{r_{i}}_V + \abs{\tau^\ast}\norm{\paren{L^2-F} r_{i}}_V,
    $$
    for all $i\in \N$, and hence
    $$
    \dfrac{\norm{r_{i+2}}_{V}}{\norm{r_{i}}_V} \le M_{F} + \abs{\tau^\ast}\norm{\paren{L^2-F}\hat{r}_{i}}_V \qqq \forall i \in \N.
    $$
    Here, $\hat{r}_i:= r_i/\norm{r_i}_V$ and $\norm{\hat{r}_i}_V = 1$. It remains to prove that $\norm{\paren{L^2-F}
    \hat{r}_{i}}_V\to 0$ as $i\to \infty$. Since $L^2-F\in \KK\paren{V}$, it is enough to show that
    $$
    \lim_{i \to \infty}\paren{\hat{r}_i, v}_V = 0 \qqq \forall v\in V.
    $$
    Now, we define
    $$
    \mathcal{W}_{\infty} := \bigcup_{i\in \N} L\,\mathcal{K}_i\paren{L, r_0}.
    $$
    Since $r_i\to 0_V$ as $i\to \infty$ and $r_0-r_i\in L\,\mathcal{K}_i\paren{L, r_0}\subset \overline{\mathcal{W}_{\infty}}$ for all $i\in \N$, it follows that
    $$
    r_0= \lim_{i\to \infty}\paren{r_0-r_i} \in \overline{\mathcal{W}_{\infty}}.
    $$
    Therefore, for any $i\in \N$, $r_i = r_0-\paren{r_0-r_i}\in \overline{\mathcal{W}_{\infty}}$, and hence $\hat{r}_i \in \overline{\mathcal{W}_{\infty}}$. 
    Using the orthogonal decomposition $V = \overline{\mathcal{W}_{\infty}}\oplus \overline{\mathcal{W}_{\infty}}^{\, \perp}$, it suffices to prove that
    \begin{equation}
        \label{eq: gmres convergence continuous level 1}
        \lim_{i \to \infty}\paren{\hat{r}_i, v}_V = 0 \qqq \forall v\in \overline{\mathcal{W}_{\infty}}.
    \end{equation}
    Indeed, consider $v\in L\,\mathcal{K}_{j}\paren{L, r_0}$ for some $j\in \N$. Due to \eqref{eq: gmres orthogonality condition} and the inclusions $L\,\mathcal{K}_{j}\paren{L, r_0}\subset L\,\mathcal{K}_{j+1}\paren{L, r_0}\subset \ldots$, we have $\paren{\hat{r}_i, v}_V = 0$ for all $i\ge j$, and thus
    $$
    \lim_{i\to \infty}\paren{\hat{r}_i, v}_V = 0 \qqq \forall v\in \mathcal{W}_{\infty}.
    $$
    Since $\norm{\hat{r}_i}_V=1$ for all $i\in \N$ and $\mathcal{W}_{\infty}$ is dense in $\overline{\mathcal{W}_{\infty}}$, this proves \eqref{eq: gmres convergence continuous level 1}. Therefore, 
    $$
    \limsup_{i\to \infty} \dfrac{\norm{r_{i+2}}_{V}}{\norm{r_{i}}_V} \le M_{F},
    $$
    and hence $q_{L, r_0}\paren{2}\le M_{F}$. The proof is finished.
\end{proof}

\begin{remark}
    Assuming that \Cref{ass: B} holds and $A$ is injective, the conclusion of \Cref{theo: gmres convergence continuous level} remains valid for any isomorphism $F$ satisfying \eqref{eq: requirment on F}. Other choices of $F$ may be possible under alternative assumptions. In that case, \Cref{lem: compact of P and B implies compact of G,lem: M(H^2)<1} may need to be reformulated.
\end{remark}

We now give an example in which convergence estimates for GMRES applied to Problem \eqref{eq: problem statement} can be obtained from \Cref{theo: gmres convergence continuous level}, whereas \Cref{lem: blechta result} is not directly applicable. Following \cite[Eq. (5.1)]{Blechta2021}, we use the quantity
$$
M_{\pi\paren{L}} := \inf\left\{M_{F}\mid F\in \LL\paren{V}, L = F\ \operatorname{mod}\  \KK\paren{V}\right\}.
$$

\begin{example}
    \label{ex: Blechta's result cannot be applied directly}
    Consider $\mathcal{V} = \ell^2\paren{\N}$ and $V = \mathcal{V}^2$, endowed with the canonical inner product. Let $B=\mathrm{R}_V$ and set
    $$
    T = \operatorname{diag}\paren{I_{\mathcal{V}}, -I_{\mathcal{V}}}, \qqq A=BT, \qqq P=B^{-1}.
    $$
    All three operators are isomorphisms. For any $\tau\in \C$, the operator
    $$
    I_V-\tau L = \operatorname{diag}\paren{\paren{1-\tau}I_{\mathcal{V}}, \paren{1+\tau}I_{\mathcal{V}}}
    $$
    is normal, with spectrum $\left\{1-\tau, 1+\tau\right\}$ consisting of eigenvalues of infinite multiplicity. By \cite[Cor. 3.2]{Coburn1966}, these properties imply
    $$
    \norm{I_V-\tau F}_{\LL\paren{V}} \ge \norm{I_V-\tau L}_{\LL\paren{V}} = \max{\left\{\abs{1-\tau}, \abs{1+\tau}\right\}} \ge 1,
    $$
    for all $F\in \LL\paren{V}$ such that $L=F\mod \KK\paren{V}$. Taking the infimum over $\tau\in\C$, we obtain $M_{\pi\paren{L}}=M_L=1$. \Cref{lem: blechta result} hence cannot be applied directly.
    
    On the other hand, the hypotheses of \Cref{theo: gmres convergence continuous level} are satisfied. Indeed, since $T=T^\ast = T^{-1}$, we have
    $$
    \inprod{T^{\, t}B u}{v}_{V^\prime, V} = \inprod{Bu}{Tv}_{V^\prime, V} = \paren{u, Tv}_V = \paren{T^\ast u, v}_V = \inprod{B T^\ast u}{v}_{V^\prime, V},
    $$
    for all $u, v \in V$, and thus $T^{\, t} B = B T^\ast$. It follows that 
    $$
    \delta_{T^{\, t}, T}\paren{P} = 0_{\LL\paren{V^\prime, V}}, \qqq \delta_{T, T^{-t}}\paren{B} = 0_{\LL\paren{V, V^\prime}}, \qqq P-P^{\, t} = 0_{\LL\paren{V^\prime, V}}.
    $$
    In this case, $G=H=I_V$, so we may take $\mathcal{S} = 0_{\LL\paren{V}}$ in \eqref{eq: definition of singular number of G-H}. The construction in \eqref{eq: formula of F} then yields $F=I_V$. By choosing $\tau = 1$ in \eqref{eq: linear reduction factor}, we obtain $M_F=0$. \Cref{theo: gmres convergence continuous level} hence gives a 2-step Q-superlinear convergence estimate for GMRES applied to Problem \eqref{eq: problem statement}. 
\end{example}

\begin{remark}
    \Cref{theo: gmres convergence continuous level} does not require Problem \eqref{eq: problem statement} to be an operator equation of the second kind. In particular, it does not require
    $$
    L = \theta I_V \mod \mathcal{K}\paren{V}\qqq \theta\in \mathbb{C}\setminus \left\{0\right\}.
    $$
    For any isomorphism $L$ of this form, \cite[Thm. 1]{Moret1997} yields a Q-superlinear convergence estimate for GMRES applied to Problem \eqref{eq: problem statement}, without assuming that $A$ is weakly $T$-coercive. On the other hand, \Cref{theo: gmres convergence continuous level} generally provides a 2-step Q-linear or 2-step Q-superlinear convergence estimate, since $M_F$ need not vanish under the present assumptions. Thus, in the special case where both theorems apply, \cite[Thm. 1]{Moret1997} gives a stronger result.
\end{remark}

\section{Discretization and mesh-independent convergence estimates}
\label{sec: Discretization and mesh-independent convergence estimates}

In this section, we introduce a discretization of Problem \eqref{eq: problem statement} and present a mesh-independent convergence estimate for GMRES applied to the discrete problem. Let $\paren{V_h}_{h\in \mathcal{H}}$ be a family of finite-dimensional subspaces of $V$.

\begin{assumption}{V}
    \label{ass: V}
    The following conditions are used where needed:
    \begin{assumptionitems}
        \item\label{ass: V1}
        $V_h$ is asymptotically dense in $V$, i.e.,
        $$
        \lim_{h\to 0}\inf_{v_h\in V_h} \norm{v_h - v}_{V} = 0 \qqq \forall v\in V.
        $$
        \item\label{ass: V2}
        There exists $d\in \N$ such that $\operatorname{dim} V_h \le C h^{-d}$ for all $h\in \mathcal{H}$.
    \end{assumptionitems}
\end{assumption}

\Cref{ass: V1} is also called approximating or complete approximation space. These assumptions will be discussed in \Cref{sec: Examples from Maxwell problems}. Denote $\mathcal{H}_\ast:= \mathcal{H}\cap \left(0, h_\ast\right]$ for some $h_\ast>0$. In what follows, most results are valid only for sufficiently small $h$, namely for all $h\in \mathcal{H}_\ast$. We may shrink $h_\ast$ as needed without changing the notation. Accordingly, we omit the condition $h\in \mathcal{H}_\ast$ except in assumptions and in the statements of lemmas, theorems, and corollaries, or whenever it is needed for clarity. 

We begin with
\begin{equation}
    \label{eq: galerkin discretizations}
    A_h:= \mathcal{G}_h\paren{A}, \qqq B_h:= \mathcal{G}_h\paren{B}, \qqq K_h:= \mathcal{G}_h\paren{K},
\end{equation}
all of which live in $\LL\paren{V_h, V_h^\prime}$ and are uniformly bounded. Under \Cref{ass: B}, $B_h$ induces an inner product on $V_h$, inherited from the one defined in \eqref{eq: inner product in V}
$$
\paren{u_h, v_h}_{V} = \inprod{B u_h}{v_h}_{V^\prime, V} = \inprod{B_h u_h}{v_h}_{V_h^\prime, V_h} \qqq \forall u_h, v_h\in V_h.
$$
The conforming discretization of the problem $Au=b$ reads
\begin{equation}
    \label{eq: conforming discretization}
    A_h u_h = \iota_{V_h}^{\, t} b.
\end{equation}
To investigate the well-posedness of this problem, one approach is to use the notion of uniformly weakly $T_h$-coercive operators. Consider a discrete counterpart $T_h\in \LL\paren{V_h}$ of $T\in \LL\paren{V}$. Then, $A_h$ is called uniformly weakly $T_h$-coercive if
$$
\abs{\inprod{A_h v_h}{T_h v_h}_{V_h^\prime, V_h} + \inprod{K_h v_h}{v_h}_{V_h^\prime, V_h}} \ge c\norm{v_h}_{V}^2 \qqq \forall v_h\in V_h, \forall h\in \mathcal{H}_\ast.
$$
Using \eqref{eq: weakly T coercive} and \eqref{eq: galerkin discretizations}, we rewrite the left-hand side as
\begin{equation}
    \label{eq: continuous and discrete weakly T-coercive}
    \begin{aligned}
        &\inprod{A_h v_h}{T_h v_h}_{V_h^\prime, V_h} + \inprod{K_h v_h}{v_h}_{V_h^\prime, V_h} \\
        &\q = \inprod{A v_h}{T v_h}_{V^\prime, V} + \inprod{K v_h}{v_h}_{V^\prime, V} + \inprod{A v_h}{\paren{T_h - T} v_h}_{V^\prime, V} \\
        &\q = \inprod{B v_h}{v_h}_{V^\prime, V} + \inprod{A v_h}{\paren{T_h - T} v_h}_{V^\prime, V},
    \end{aligned}
\end{equation}
for all $v_h\in V_h$. Generally, $T$ does not leave $V_h$ invariant, i.e., $T\paren{V_h}\not\subset V_h$, and hence one cannot choose $T_h= T \iota_{V_h}$, except when using $T$-conform meshes \cite[Def. 9]{CC2013}. Outside this case, $\inprod{A v_h}{\paren{T_h - T} v_h}_{V^\prime, V}$ need not vanish. Therefore, additional assumptions are required to ensure that $A_h$ is uniformly weakly $T_h$-coercive. Let us introduce the following assumptions on $T$ and $T_h$:

\begin{assumption}{T}
    \label{ass: T}
    The following conditions are used where needed:
    \begin{assumptionitems}
        \item\label{ass: T1}
        $\delta_{T^{\, t}, T}\paren{P}\in \KK\paren{V^\prime, V}$.
        \item\label{ass: T2}
        $\delta_{T, T^{-t}}\paren{B}\in \KK\paren{V, V^\prime}$.
        \item\label{ass: T3}
        $\norm{\delta_{T_h, T}\paren{\iota_{V_h}}}_{\LL\paren{V_h, V}}\to 0$ as $h\to 0$.
    \end{assumptionitems}
\end{assumption}

\Cref{ass: T1,ass: T2} are the hypotheses of \Cref{lem: compact of P and B implies compact of G}. \Cref{ass: T3}, employed in \cite[Cor. 1]{Ciarlet2012} and \cite[Def. 2]{Halla2021}, is the only one needed at the moment. Under this assumption, we have, for any $h\in \mathcal{H}_\ast$ and any $v_h\in V_h$,
\begin{align*}
    \norm{T_h v_h}_{V} \le \norm{\paren{T_h-T}v_h}_V + \norm{T v_h}_V &= \norm{\paren{\iota_{V_h}T_h-T\iota_{V_h}}v_h}_V + \norm{T v_h}_V \\
    &\le \paren{\norm{\delta_{T_h, T}\paren{\iota_{V_h}}}_{\LL\paren{V_h, V}} + \norm{T}_{\LL\paren{V}}}\norm{v_h}_V \\
    &\le \paren{C + \norm{T}_{\LL\paren{V}}}\norm{v_h}_V.
\end{align*}
Hence, $\sup_{h\in \mathcal{H}_\ast}\norm{T_h}_{\LL\paren{V_h}}\le C$. We obtain the following result:

\begin{lemma}
    \label{lem: well-posedness of discrete problem}
    Let $A$ be the operator in \eqref{eq: weakly T coercive}. If \Cref{ass: T3} holds, then
    \begin{enumerate}[label=(\alph*), ref=\thelemma(\alph*)]
        \item \label[lemma]{lem: well-posedness of discrete problem: a}
        $A_h$ is uniformly weakly $T_h$-coercive. 
        \item \label[lemma]{lem: well-posedness of discrete problem: b}
        Additionally, if \Cref{ass: V1} is satisfied and $A$ is injective, then the sesquilinear form induced by $A_h$ is uniformly inf-sup stable for all $h\in \mathcal{H}_\ast$, i.e.,
        $$
        \sup_{v_h\in V_h\setminus\left\{0_{V_h}\right\}} \dfrac{\abs{\inprod{A_h u_h}{v_h}_{V_h^\prime, V_h}}}{\norm{v_h}_V} \ge c\norm{u_h}_V \qqq \forall u_h\in V_h, \forall h\in \mathcal{H}_\ast.
        $$
        Consequently, Problem \eqref{eq: conforming discretization} is well-posed.
    \end{enumerate}
\end{lemma}

\begin{proof}
    \firstproofpart[proof: well-posedness of discrete problem: a]
    From \eqref{eq: continuous and discrete weakly T-coercive} and the triangle inequality, we have
    \begin{align*}
        &\abs{\inprod{A_h v_h}{T_h v_h}_{V_h^\prime, V_h} + \inprod{K_h v_h}{v_h}_{V_h^\prime, V_h}} \\
        &\q \ge \abs{\inprod{B v_h}{v_h}_{V^\prime, V}} - \abs{\inprod{A v_h}{\paren{T_h - T} v_h}_{V^\prime, V}}\\
        &\q \ge \paren{1 - \norm{A}_{\LL\paren{V, V^\prime}}\norm{\delta_{T_h, T}\paren{\iota_{V_h}}}_{\LL\paren{V_h, V}}}\norm{v_h}^2_V, 
    \end{align*}
    for all $v_h\in V_h$. \Cref{ass: T3} then gives $1 - \norm{A}_{\LL\paren{V, V^\prime}}\norm{\delta_{T_h, T}\paren{\iota_{V_h}}}_{\LL\paren{V_h, V}}\ge \frac{1}{2}$ for all $h\in \mathcal{H}_\ast$. 
    \nextproofpart[proof: well-posedness of discrete problem: b]
    Since $A$ is a Fredholm operator of index 0, it is an isomorphism under the injectivity assumption. This, together with the first assertion, \Cref{ass: V1}, and $\sup_{h\in \mathcal{H}_\ast}\norm{T_h}_{\LL\paren{V_h}} \le C$, implies that the sesquilinear form induced by $A_h$ is uniformly inf-sup stable. The proof is almost the same as that of \cite[Lem. 3.3]{Chaaban2025}. Using the discrete Banach--Ne{\v c}as--Babu{\v s}ka theorem \cite[Thm. 26.6]{EG2021}, we then conclude the well-posedness of Problem \eqref{eq: conforming discretization}.
\end{proof}

The following result, which is another application of \Cref{ass: T3}, plays an essential role in the subsequent analysis.

\begin{lemma}
    \label{lem: properties of Th inverse}
    Assume that \Cref{ass: T3} holds. Then, $T_h$ induces a uniformly inf-sup stable sesquilinear form for all $h\in \mathcal{H}_\ast$. Moreover,
    $$
    \lim_{h\to 0} \norm{\delta_{T_h^{-1}, T^{-1}}\paren{\iota_{V_h}}}_{\LL\paren{V_h, V}} = 0.
    $$
\end{lemma}

\begin{proof}
    The first assertion, which was established in \cite[Lem. 1]{Halla2021}, is equivalent to $\sup_{h\in \mathcal{H}_\ast} \norm{T_h^{-1}}_{\LL\paren{V_h}}\le C$. Combining with \eqref{eq: generalized derivation 2}, we have
    $$
    \norm{\delta_{T_h^{-1}, T^{-1}}\paren{\iota_{V_h}}}_{\LL\paren{V_h, V}}\le C\norm{\delta_{T_h, T}\paren{\iota_{V_h}}}_{\LL\paren{V_h, V}}.
    $$
    Letting $h\to 0$ and using \Cref{ass: T3}, we obtain the result.
\end{proof}

\subsection{The main result}
\label{subsec: The main result}

Analogous to the continuous case, consider an isomorphism $P_h\in \LL\paren{V_h^\prime, V_h}$. Here, we do not require that $P_h^{-1} = \mathcal{G}_h\paren{P^{-1}}$. Premultiplying \eqref{eq: conforming discretization} by $P_h$, we obtain a discretization of Problem \eqref{eq: problem statement}
\begin{equation}
    \label{eq: discrete problem statement}
    P_h A_h u_h = P_h \iota_{V_h}^{\, t} b. 
\end{equation}
Set $L_h:= P_h A_h, G_h:=P_hB_h$, and $H_h:= \frac{1}{2}\paren{G_h + G_h^\ast}$. They all live in $\LL\paren{V_h}$ and serve as the discrete counterparts of $L, G$, and $H$, respectively. We introduce the following assumptions on $P$ and $P_h$:

\begin{assumption}{P}
    \label{ass: P}    
    The following conditions are used where needed:
    \begin{assumptionitems}
        \item\label{ass: P1}
        $P_h$ is uniformly bounded for all $h\in \mathcal{H}_\ast$, i.e., $\sup_{h\in \mathcal{H}_\ast}\norm{P_h}_{\LL\paren{V_h^\prime, V_h}}\le C$.
        \item\label{ass: P2}
        $P_h$ induces a uniformly inf-sup stable sesquilinear form for all $h\in \mathcal{H}_\ast$, i.e.,
        $$
        \sup_{v_h^\prime \in V_h^\prime\setminus\left\{0_{V_h^\prime}\right\}}\dfrac{\abs{\inprod{v_h^\prime}{P_h u_h^\prime}_{V_h^\prime, V_h}}}{\norm{v_h^\prime}_{V_h^\prime}} \ge c\norm{u_h^\prime}_{V_h^\prime} \qq \forall u_h^\prime \in V_h^\prime, \forall h\in \mathcal{H}_\ast.
        $$
        \item\label{ass: P4}
        The approximation numbers of $P_h - P_h^{\, t}$ uniformly converge to $0$, i.e., 
        $$
        \lim_{i\to \infty} \sup_{h\in \mathcal{H}_\ast} s_i\paren{P_h - P_h^{\, t}} = 0.
        $$
        \item\label{ass: P5}
        Whenever $\norm{v_h-v}_V\to 0$ as $h\to 0$ for some $v\in V$, assume that
        $$
        \lim_{h\to 0}\norm{P_h^{-1}v_h - \iota_{V_h}^{\, t}P^{-1}v_h}_{V_h^\prime} = 0.
        $$
        \item\label{ass: P6}
        Whenever $\norm{v_h-v}_V\to 0$ as $h\to 0$ for some $v\in V$, assume that
        $$
        \lim_{h\to 0}\norm{P_h^{-t}v_h - \iota_{V_h}^{\, t}P^{-t}v_h}_{V_h^\prime} = 0.
        $$
        \item\label{ass: P7}
        With $\delta_{T^{-1}, T^{-t}}\paren{P^{-1}} \in \LL\paren{V, V^\prime}$ and $\delta_{T_h^{-1}, T_h^{-t}}\paren{P_h^{-1}} \in \LL\paren{V_h, V_h^\prime}$, assume that
        $$
        \lim_{h\to 0}\norm{P_h\left[\delta_{T_h^{-1}, T_h^{-t}}\paren{P_h^{-1}} - \mathcal{G}_h\paren{\delta_{T^{-1}, T^{-t}}\paren{P^{-1}}}\right]}_{\LL\paren{V_h}} = 0.
        $$
    \end{assumptionitems}
\end{assumption}

An example satisfying \Cref{ass: T,ass: P} is \Cref{ex: second kind operator equations}. We also note that \Cref{ass: P2} follows from either \Cref{ass: P5} or \ref{ass: P6}. For instance, the triangle inequality yields
$$
\norm{P_h^{-1}v_h}_{V_h^\prime} \le \norm{P_h^{-1}v_h - \iota_{V_h}^{\, t}P^{-1}v_h}_{V_h^\prime}  + \norm{P^{-1}}_{\LL\paren{V, V^\prime}}\norm{v_h}_{V}.
$$
\Cref{ass: P5} thus implies $\norm{P_h^{-1}v_h}_{V_h^\prime}\to 0$ whenever $v_h\to 0_V$ as $h\to 0$. It is then elementary to show that
$$
\sup_{h\in \mathcal{H}_\ast}\norm{P_h^{-1}}_{\LL\paren{V_h, V_h^\prime}}\le C,
$$
which is \Cref{ass: P2}. Nevertheless, this assumption is retained to state some results, such as \Cref{lem: M(F) < 1,lem: Lh-2 is uniformly bounded}, under minimal hypotheses.

We now apply GMRES to Problem \eqref{eq: discrete problem statement} with initial residual $r_{0,h}\in V_h\setminus \left\{0_{V_h}\right\}$. To indicate mesh dependence, write
$$
r_{i,h} := r_i^{L_h, r_{0,h}} \qqq \forall i\in \N.
$$
If $L_h$ is injective and there exists an isomorphism $F_h\in \LL\paren{V_h}$ satisfying $M_{F_h}<1$, then \Cref{lem: blechta result} applies, as $L_h^2-F_h$ is automatically compact, and gives
$$
\paren{\dfrac{\norm{r^{L_h^2, r_{0, h}}_{i}}_{V}}{\norm{r_{0, h}}_{V}}}^{1/i} \le M_{F_h} + \paren{1+M_{F_h}}\norm{L_h^{-2}}_{\LL\paren{V_h}}\paren{\dfrac{1}{i}\sum_{j=1}^i s_j\paren{L_h^2-F_h}},
$$
for all $i\in \N$. Together with the discrete counterpart of \eqref{eq: relation between L^2 and L}, this yields
\begin{equation}
    \label{eq: raw gmres convergence discrete level}
    \paren{\dfrac{\norm{r_{2i, h}}_{V}}{\norm{r_{0, h}}_{V}}}^{1/i} \le M_{F_h} + \paren{1+M_{F_h}}\norm{L_h^{-2}}_{\LL\paren{V_h}}\paren{\dfrac{1}{i}\sum_{j=1}^i s_j\paren{L_h^2-F_h}},
\end{equation}
for all $i\in \N$, providing explicit convergence estimates at even iterations. However, the bound in \eqref{eq: raw gmres convergence discrete level} is not necessarily uniform with respect to $h$. To obtain a mesh-independent result, it thus suffices to require
\begin{align}
    &\sup_{h\in \mathcal{H}_\ast}\norm{L_h^{-2}}_{\LL\paren{V_h}} \le C, \label{eq: sup norm L_h^-2}\\
    &\sup_{h\in \mathcal{H}_\ast}M_{F_h} < 1, \label{eq: sup M_h}\\
    &\lim_{i\to \infty} \sup_{h\in \mathcal{H}_\ast} \paren{\dfrac{1}{i}\sum_{j=1}^i s_j\paren{L_h^2-F_h}} = 0. \label{eq: final term before proving}
\end{align}
These conditions will be established later in \Cref{lem: M(F) < 1,lem: Lh-2 is uniformly bounded,lem: s(Lh2-Hh2) to 0}, respectively. For any $i\in \N$, denote
$$
\varrho_{i} := \sup_{h\in \mathcal{H}_\ast} \paren{\dfrac{\norm{r_{i, h}}_{V}}{\norm{r_{0, h}}_{V}}}^{1/i}.
$$
We end up with the following result, which provides a mesh-independent upper bound on what may be viewed as a uniform asymptotic convergence factor.

\begin{theorem}
    \label{theo: gmres convergence discrete level}
    Let $A$ be the operator in \eqref{eq: weakly T coercive}, with $A_h, B_h$, and $K_h$ defined in \eqref{eq: galerkin discretizations}.
    \begin{enumerate}[label=(\alph*), ref=\thelemma(\alph*)]
        \item \label[theorem]{theo: gmres convergence discrete level: a}
        Assume that \Cref{ass: B} and \eqref{eq: sup norm L_h^-2} hold, and there exists an isomorphism $F_h$ that satisfies \eqref{eq: sup M_h}--\eqref{eq: final term before proving}. Then, for any $r_{0, h}\in V_h\setminus\left\{0_{V_h}\right\}\, \paren{h\in \mathcal{H}_\ast}$, the residuals generated when GMRES is applied to Problem \eqref{eq: discrete problem statement} satisfy
        $$
        \limsup_{i\to\infty} \varrho_i \le \sqrt{M_\ast},
        $$
        where $M_\ast:=\sup_{h\in \mathcal{H}_\ast}M_{F_h}$.
        \item \label[theorem]{theo: gmres convergence discrete level: b}
        If \Cref{ass: B,ass: V,ass: T,ass: P} hold and $A$ is injective, then \eqref{eq: sup norm L_h^-2} holds, and there exists an isomorphism $F_h$ satisfying \eqref{eq: sup M_h}--\eqref{eq: final term before proving}.
    \end{enumerate}  
\end{theorem}

\begin{proof}
    Consider the first assertion. Taking the supremum over $h\in \mathcal{H}_\ast$ in \eqref{eq: raw gmres convergence discrete level}, then letting $i\to \infty$, and using \eqref{eq: sup norm L_h^-2}--\eqref{eq: final term before proving}, we obtain $\limsup_{i\to\infty} \varrho_{2i}^2 \le M_\ast$. Since $\varrho_{2i}\ge 0$ for all $i\in \N$, this gives
    \begin{equation}
        \label{eq: gmres convergence discrete level 1}
        \limsup_{i\to\infty} \varrho_{2i} \le \sqrt{M_\ast}.
    \end{equation}
    It remains to pass from even to odd indices. Note that the residual norms are non-increasing, i.e., $\norm{r_{2i+1, h}}_{V} \le \norm{r_{2i, h}}_{V}$ for all $i\in \left\{0\right\}\cup \N$. Therefore, 
    \begin{align*}
        \varrho_{2i+1} \le \sup_{h\in \mathcal{H}_\ast} \paren{\dfrac{\norm{r_{2i, h}}_{V}}{\norm{r_{0, h}}_{V}}}^{1/\paren{2i+1}} &= \sup_{h\in \mathcal{H}_\ast} \left[\paren{\dfrac{\norm{r_{2i, h}}_{V}}{\norm{r_{0, h}}_{V}}}^{1/\paren{2i}}\right]^{\paren{2i}/\paren{2i+1}} \\
        &= \left[\sup_{h\in \mathcal{H}_\ast} \paren{\dfrac{\norm{r_{2i, h}}_{V}}{\norm{r_{0, h}}_{V}}}^{1/\paren{2i}}\right]^{\paren{2i}/\paren{2i+1}} \\
        &= \varrho_{2i}^{\paren{2i}/\paren{2i+1}},
    \end{align*}
    for all $i\in \N$. Using once more that $\varrho_{2i}\ge 0$ for all $i\in \N$, together with \eqref{eq: gmres convergence discrete level 1} and $\frac{2i}{2i+1}\to 1$ as $i\to \infty$, we get
    $$
    \limsup_{i\to \infty} \varrho_{2i}^{\paren{2i}/\paren{2i+1}} \le \sqrt{M_{\ast}}.
    $$
    Consequently, 
    $$
    \limsup_{i\to\infty} \varrho_{2i+1} \le \sqrt{M_\ast}.
    $$
    Combining this with \eqref{eq: gmres convergence discrete level 1}, we obtain the result. The second assertion follows from \Cref{lem: M(F) < 1,lem: Lh-2 is uniformly bounded,lem: s(Lh2-Hh2) to 0}. 
\end{proof}

Before turning to operator preconditioning and Maxwell problems in \Cref{sec: Operator preconditioning,sec: Examples from Maxwell problems}, we illustrate \Cref{theo: gmres convergence discrete level} with a simple example.

\begin{example}
    \label{ex: second kind operator equations}
    Consider the special case where $T=I_V$ and $G= \theta I_V$ with $\theta\in \R\setminus \left\{0\right\}$. Equivalently, the preconditioner is $P=\theta B^{-1}$. For discretization, take $T_h = I_{V_h}$ and $G_h = \theta I_{V_h}$. The latter is equivalent to $P_h = \theta B_h^{-1}$. In this case, $P_h^{-1} = \mathcal{G}_h\paren{P^{-1}}$, and \Cref{ass: T,ass: P} are immediate. 
    
    Since $G_h=H_h = \theta I_{V_h}$, we may take $\mathcal{S}_h=0_{\LL\paren{V_h}}$ in \eqref{eq: M(F) < 1 1} below. \Cref{lem: M(F) < 1} then yields $F_h = \theta^2 I_{V_h}$, so that $M_\ast = 0$ by \eqref{eq: linear reduction factor}. Under \Cref{ass: B,ass: V} and the injectivity of $A$, \Cref{lem: Lh-2 is uniformly bounded,lem: s(Lh2-Hh2) to 0} establish \eqref{eq: sup norm L_h^-2} and \eqref{eq: final term before proving}, respectively. \Cref{theo: gmres convergence discrete level} thus gives $\limsup_{i\to\infty} \varrho_i = \lim_{i\to\infty} \varrho_i = 0$.
\end{example}

\begin{remark}
    \label{rem: uniform R-superlinear convergence}
    For any $h\in \mathcal{H}_\ast$ and any $r_{0, h}\in V_h\setminus\left\{0_{V_h}\right\}$, GMRES terminates after finite iterations in exact arithmetic. In particular, there exists $j\in \N, j\le \operatorname{dim} V_h$ such that $r_{i,h}=0_{V_h}$ for all $i\ge j$. Therefore, the convergence of residual norms is always R-superlinear. Consequently,
    $$
    \sup_{h\in \mathcal{H}_\ast} \limsup_{i\to \infty} \paren{\dfrac{\norm{r_{i, h}}_{V}}{\norm{r_{0, h}}_{V}}}^{1/i} = 0.
    $$
    Since $j$ need not be uniformly bounded, this identity provides no mesh-independent convergence estimate. By interchanging the order of $\sup_{h\in \mathcal{H}_\ast}$ and $\limsup_{i\to \infty}$, \Cref{theo: gmres convergence discrete level: a} instead yields a mesh-independent result
    $$
    \limsup_{i\to\infty} \varrho_i = \limsup_{i\to \infty} \sup_{h\in \mathcal{H}_\ast} \paren{\dfrac{\norm{r_{i, h}}_{V}}{\norm{r_{0, h}}_{V}}}^{1/i} \le \sqrt{M_\ast}.
    $$
\end{remark}

\begin{remark}
    \label{rem: bounded iteration number}
    \Cref{theo: gmres convergence discrete level: a} ensures that on sufficiently fine meshes, the number of iterations needed to make the relative residual norm not exceed any prescribed $\varepsilon_{\mathrm{tol}}$ is uniformly bounded. Indeed, for any $\rho\in \paren{\sqrt{M_\ast}, 1}$, there exists $j^\prime\in \N$, independent of $h$, such that $\varrho_i\le \rho$ for all $i\ge j^\prime$. Therefore,
    $$
    \dfrac{\norm{r_{i, h}}_{V}}{\norm{r_{0, h}}_{V}} \le \rho^i \qqq \forall i\ge j^\prime, \forall h\in \mathcal{H}_\ast.
    $$
    In other words, the relative residual norm decays at least geometrically with any rate $\rho\in \paren{\sqrt{M_\ast}, 1}$. Hence, for any $\varepsilon_{\mathrm{tol}}\in \paren{0, 1}$, whenever $i\ge \max\left\{j^\prime, \left\lceil\frac{\log \varepsilon_{\mathrm{tol}}}{\log \rho}\right\rceil\right\}$, we have
    $$
    \dfrac{\norm{r_{i, h}}_{V}}{\norm{r_{0, h}}_{V}}\le \rho^i \le \varepsilon_{\mathrm{tol}} \qqq \forall h\in \mathcal{H}_\ast.
    $$
\end{remark}

\subsection{Matrix representation}
\label{subsec: Matrix representation}

We write the linear system induced from Problem \eqref{eq: discrete problem statement} and give convergence estimates for weighted and Euclidean GMRES applied to it. Let $\Phi := \left\{\phi_1, \phi_2, \ldots, \phi_{m}\right\}$ be a basis of $V_h$, with $m:=\operatorname{dim} V_h$, and $\mathsf{C}_{\Phi}: V_h \to \C^{m}$ the associated coordinate map 
$$
\mathsf{C}_{\Phi} \paren{v_h} := \mathbf{v} \qqq \forall v_h\in V_h,
$$
where $\mathbf{v}\in \C^{m}$ is the coefficient vector of $v_h\in V_h$ with respect to $\Phi$. Let $\mathbf{B}$ be the Galerkin matrix of $B_h$, i.e.,
$$
\left[\mathbf{B}\right]_{ij} := \inprod{B_h \phi_j}{\phi_i}_{V_h^\prime, V_h} \qqq \forall i,j\in \left\{1,2,\ldots, m\right\}.
$$
Since $B_h$ induces the inner product on $V_h$, $\mathbf{B}$ is the Gram matrix of $\Phi$, i.e., 
$$
\paren{u_h, v_h}_{V} = \mathbf{v}^{\mathrm{H}}\mathbf{B}\mathbf{u} \qqq \forall u_h, v_h\in V_h,
$$
where $\mathbf{v}^{\mathrm{H}} := \overline{\mathbf{v}}^\top$ denotes the conjugate transpose of $\mathbf{v}$. We therefore equip $\C^{m}$ with the inner product 
\begin{equation}
    \label{eq: B weighted inner product}
    \paren{\mathbf{u}, \mathbf{v}}_{\mathbf{B}} := \mathbf{v}^{\mathrm{H}}\mathbf{B}\mathbf{u} \qqq \forall \mathbf{u}, \mathbf{v}\in \C^{m}.
\end{equation}
With this choice, $\mathsf{C}_{\Phi}$ is unitary, i.e., $\paren{\mathsf{C}_{\Phi} \paren{u_h}, \mathsf{C}_{\Phi} \paren{v_h}}_{\mathbf{B}} = \paren{u_h, v_h}_{V}$ for all $u_h, v_h \in V_h$. Next, define the Galerkin matrices
$$
\left[\mathbf{A}\right]_{ij} := \inprod{A_h \phi_j}{\phi_i}_{V_h^\prime, V_h},\qqq \left[\mathbf{P}^{-1}\right]_{ij} := \inprod{P_h^{-1} \phi_j}{\phi_i}_{V_h^\prime, V_h},
$$
and the load vector
$$
\left[\mathbf{b}\right]_i := \inprod{\iota_{V_h}^{\, t} b}{\phi_i}_{V_h^\prime, V_h},
$$
for all $i, j\in \left\{1, 2, \ldots, m\right\}$. Then, $\mathbf{P}$ and $\mathbf{L}:=\mathbf{PA}$ are the matrices of $P_h$ and $L_h$, respectively. The linear system induced from Problem \eqref{eq: discrete problem statement} reads
\begin{equation}
    \label{eq: matrix problem statement}
    \mathbf{Lu} = \mathbf{Pb}.
\end{equation}
Under the hypotheses of \Cref{lem: well-posedness of discrete problem: b}, this system is uniquely solvable for all $h\in \mathcal{H}_\ast$. 

Turning to the convergence estimate, denote by $\mathbf{F}$ the matrix of $F_h$. Since $\mathsf{C}_{\Phi}$ is unitary, we have 
$$
\sup_{h\in \mathcal{H}_\ast} M_{\mathbf{F}} = \sup_{h\in \mathcal{H}_\ast} M_{F_h},
$$
and $\mathbf{r}_{i, h} := \mathsf{C}_{\Phi} \paren{r_{i, h}}\, \paren{i\in \N}$ are precisely the residuals generated by applying weighted GMRES to Problem \eqref{eq: matrix problem statement} with initial residual $\mathbf{r}_{0, h} := \mathsf{C}_{\Phi} \paren{r_{0, h}}$. For any $i\in \N$, set
$$
\varrho_i^{\Phi}:=\sup_{h\in \mathcal{H}_\ast} \paren{\dfrac{\norm{\mathbf{r}_{i, h}}_{\mathbf{B}}}{\norm{\mathbf{r}_{0, h}}_{\mathbf{B}}}}^{1/i}.
$$
We obtain the following corollary:

\begin{corollary}
    \label{cor: gmres convergence matrix level}
    Under the hypotheses of \Cref{theo: gmres convergence discrete level: a}, the residuals generated by applying weighted GMRES to Problem \eqref{eq: matrix problem statement} satisfy $\limsup_{i\to\infty} \varrho_i^{\Phi} \le \sqrt{M_\ast}$.
\end{corollary}

In practice, Euclidean GMRES is usually implemented. Starting from $\mathbf{r}_{0,h}$, the resulting residuals satisfy
\begin{equation}
    \label{eq: euclidean gmres}
    \norm{\widetilde{\mathbf{r}}_{i,h}}_2 := \min_{p\in \mathcal{P}_i, p\paren{0}=1} \norm{p\paren{\mathbf{L}}\mathbf{r}_{0,h}}_2 \qqq \forall i\in \N.
\end{equation}
Notably, it remains unclear whether a mesh-independent convergence estimate for Euclidean GMRES holds under the present assumptions. The following estimates are derived from \Cref{cor: gmres convergence matrix level} and \Cref{rem: bounded iteration number}, using the argument in \cite[Eq. (33)]{SS2007} and the proof of \cite[Thm. 3]{EJ2021}. 

Under \Cref{ass: B}, $\mathbf{B}$ is Hermitian positive definite. It is well known that (see, for instance, \cite[Chap. I, Sect. 6.10, Eq. (6.73)]{Kato1995})
\begin{equation}
    \label{eq: norm equivalence}
    \lambda_{\min}\paren{\mathbf{B}} = \min_{\mathbf{v}\in \mathbb{C}^m\setminus \left\{\bm{0}\right\}} \dfrac{\norm{\mathbf{v}}^2_{\mathbf{B}}}{\norm{\mathbf{v}}^2_2}, \qqq \lambda_{\max}\paren{\mathbf{B}} = \max_{\mathbf{v}\in \mathbb{C}^m\setminus \left\{\bm{0}\right\}} \dfrac{\norm{\mathbf{v}}^2_{\mathbf{B}}}{\norm{\mathbf{v}}^2_2},
\end{equation}
where $\lambda_{\min}\paren{\mathbf{B}}$ and $\lambda_{\max}\paren{\mathbf{B}}$ denote the smallest and largest eigenvalues of $\mathbf{B}$, respectively. The Euclidean condition number is then defined as
$$
\kappa_2\paren{\mathbf{B}} := \norm{\mathbf{B}}_2\norm{\mathbf{B}^{-1}}_2 = \dfrac{\lambda_{\max}\paren{\mathbf{B}}}{\lambda_{\min}\paren{\mathbf{B}}}.
$$
Combining the minimization property of Euclidean GMRES in \eqref{eq: euclidean gmres} with \eqref{eq: norm equivalence}, we obtain
$$
\dfrac{\norm{\widetilde{\mathbf{r}}_{i,h}}_2}{\norm{\mathbf{r}_{0,h}}_2}\le \dfrac{\norm{\mathbf{r}_{i, h}}_{2}}{\norm{\mathbf{r}_{0,h}}_2} \le \sqrt{\kappa_2\paren{\mathbf{B}}}\, \dfrac{\norm{\mathbf{r}_{i, h}}_{\mathbf{B}}}{\norm{\mathbf{r}_{0, h}}_{\mathbf{B}}} \qqq \forall i\in \N,
$$
which yields the following corollary: 

\begin{corollary}
    \label{cor: euclidean gmres}
    Under the hypotheses of \Cref{theo: gmres convergence discrete level: a}, the following results hold for the residuals generated by applying Euclidean GMRES to Problem \eqref{eq: matrix problem statement}.
    \begin{enumerate}[label=(\alph*), ref=\thelemma(\alph*)]
        \item \label[corollary]{cor: euclidean gmres: a}
        If $\sup_{h\in \mathcal{H}_\ast}\kappa_2\paren{\mathbf{B}}< \infty$, then
        $$
        \limsup_{i\to \infty} \sup_{h\in \mathcal{H}_\ast} \paren{\dfrac{\norm{\widetilde{\mathbf{r}}_{i, h}}_{2}}{\norm{\mathbf{r}_{0, h}}_{2}}}^{1/i} \le \limsup_{i\to\infty} \varrho_i^{\Phi} \le \sqrt{M_\ast}.
        $$
        Consequently, for any $\rho\in \paren{\sqrt{M_\ast}, 1}$, there exists $j^\prime\in \N$, independent of $h$, such that for any $\varepsilon_{\mathrm{tol}}\in \paren{0, 1}$, whenever $i\ge \max\left\{j^\prime, \left\lceil\frac{\log \varepsilon_{\mathrm{tol}}}{\log \rho}\right\rceil\right\}$, we have
        $$
        \dfrac{\norm{\widetilde{\mathbf{r}}_{i,h}}_2}{\norm{\mathbf{r}_{0,h}}_2}\le \rho^i \le \varepsilon_{\mathrm{tol}} \qqq \forall h\in \mathcal{H}_\ast.
        $$
        \item \label[corollary]{cor: euclidean gmres: b}
        Without assuming that $\sup_{h\in \mathcal{H}_\ast}\kappa_2\paren{\mathbf{B}}< \infty$, for any $\rho\in \paren{\sqrt{M_\ast}, 1}$, there exists $j^\prime\in \N$, independent of $h$, such that
        $$
        \dfrac{\norm{\widetilde{\mathbf{r}}_{i,h}}_2}{\norm{\mathbf{r}_{0,h}}_2}\le \sqrt{\kappa_2\paren{\mathbf{B}}}\, \rho^i \qqq \forall i\ge j^\prime, \forall h\in \mathcal{H}_\ast.
        $$
        If there exists $\alpha >0$, independent of $h$, such that $\sqrt{\kappa_2\paren{\mathbf{B}}}\le C h^{-\alpha}$ for all $h\in \mathcal{H}_\ast$, then for any $\varepsilon_{\mathrm{tol}}\in \paren{0, 1}$, whenever
        $$
        i\ge \max\left\{j^\prime, \left\lceil\frac{\log \paren{C/\varepsilon_{\mathrm{tol}}} + \alpha\log\paren{1/h}}{\abs{\log \rho}}\right\rceil\right\},
        $$
        we have
        $$
        \dfrac{\norm{\widetilde{\mathbf{r}}_{i,h}}_2}{\norm{\mathbf{r}_{0,h}}_2}\le C h^{-\alpha}\rho^i \le \varepsilon_{\mathrm{tol}} \qqq \forall h\in \mathcal{H}_\ast.
        $$
    \end{enumerate}
\end{corollary}

Notably, $\alpha$ depends on $V_h$, the basis $\Phi$, and the Gram matrix $\mathbf{B}$. For the two applications in \Cref{sec: Examples from Maxwell problems}, we will see that $\sqrt{\kappa_2\paren{\mathbf{B}}}\le C h^{-1}$ for all $h\in \mathcal{H}_\ast$.

\subsection{Proof of three main ingredients}
\label{subsec: Proof of three main ingredients}

This subsection is devoted to proving \eqref{eq: sup norm L_h^-2}--\eqref{eq: final term before proving}. We begin with the first two results.

\begin{lemma}
    \label{lem: Lh-2 is uniformly bounded}
    Assume that \Cref{ass: V1,ass: T3,ass: P2} hold and $A$ is injective. Then, $\sup_{h\in \mathcal{H}_\ast}\norm{L_h^{-2}}_{\LL\paren{V_h}} \le C$.
\end{lemma}

\begin{proof}
    From \Cref{lem: well-posedness of discrete problem: b}, the sesquilinear form induced by $A_h$ is uniformly inf-sup stable. Combining with \Cref{ass: P2}, we obtain
    \begin{align*}
        c\norm{u_h}_V \le \sup_{v_h\in V_h\setminus\left\{0_{V_h}\right\}} \dfrac{\abs{\inprod{A_h u_h}{v_h}_{V_h^\prime, V_h}}}{\norm{v_h}_V} &= \sup_{v_h\in V_h\setminus\left\{0_{V_h}\right\}} \dfrac{\abs{\inprod{P_h^{-1}L_h u_h}{v_h}_{V_h^\prime, V_h}}}{\norm{v_h}_V} \\
        &= \norm{P_h^{-1} L_h u_h}_{V_h^\prime} \le C \norm{L_h u_h}_V, 
    \end{align*}
    for all $u_h\in V_h$. Thus, $L_h$ induces a uniformly inf-sup stable sesquilinear form, and hence $\sup_{h\in \mathcal{H}_\ast}\norm{L_h^{-1}}_{\LL\paren{V_h}} \le C$. Therefore, 
    $$
    \sup_{h\in \mathcal{H}_\ast}\norm{L_h^{-2}}_{\LL\paren{V_h}} \le \sup_{h\in \mathcal{H}_\ast}\norm{L_h^{-1}}^2_{\LL\paren{V_h}} = \paren{\sup_{h\in \mathcal{H}_\ast}\norm{L_h^{-1}}_{\LL\paren{V_h}}}^2 \le C.
    $$
    The conclusion follows.
\end{proof}

\begin{lemma}
    \label{lem: M(F) < 1}
    If \Cref{ass: B,ass: P1,ass: P2,ass: P4} hold, then there exists $\nu\in \N$ and $\varrho>0$, independent of $h$, and $\mathcal{S}_h\in \LL\paren{V_h}\, \paren{h\in \mathcal{H}_\ast}$, such that the orthogonal projection $\Pi_{\paren{\operatorname{ker}\mathcal{S}_h}^\perp}\in \LL\paren{V_h}$ onto $\paren{\operatorname{ker}\mathcal{S}_h}^\perp$ satisfies 
    $$
    \operatorname{rank}\paren{\Pi_{\paren{\operatorname{ker}\mathcal{S}_h}^\perp}} < \nu \qqq \forall h\in \mathcal{H}_\ast,
    $$
    while the operator $F_h = H_h^2+\varrho \Pi_{\paren{\operatorname{ker}\mathcal{S}_h}^\perp} \in \LL\paren{V_h}$ is uniformly bounded for all $h\in \mathcal{H}_\ast$ and satisfies
    $$
    \paren{F_h v_h, v_h}_V \ge c\norm{v_h}^2_V \qqq \forall v_h\in V_h, \forall h\in \mathcal{H}_\ast.
    $$
    In particular, we have $\sup_{h\in \mathcal{H}_\ast}M_{F_h} < 1$.
\end{lemma}

\begin{proof}
    The proof is similar to that in the continuous case. By \Cref{ass: B}, we have $G_h^\ast = P_h^{\, t} B_h$, and thus $G_h-H_h=\frac{1}{2}\paren{P_h-P_h^{\, t}}B_h$. \Cref{lem: approximation number: b} gives
    $$
    s_{i}\paren{G_h-H_h} \le \frac{1}{2}s_i\paren{P_h - P_h^{\, t}}\norm{B_h}_{\LL\paren{V_h, V_h^\prime}} \qqq \forall i\in \N.
    $$
    Combining with \Cref{ass: P4} and the uniform boundedness of $B_h$, we obtain
    \begin{equation}
        \label{eq: s(Gh2-Hh2) to 0 1}
        \lim_{i\to \infty} \sup_{h\in \mathcal{H}_\ast} s_i\paren{G_h-H_h} = 0.
    \end{equation}
    Therefore, for any $\delta>0$, there exists $\nu\in \N$ such that $\sup_{h\in \mathcal{H}_\ast} s_\nu\paren{G_h-H_h} < \delta$. It follows from \eqref{eq: approximation numbers} that for any $h\in \mathcal{H}_\ast$, we can find $\mathcal{S}_h\in \LL\paren{V_h}$ with
    \begin{equation}
        \label{eq: M(F) < 1 1}
        \operatorname{rank} \mathcal{S}_h < \nu, \qqq \norm{\paren{G_h - H_h} - \mathcal{S}_h}_{\LL\paren{V_h}} < 2\delta.
    \end{equation}
    Following the rank identity in the proof of \Cref{lem: M(H^2)<1}, we obtain 
    $$
    \operatorname{rank}\paren{\Pi_{\paren{\operatorname{ker}\mathcal{S}_h}^\perp}} = \operatorname{rank} \mathcal{S}_h < \nu.
    $$
    This proves the first assertion. 
    
    For the second assertion, \Cref{ass: P1} ensures the uniform boundedness of $H_h$, and hence of $F_h$. By \Cref{ass: P2} and the uniform coercivity of $B_h$, the sesquilinear form induced by $G_h$ is uniformly inf-sup stable. Together with the latter inequality in \eqref{eq: M(F) < 1 1}, this implies
    \begin{align*}
        \norm{H_h v^0_h}_{V} \ge \norm{G_h v^0_h}_{V} - \norm{\paren{G_h-H_h}v^0_h}_{V} &\ge c\norm{v^0_h}_{V} - \norm{\left[\paren{G_h - H_h} - \mathcal{S}_h\right]v^0_h}_{V}\\
        &\ge \paren{c-2\delta}\norm{v^0_h}_V,
    \end{align*}
    for all $v^0_h\in \operatorname{ker} \mathcal{S}_h$. As in the continuous case, we choose $\delta < \frac{c}{2}$. Now decompose
    $$
    V_h = \operatorname{ker} \mathcal{S}_h \oplus \paren{\operatorname{ker} \mathcal{S}_h}^\perp,
    $$
    and write $v_h=v_h^0+v_h^\perp$ with $v^0_h\in \operatorname{ker} \mathcal{S}_h$ and $v^\perp_h\in \paren{\operatorname{ker} \mathcal{S}_h}^\perp$. Repeating the argument in the proof of \Cref{lem: M(H^2)<1}, we obtain
    \begin{align*}
        \paren{F_h v_h, v_h}_V &\ge \paren{\dfrac{1}{2}\norm{H_h v^0_h}^2_V - \norm{H_h v_h^\perp}^2_V} + \varrho \norm{v_h^\perp}^2_V \\
        &\ge c\norm{v^0_h}^2_V +\paren{\varrho - \norm{H_h}^2_{\LL\paren{V_h}}}\norm{v^\perp_h}^2_V,
    \end{align*}
    for all $v_h \in V_h$.
    The second assertion follows by choosing $\varrho > \sup_{h\in \mathcal{H}_\ast}\norm{H_h}^2_{\LL\paren{V_h}}$. For the last assertion, we apply \eqref{eq: coercive implies M_A<1} and take the supremum over $h\in \mathcal{H}_\ast$.
\end{proof}

It remains to prove \eqref{eq: final term before proving}. By splitting $L_h^2-F_h = \paren{L_h^2 - G_h^2} + \paren{G_h^2 - H_h^2} - \varrho\Pi_{\paren{\operatorname{ker}\mathcal{S}_h}^\perp}$, and then applying \Cref{lem: approximation number: c,lem: M(F) < 1}, we get
\begin{equation}
    \label{eq: s(Lh2-Hh2) le s(Lh2-Gh2) + s(Gh2-Hh2)}
    \begin{aligned}
        s_{i+j+\nu - 2}\paren{L_h^2-F_h} &\le s_i\paren{L_h^2-G_h^2} + s_j\paren{G_h^2 - H_h^2} + \varrho s_\nu\paren{\Pi_{\paren{\operatorname{ker}\mathcal{S}_h}^\perp}} \\
        &= s_i\paren{L_h^2-G_h^2} + s_j\paren{G_h^2 - H_h^2},
    \end{aligned}
\end{equation}
for all $i, j\in \N$. 

\begin{lemma}
    \label{lem: s(Gh2-Hh2) to 0}
    Assume that \Cref{ass: B,ass: P1,ass: P4} hold. Then, we have
    $$
    \lim_{j\to \infty} \sup_{h\in \mathcal{H}_\ast} s_j\paren{G_h^2 -H_h^2} = 0.
    $$
\end{lemma}

\begin{proof}
    Write $G_h^2 -H_h^2 = G_h\paren{G_h-H_h} + \paren{G_h-H_h}H_h$. By using \Cref{lem: approximation number: b,lem: approximation number: c}, we have
    \begin{align*}
        s_{2j-1}\paren{G_h^2 -H_h^2}&\le s_j\paren{G_h\paren{G_h-H_h}} + s_j\paren{\paren{G_h-H_h}H_h}\\
        &\le \paren{\norm{G_h}_{\LL\paren{V_h}}+ \norm{H_h}_{\LL\paren{V_h}}}s_j\paren{G_h-H_h},
    \end{align*}
    for all $j\in \N$. By \Cref{ass: P1}, $G_h$ and $H_h$ are uniformly bounded. Therefore,
    $$
    s_{2j-1}\paren{G_h^2 -H_h^2} \le Cs_j\paren{G_h-H_h} \qqq \forall j\in \N.
    $$
    The conclusion follows from \eqref{eq: s(Gh2-Hh2) to 0 1} and the fact that approximation numbers are non-increasing (\Cref{lem: approximation number: a}).
\end{proof}

Next, we estimate the term $s_i\paren{L_h^2-G_h^2}$ on the right-hand side of \eqref{eq: s(Lh2-Hh2) le s(Lh2-Gh2) + s(Gh2-Hh2)}. To do so, we need the operator $\mathcal{R}_{P^{-1}}\in \LL\paren{V, V_h}$ defined in \eqref{eq: defition of R_h}, which is well-defined by \Cref{lem: basic properties of Rh: a}. Observe that
\begin{align*}
    \inprod{P_h^{-1} L_h u_h}{v_h}_{V_h^\prime, V_h} = \inprod{A_h u_h}{v_h}_{V_h^\prime, V_h} &= \inprod{A\, u_h}{v_h}_{V^\prime, V} \\
    &= \inprod{P^{-1} L\, u_h}{v_h}_{V^\prime, V} \\
    &= \inprod{P_h^{-1} \mathcal{R}_{P^{-1}} L\, u_h}{v_h}_{V_h^\prime, V_h},
\end{align*}
for all $u_h, v_h\in V_h$. Here, \eqref{eq: defition of R_h} is applied for the last equality. This implies
$$
L_h = \mathcal{R}_{P^{-1}} L \iota_{V_h}.
$$
Similarly, $G_h = \mathcal{R}_{P^{-1}} G \iota_{V_h}$. We thus have
\begin{align*}
    L_h^2 - G_h^2 &= \mathcal{R}_{P^{-1}} L \iota_{V_h} \mathcal{R}_{P^{-1}} L \iota_{V_h} - \mathcal{R}_{P^{-1}} G \iota_{V_h}\mathcal{R}_{P^{-1}} G \iota_{V_h}\\
    &= \mathcal{R}_{P^{-1}} L\paren{\iota_{V_h} \mathcal{R}_{P^{-1}} - I_V} L \iota_{V_h} + \mathcal{R}_{P^{-1}} L^2\iota_{V_h}  \\
    &\q -\mathcal{R}_{P^{-1}} G\paren{\iota_{V_h} \mathcal{R}_{P^{-1}} - I_V} G \iota_{V_h} - \mathcal{R}_{P^{-1}} G^2\iota_{V_h}\\
    &= \Delta_h + \mathcal{R}_{P^{-1}}\paren{L^2-G^2}\iota_{V_h},
\end{align*}
where
$$
\Delta_h := \mathcal{R}_{P^{-1}} L\paren{\iota_{V_h} \mathcal{R}_{P^{-1}} - I_V} L \iota_{V_h} -\mathcal{R}_{P^{-1}} G\paren{\iota_{V_h} \mathcal{R}_{P^{-1}} - I_V} G \iota_{V_h}\in \LL\paren{V_h}.
$$
\Cref{lem: approximation number} then yields
\begin{equation}
    \label{eq: s(Lh2-Gh2) smaller Delta + s(L2-G2)}
    \begin{aligned}
        s_i\paren{L_h^2-G_h^2} &\le s_1\paren{\Delta_h} + s_i\paren{\mathcal{R}_{P^{-1}}\paren{L^2-G^2}\iota_{V_h}} \\
        &= \norm{\Delta_h}_{\LL\paren{V_h}} + s_i\paren{\mathcal{R}_{P^{-1}}\paren{L^2-G^2}\iota_{V_h}}\\
        &\le \norm{\Delta_h}_{\LL\paren{V_h}} + \norm{\mathcal{R}_{P^{-1}}}_{\LL\paren{V, V_h}}s_i\paren{L^2-G^2},
    \end{aligned}
\end{equation}
for all $i\in \N$. The next two lemmas prove that $\norm{\Delta_h}_{\LL\paren{V_h}}\to 0$ as $h\to 0$ under suitable assumptions. Using \eqref{eq: equation of L}, we can write
\begin{align*}
    \Delta_h &= \mathcal{R}_{P^{-1}}\paren{\Theta^{-1}G - \Theta^{-1}Q}\paren{\iota_{V_h} \mathcal{R}_{P^{-1}} - I_V}\paren{\Theta^{-1}G - \Theta^{-1}Q}\iota_{V_h} \\
    &\q -\mathcal{R}_{P^{-1}} G\paren{\iota_{V_h} \mathcal{R}_{P^{-1}} - I_V} G \iota_{V_h} \\
    &= \mathcal{R}_{P^{-1}} \Theta^{-1}G\paren{\iota_{V_h} \mathcal{R}_{P^{-1}} - I_V}\Theta^{-1}G\iota_{V_h} +\Lambda_h -\mathcal{R}_{P^{-1}} G\paren{\iota_{V_h} \mathcal{R}_{P^{-1}} - I_V} G \iota_{V_h}\\
    &= \mathcal{R}_{P^{-1}} \Theta^{-1}G\left[\delta_{\Theta^{-1}, \Theta^{-1}}\paren{\iota_{V_h} \mathcal{R}_{P^{-1}}} + \Theta^{-1}\paren{\iota_{V_h} \mathcal{R}_{P^{-1}} - I_V}\right]G\iota_{V_h} + \Lambda_h\\
    &\q -\mathcal{R}_{P^{-1}} G\paren{\iota_{V_h} \mathcal{R}_{P^{-1}} - I_V} G \iota_{V_h}\\
    &= \mathcal{R}_{P^{-1}}\paren{\Theta^{-1}G\Theta^{-1} - G}\paren{\iota_{V_h} \mathcal{R}_{P^{-1}} - I_V} G \iota_{V_h} + \Lambda_h\\
    &\q + \mathcal{R}_{P^{-1}} \Theta^{-1}G \delta_{\Theta^{-1}, \Theta^{-1}}\paren{\iota_{V_h} \mathcal{R}_{P^{-1}}} G\iota_{V_h},
\end{align*}
with
\begin{align*}
    \Lambda_h &:= \mathcal{R}_{P^{-1}} \Theta^{-1}Q\paren{\iota_{V_h} \mathcal{R}_{P^{-1}} - I_V}\Theta^{-1}\paren{Q-G}\iota_{V_h} \\
    &\q - \mathcal{R}_{P^{-1}} \Theta^{-1}G\paren{\iota_{V_h} \mathcal{R}_{P^{-1}} - I_V}\Theta^{-1}Q\iota_{V_h}.
\end{align*}
Here, $\Lambda_h\in \LL\paren{V_h}$ collects all remaining terms involving $Q$ in $\Delta_h$. 

\begin{lemma}
    \label{lem: Deltah to 0 through cancelling compact terms}
    Assume that \Cref{ass: V1,ass: T1,ass: T2,ass: P1,ass: P5,ass: P6} hold. Then, $\norm{\Delta_h}_{\LL\paren{V_h}}\to 0$ as $h\to 0$ provided that $\norm{\delta_{\Theta^{-1}, \Theta^{-1}}\paren{\iota_{V_h} \mathcal{R}_{P^{-1}}}}_{\LL\paren{V}}\to 0$ as $h\to 0$.
\end{lemma}

\begin{proof}
    By \Cref{lem: basic properties of Rh: b}, $\mathcal{R}_{P^{-1}}$ is uniformly bounded. Consequently, we have
    \begin{align*}
        \norm{\Lambda_h}_{\LL\paren{V_h}} &\le \norm{\mathcal{R}_{P^{-1}} \Theta^{-1}Q\paren{\iota_{V_h} \mathcal{R}_{P^{-1}} - I_V}\Theta^{-1}Q\iota_{V_h}}_{\LL\paren{V_h}} \\
        &\q + \norm{\mathcal{R}_{P^{-1}} \Theta^{-1}Q\paren{\iota_{V_h} \mathcal{R}_{P^{-1}} - I_V}\Theta^{-1}G\iota_{V_h}}_{\LL\paren{V_h}}\\
        &\q + \norm{\mathcal{R}_{P^{-1}} \Theta^{-1}G\paren{\iota_{V_h} \mathcal{R}_{P^{-1}} - I_V}\Theta^{-1}Q\iota_{V_h}}_{\LL\paren{V_h}}\\
        &\le C\norm{\paren{\iota_{V_h} \mathcal{R}_{P^{-1}} - I_V}\Theta^{-1}Q}_{\LL\paren{V}} + C\norm{\Theta^{-1}Q\paren{\iota_{V_h} \mathcal{R}_{P^{-1}} - I_V}}_{\LL\paren{V}},
    \end{align*}
    and hence
    \begin{align*}
        &\norm{\Delta_h}_{\LL\paren{V_h}} \\ 
        &\q \le \norm{\mathcal{R}_{P^{-1}}\paren{\Theta^{-1}G\Theta^{-1} - G}\paren{\iota_{V_h} \mathcal{R}_{P^{-1}} - I_V} G \iota_{V_h}}_{\LL\paren{V_h}} + \norm{\Lambda_h}_{\LL\paren{V_h}}\\
        &\qq + \norm{\mathcal{R}_{P^{-1}} \Theta^{-1}G \delta_{\Theta^{-1}, \Theta^{-1}}\paren{\iota_{V_h} \mathcal{R}_{P^{-1}}} G\iota_{V_h}}_{\LL\paren{V_h}}\\
        &\q\le C\norm{\paren{\Theta^{-1}G\Theta^{-1} - G}\paren{\iota_{V_h} \mathcal{R}_{P^{-1}} - I_V}}_{\LL\paren{V}} \\
        &\qq + C\norm{\paren{\iota_{V_h} \mathcal{R}_{P^{-1}} - I_V}\Theta^{-1}Q}_{\LL\paren{V}} + C\norm{\Theta^{-1}Q\paren{\iota_{V_h} \mathcal{R}_{P^{-1}} - I_V}}_{\LL\paren{V}}\\
        &\qq + C\norm{\delta_{\Theta^{-1}, \Theta^{-1}}\paren{\iota_{V_h} \mathcal{R}_{P^{-1}}}}_{\LL\paren{V}}\\
        &\q = C\norm{\left[\paren{\iota_{V_h} \mathcal{R}_{P^{-1}}}^\ast - I_V\right]\paren{\Theta^{-1}G\Theta^{-1} - G}^\ast}_{\LL\paren{V}} \\
        &\qq + C\norm{\paren{\iota_{V_h} \mathcal{R}_{P^{-1}} - I_V}\Theta^{-1}Q}_{\LL\paren{V}} \\
        &\qq + C\norm{\left[\paren{\iota_{V_h} \mathcal{R}_{P^{-1}}}^\ast - I_V\right]\paren{\Theta^{-1}Q}^\ast}_{\LL\paren{V}} + C\norm{\delta_{\Theta^{-1}, \Theta^{-1}}\paren{\iota_{V_h} \mathcal{R}_{P^{-1}}}}_{\LL\paren{V}}.
    \end{align*}
    On one hand, \Cref{ass: P5} and \Cref{lem: R_h to I} give $\iota_{V_h} \mathcal{R}_{P^{-1}}\to I_V$ strongly as $h\to 0$. In addition, \Cref{ass: P6} and \Cref{lem: R_h hilbert adjoint to I} give $\paren{\iota_{V_h} \mathcal{R}_{P^{-1}}}^\ast\to I_V$ strongly as $h\to 0$. On the other hand, $\Theta^{-1}Q\in \KK\paren{V}$, while \Cref{lem: compact of P and B implies compact of G} yields $\Theta^{-1}G\Theta^{-1} - G = \Theta^{-1}\delta_{\Theta^{-1}, \Theta}\paren{G}\in \KK\paren{V}$. Thus, $\paren{\Theta^{-1}Q}^\ast\in \KK\paren{V}$ and $\paren{\Theta^{-1}G\Theta^{-1} - G}^\ast\in \KK\paren{V}$. Applying \Cref{lem: compact uniform covergence}, we deduce that
    \begin{align*}
        &\lim_{h\to 0} \norm{\left[\paren{\iota_{V_h} \mathcal{R}_{P^{-1}}}^\ast - I_V\right]\paren{\Theta^{-1}G\Theta^{-1} - G}^\ast}_{\LL\paren{V}} = 0, \\
        &\lim_{h\to 0} \norm{\paren{\iota_{V_h} \mathcal{R}_{P^{-1}} - I_V}\Theta^{-1}Q}_{\LL\paren{V}} = 0, \\
        &\lim_{h\to 0} \norm{\left[\paren{\iota_{V_h} \mathcal{R}_{P^{-1}}}^\ast - I_V\right]\paren{\Theta^{-1}Q}^\ast}_{\LL\paren{V}} = 0.
    \end{align*}
    Hence, if the remaining term $\norm{\delta_{\Theta^{-1}, \Theta^{-1}}\paren{\iota_{V_h} \mathcal{R}_{P^{-1}}}}_{\LL\paren{V}}$ tends to $0$ as $h\to 0$, then so does $\norm{\Delta_h}_{\LL\paren{V_h}}$.
\end{proof}

\begin{lemma}
    \label{lem: delta(G) to 0}
    Assume that \Cref{ass: V1,ass: T1,ass: T3,ass: P1,ass: P5,ass: P7} hold. Then, $\norm{\delta_{\Theta^{-1}, \Theta^{-1}}\paren{\iota_{V_h} \mathcal{R}_{P^{-1}}}}_{\LL\paren{V}}\to 0$ as $h\to 0$. 
\end{lemma}

\begin{proof}
    First, denote $\Theta_h := P_h T_h^{\, t} P_h^{-1}$. By \Cref{lem: properties of Th inverse}, $\Theta_h$ is an isomorphism, with $\Theta_h^{-1} = P_h T_h^{-t} P_h^{-1}$. We then split
    \begin{align*}
        \delta_{\Theta^{-1}, \Theta^{-1}}\paren{\iota_{V_h} \mathcal{R}_{P^{-1}}} &= \iota_{V_h} \mathcal{R}_{P^{-1}}\Theta^{-1} - \Theta^{-1}\iota_{V_h} \mathcal{R}_{P^{-1}}\\
        &= \iota_{V_h}\paren{\mathcal{R}_{P^{-1}}\Theta^{-1} - \Theta_h^{-1}\mathcal{R}_{P^{-1}}} + \paren{\iota_{V_h}\Theta_h^{-1} - \Theta^{-1}\iota_{V_h}}\mathcal{R}_{P^{-1}} \\
        &= \iota_{V_h}\delta_{\Theta^{-1}, \Theta_h^{-1}}\paren{\mathcal{R}_{P^{-1}}} + \delta_{\Theta_h^{-1}, \Theta^{-1}}\paren{\iota_{V_h}}\mathcal{R}_{P^{-1}}.
    \end{align*}
    \Cref{lem: basic properties of Rh: b} ensures that $\mathcal{R}_{P^{-1}}$ is uniformly bounded. We hence imply
    \begin{equation}
        \label{eq: delta(G) to 0 1}
        \begin{aligned}
            &\norm{\delta_{\Theta^{-1}, \Theta^{-1}}\paren{\iota_{V_h} \mathcal{R}_{P^{-1}}}}_{\LL\paren{V}} \\
            &\q \le \norm{\delta_{\Theta^{-1}, \Theta_h^{-1}}\paren{\mathcal{R}_{P^{-1}}}}_{\LL\paren{V, V_h}} + C \norm{\delta_{\Theta_h^{-1}, \Theta^{-1}}\paren{\iota_{V_h}}}_{\LL\paren{V_h, V}}.
        \end{aligned}
    \end{equation}
    It remains to prove that both terms on the right-hand side of \eqref{eq: delta(G) to 0 1} tend to $0$ as $h\to 0$. For the first term, recall from \Cref{lem: basic properties of Rh: a} that $\mathcal{R}_{P^{-1}} = P_h\iota_{V_h}^{\, t}P^{-1}$. We compute
    \begin{align*}
        \delta_{\Theta^{-1}, \Theta_h^{-1}}\paren{\mathcal{R}_{P^{-1}}} &= \mathcal{R}_{P^{-1}}\Theta^{-1} - \Theta_h^{-1} \mathcal{R}_{P^{-1}} \\
        &= P_h\iota_{V_h}^{\, t}P^{-1}P T^{-t} P^{-1} - P_h T_h^{-t} P_h^{-1}P_h\iota_{V_h}^{\, t}P^{-1}\\
        &= P_h\paren{\iota_{V_h}^{\, t}T^{-t} - T_h^{-t}\iota_{V_h}^{\, t}}P^{-1}\\
        &= - P_h \left[\delta_{T_h^{-1}, T^{-1}}\paren{\iota_{V_h}}\right]^{t} P^{-1}.
    \end{align*}
    Using \Cref{ass: P1}, we obtain
    $$
    \norm{\delta_{\Theta^{-1}, \Theta_h^{-1}}\paren{\mathcal{R}_{P^{-1}}}}_{\LL\paren{V, V_h}}\le C \norm{\delta_{T_h^{-1}, T^{-1}}\paren{\iota_{V_h}}}_{\LL\paren{V_h, V}}.
    $$
    \Cref{lem: properties of Th inverse} then yields
    \begin{equation}
        \label{eq: delta(G) to 0 2}
        \lim_{h\to 0} \norm{\delta_{\Theta^{-1}, \Theta_h^{-1}}\paren{\mathcal{R}_{P^{-1}}}}_{\LL\paren{V, V_h}} = 0.
    \end{equation}
    We now treat the second term on the right-hand side of \eqref{eq: delta(G) to 0 1}. We write
    $$
    \Theta^{-1} = PT^{-t}P^{-1} = P\left[P^{-1}T^{-1} - \delta_{T^{-1}, T^{-t}}\paren{P^{-1}}\right] = T^{-1} - P\delta_{T^{-1}, T^{-t}}\paren{P^{-1}}.
    $$
    Similarly, $\Theta_h^{-1} = T_h^{-1} - P_h\delta_{T_h^{-1}, T_h^{-t}}\paren{P_h^{-1}}$. Therefore,
    \begin{align*}
        \delta_{\Theta_h^{-1}, \Theta^{-1}}\paren{\iota_{V_h}} &=\iota_{V_h}\Theta_h^{-1} - \Theta^{-1}\iota_{V_h}\\
        &= \iota_{V_h}\left[T_h^{-1} - P_h\delta_{T_h^{-1}, T_h^{-t}}\paren{P_h^{-1}}\right] - \left[T^{-1} - P\delta_{T^{-1}, T^{-t}}\paren{P^{-1}}\right]\iota_{V_h}\\
        &=\delta_{T_h^{-1}, T^{-1}}\paren{\iota_{V_h}} - \iota_{V_h}P_h\delta_{T_h^{-1}, T_h^{-t}}\paren{P_h^{-1}} + P\delta_{T^{-1}, T^{-t}}\paren{P^{-1}}\iota_{V_h}\\
        &= \delta_{T_h^{-1}, T^{-1}}\paren{\iota_{V_h}} - \iota_{V_h}P_h\left[\delta_{T_h^{-1}, T_h^{-t}}\paren{P_h^{-1}} - \mathcal{G}_h\paren{\delta_{T^{-1}, T^{-t}}\paren{P^{-1}}}\right]\\
        &\q - \iota_{V_h}P_h\mathcal{G}_h\paren{\delta_{T^{-1}, T^{-t}}\paren{P^{-1}}} + P\delta_{T^{-1}, T^{-t}}\paren{P^{-1}}\iota_{V_h}.
    \end{align*}
    Using \eqref{eq: galerkin discretization} and that $\mathcal{R}_{P^{-1}} = P_h\iota_{V_h}^{\, t}P^{-1}$, we have
    $$
    P_h\mathcal{G}_h\paren{\delta_{T^{-1}, T^{-t}}\paren{P^{-1}}} = P_h \iota_{V_h}^{\, t} \delta_{T^{-1}, T^{-t}}\paren{P^{-1}} \iota_{V_h} = \mathcal{R}_{P^{-1}} P \delta_{T^{-1}, T^{-t}}\paren{P^{-1}} \iota_{V_h},
    $$
    and thus
    \begin{align*}
        \delta_{\Theta_h^{-1}, \Theta^{-1}}\paren{\iota_{V_h}} &= \delta_{T_h^{-1}, T^{-1}}\paren{\iota_{V_h}} - \iota_{V_h}P_h\left[\delta_{T_h^{-1}, T_h^{-t}}\paren{P_h^{-1}} - \mathcal{G}_h\paren{\delta_{T^{-1}, T^{-t}}\paren{P^{-1}}}\right]\\
        &\q -\paren{\iota_{V_h}\mathcal{R}_{P^{-1}} - I_V}P\delta_{T^{-1}, T^{-t}}\paren{P^{-1}}\iota_{V_h}.
    \end{align*}
    Consequently,
    \begin{align*}
        &\norm{\delta_{\Theta_h^{-1}, \Theta^{-1}}\paren{\iota_{V_h}}}_{\LL\paren{V_h, V}} \\
        &\q \le \norm{\delta_{T_h^{-1}, T^{-1}}\paren{\iota_{V_h}}}_{\LL\paren{V_h, V}} + \norm{P_h\left[\delta_{T_h^{-1}, T_h^{-t}}\paren{P_h^{-1}} - \mathcal{G}_h\paren{\delta_{T^{-1}, T^{-t}}\paren{P^{-1}}}\right]}_{\LL\paren{V_h}}\\
        &\qq + \norm{\paren{\iota_{V_h}\mathcal{R}_{P^{-1}} - I_V}P\delta_{T^{-1}, T^{-t}}\paren{P^{-1}}}_{\LL\paren{V}}.
    \end{align*}
    As $h\to 0$, the first term on the right-hand side tends to $0$ by \Cref{lem: properties of Th inverse}, whereas the second term tends to $0$ by \Cref{ass: P7}. For the third term, we use \eqref{eq: generalized derivation 1}, \eqref{eq: generalized derivation 2}, and \Cref{ass: T1} to have $\delta_{T^{-1}, T^{-t}}\paren{P^{-1}}\in \KK\paren{V, V^\prime}$, and hence $P\delta_{T^{-1}, T^{-t}}\paren{P^{-1}}\in \KK\paren{V}$. Since \Cref{ass: P5} and \Cref{lem: R_h to I} ensure that $\iota_{V_h}\mathcal{R}_{P^{-1}}\to I_V$ strongly as $h\to 0$, \Cref{lem: compact uniform covergence} applies and yields
    $$
    \lim_{h\to 0} \norm{\paren{\iota_{V_h}\mathcal{R}_{P^{-1}} - I_V}P\delta_{T^{-1}, T^{-t}}\paren{P^{-1}}}_{\LL\paren{V}} = 0.
    $$
    Consequently, 
    $$
    \lim_{h\to 0} \norm{\delta_{\Theta_h^{-1}, \Theta^{-1}}\paren{\iota_{V_h}}}_{\LL\paren{V_h, V}} = 0.
    $$
    The conclusion follows by combining this with \eqref{eq: delta(G) to 0 1} and \eqref{eq: delta(G) to 0 2}.
\end{proof}

We now combine \Cref{lem: s(Gh2-Hh2) to 0,lem: Deltah to 0 through cancelling compact terms,lem: delta(G) to 0} to establish \eqref{eq: final term before proving}. The following result concludes this subsection.

\begin{lemma}
    \label{lem: s(Lh2-Hh2) to 0}
    Let $F_h$ be the operator constructed in \Cref{lem: M(F) < 1}. Assume that \Cref{ass: B,ass: V,ass: T,ass: P} are satisfied. Then, we have
    $$
    \lim_{l\to \infty} \sup_{h\in \mathcal{H}_\ast} \paren{\dfrac{1}{l}\sum_{k=1}^l s_k\paren{L_h^2-F_h}} = 0.
    $$
\end{lemma}

\begin{proof}
    First, we combine \Cref{lem: approximation number: a} with \eqref{eq: s(Lh2-Hh2) le s(Lh2-Gh2) + s(Gh2-Hh2)} and \eqref{eq: s(Lh2-Gh2) smaller Delta + s(L2-G2)} to get
    \begin{align*}
        s_{k}\paren{L_h^2-F_h} \le s_{i+j+\nu - 2}\paren{L_h^2-F_h} &\le \norm{\Delta_h}_{\LL\paren{V_h}} + \norm{\mathcal{R}_{P^{-1}}}_{\LL\paren{V, V_h}}s_i\paren{L^2-G^2} \\
        &\q + s_{j}\paren{G_h^2 - H_h^2},
    \end{align*}
    for all $i, j\in \N$ and all $k\ge i+j+\nu - 2$. Take $\epsilon>0$. By \Cref{lem: Deltah to 0 through cancelling compact terms,lem: delta(G) to 0}, there exists $h_\epsilon>0$, depending on $\epsilon$, such that $\norm{\Delta_h}_{\LL\paren{V_h}}<\epsilon/3$ for all $h\in \mathcal{H}_\epsilon := \mathcal{H}_\ast\cap \left(0, h_\epsilon\right]$. Thus, 
    $$
    \sup_{h\in \mathcal{H}_\epsilon} \norm{\Delta_h}_{\LL\paren{V_h}} \le \dfrac{\epsilon}{3}.
    $$
    On the other hand, due to \eqref{eq: L^2=G^2+compact}, $s_i\paren{L^2-G^2}\to 0$ as $i\to \infty$. Since $\mathcal{R}_{P^{-1}}$ is uniformly bounded (\Cref{lem: basic properties of Rh: b}), we can choose $i\in \N$ such that
    $$
    \paren{\sup_{h\in \mathcal{H}_\epsilon}\norm{\mathcal{R}_{P^{-1}}}_{\LL\paren{V, V_h}}}s_i\paren{L^2-G^2} < \dfrac{\epsilon}{3}.
    $$
    Separately, by \Cref{lem: s(Gh2-Hh2) to 0}, there exists $j\in \N$ such that
    $$
    \sup_{h\in \mathcal{H}_\epsilon}s_{j}\paren{G_h^2 - H_h^2} < \dfrac{\epsilon}{3}.
    $$
    Consequently,
    \begin{equation}
        \label{eq: s(Lh2-Hh2) to 0 1}
        \sup_{h\in \mathcal{H}_\epsilon}s_{k}\paren{L_h^2-F_h} < \epsilon \qqq \forall k\ge i+j+\nu - 2.
    \end{equation}
    It remains to pass from $h\in \mathcal{H}_\epsilon$ to $h\in\mathcal{H}_\ast$. If $\mathcal{H}_\ast = \mathcal{H}_\epsilon$, then we can immediately replace $\sup_{h\in \mathcal{H}_\epsilon}$ by $\sup_{h\in \mathcal{H}_\ast}$ in \eqref{eq: s(Lh2-Hh2) to 0 1}. Therefore, assume that $\mathcal{H}_\ast\setminus \mathcal{H}_\epsilon \ne \varnothing$, and so $h > h_\epsilon$. Due to \Cref{ass: V2}, this gives
    $$
    \operatorname{dim} V_h \le Ch^{-d} < Ch_\epsilon^{-d}.
    $$
    Let $N_\epsilon := \left\lceil Ch_\epsilon^{-d}\right\rceil - 1$, then 
    $$
    \operatorname{rank} \paren{L_h^2-F_h} \le \operatorname{dim} V_h \le N_\epsilon \qqq \forall h\in \mathcal{H}_\ast\setminus \mathcal{H}_\epsilon.
    $$
    Hence,
    $$
    s_k\paren{L_h^2-F_h} = 0 \qqq \forall k\ge N_\epsilon + 1, \forall h\in \mathcal{H}_\ast\setminus \mathcal{H}_\epsilon.
    $$
    Combining with \eqref{eq: s(Lh2-Hh2) to 0 1}, we obtain
    $$
    \sup_{h\in \mathcal{H}_\ast}s_{k}\paren{L_h^2-F_h} < \epsilon \qqq \forall k\ge \max\left\{i+j+\nu - 2,\, N_\epsilon + 1\right\},
    $$
    and thus
    \begin{equation}
        \label{eq: s(Lh2-Hh2) to 0 2}
        \lim_{k\to \infty} \sup_{h\in \mathcal{H}_\ast}s_{k}\paren{L_h^2-F_h} = 0.
    \end{equation}
    Now, since $s_{k}\paren{L_h^2-F_h}\le \sup_{h\in \mathcal{H}_\ast}s_{k}\paren{L_h^2-F_h}$ for all $k\in \N$, we infer that
    $$
    \dfrac{1}{l}\sum_{k=1}^l s_k\paren{L_h^2-F_h} \le \dfrac{1}{l}\sum_{k=1}^l \paren{\sup_{h\in \mathcal{H}_\ast}s_k\paren{L_h^2-F_h}} \qq \forall l\in \N.
    $$
    Taking the supremum over $h\in \mathcal{H}_\ast$ yields
    $$
    \sup_{h\in \mathcal{H}_\ast} \paren{\dfrac{1}{l}\sum_{k=1}^l s_k\paren{L_h^2-F_h}} \le \dfrac{1}{l}\sum_{k=1}^l \paren{\sup_{h\in \mathcal{H}_\ast}s_k\paren{L_h^2-F_h}} \qq \forall l\in \N.
    $$
    Here, the right-hand side tends to $0$ as $l\to \infty$ by \eqref{eq: s(Lh2-Hh2) to 0 2} and the Ces{\` a}ro theorem. The proof is finished.
\end{proof} 

\section{Operator preconditioning}
\label{sec: Operator preconditioning}

This section specializes the results in \Cref{sec: Discretization and mesh-independent convergence estimates} to the case where $P_h$ and its matrix are constructed by the operator preconditioning framework \cite{Hiptmair2006}. Together with $V$ and $\paren{V_h}_{h\in \mathcal{H}}\subset V$, let $W$ be a complex Hilbert space and $\paren{W_h}_{h\in \mathcal{H}}$ be its family of finite-dimensional subspaces.

\begin{assumption}{W}
    \label{ass: W}
    The following conditions are used where needed:
    \begin{assumptionitems}
        \item\label{ass: W1}
        $W_h$ is asymptotically dense in $W$, i.e.,
        $$
        \lim_{h\to 0}\inf_{w_h\in W_h} \norm{w_h - w}_{W} = 0 \qqq \forall w\in W.
        $$
        \item\label{ass: W2}
        $\operatorname{dim} W_h = \operatorname{dim} V_h$ for all $h\in \mathcal{H}$.
    \end{assumptionitems}
\end{assumption}

In the operator preconditioning framework, the preconditioner takes the form 
\begin{equation}
    \label{eq: continuous OP}
    P=D^{-1}SD^{-t},
\end{equation}
where $D\in \LL\paren{V, W^\prime}$ and $S\in \LL\paren{W, W^\prime}$ are isomorphisms. For $D_h:= \mathcal{G}_h\paren{D}\in \LL\paren{V_h, W_h^\prime}$ and $S_h:=\mathcal{G}_h\paren{S}\in \LL\paren{W_h, W_h^\prime}$, which are uniformly bounded, we impose the following assumption:

\begin{assumption}{DS}
    \label{ass: DS}
    Throughout this section, assume that the sesquilinear forms induced by $D_h$ and $S_h$ are uniformly inf-sup stable for all $h\in \mathcal{H}_\ast$.
\end{assumption}

Under \Cref{ass: W2,ass: DS}, the corresponding preconditioner
\begin{equation}
    \label{eq: discrete OP}
    P_h = D^{-1}_hS_hD_h^{-t}
\end{equation}
is uniformly bounded and induces a uniformly inf-sup stable sesquilinear form. Thus, \Cref{ass: P1,ass: P2} are satisfied. Denote by $\Psi: = \left\{\psi_1, \psi_2, \ldots, \psi_m\right\}$ a basis of $W_h$, with $m=\operatorname{dim} W_h = \operatorname{dim} V_h$. Let $\mathbf{D}$ and $\mathbf{S}$ be the Galerkin matrices of $D_h$ and $S_h$, respectively, i.e.,
$$
\left[\mathbf{D}\right]_{ki} := \inprod{D_h \phi_i}{\psi_k}_{W_h^\prime, W_h}, \qqq \left[\mathbf{S}\right]_{kl} := \inprod{S_h \psi_l}{\psi_k}_{W_h^\prime, W_h},
$$
for all $i, k, l\in \left\{1,2,\ldots, m\right\}$. The matrix of $P_h$ in \eqref{eq: discrete OP} is $\mathbf{P} = \mathbf{D}^{-1}\mathbf{S}\mathbf{D}^{-\mathrm{H}}$. 

When $\mathbf{L} = \mathbf{PA}$ is invertible, its spectral condition number $\kappa_S\paren{\mathbf{L}}$ is defined as the ratio of the largest to the smallest eigenvalue modulus. We recall from \cite[Thm. 2.1]{Hiptmair2006} the following result:

\begin{lemma}
    \label{lem: spectral condition number}
    Let $P_h$ be the operator in \eqref{eq: discrete OP}. If \Cref{ass: W2,ass: DS} hold, and $A_h$ in \eqref{eq: galerkin discretizations} induces a uniformly inf-sup stable sesquilinear form for all $h\in \mathcal{H}_\ast$, then $\kappa_S\paren{\mathbf{L}} \le C$ for all $h\in \mathcal{H}_\ast$.
\end{lemma}

When supplemented by suitable conditions, this lemma gives mesh-independent convergence estimates for weighted GMRES applied to Problem \eqref{eq: matrix problem statement}. Indeed, for instance, \cite[Assump. 3]{EJ2021} provides such a condition, under which \cite[Thm. 3]{EJ2021} establishes the corresponding result for restarted weighted GMRES. On the other hand, we know from \cite[Thm. 2.1]{GPS1996} and \cite[Thm. 10]{MS2026} that a uniformly bounded spectral condition number alone does not ensure mesh-independent convergence estimates. The following example shows that this limitation persists within operator preconditioning under the hypotheses of \Cref{lem: spectral condition number}.

\begin{example}
    \label{ex: counter example for spectral condition number in OP}
    For each integer $n\ge 2$, let $\mathbf{U}_n\in \mathbb{C}^{n\times n}$ be a diagonal matrix whose eigenvalues are the $n^{\mathrm{th}}$ roots of unity. By \cite[Thm. 3.4]{ZOE2003}, there exists an initial residual $\bm{r}_{0,n}\in \mathbb{C}^n\setminus \left\{\bm{0}\right\}$ such that Euclidean GMRES applied to the system with coefficient matrix $\mathbf{U}_n$ exhibits complete stagnation, i.e.,
    \begin{equation}
        \label{eq: stagnation with U}
        \norm{\bm{r}_{0,n}}_2 = \norm{r^{\mathbf{U}_n, \bm{r}_{0,n}}_{1}}_2= \ldots = \norm{r^{\mathbf{U}_n, \bm{r}_{0,n}}_{n-1}}_2 \ne 0, \qqq \norm{r^{\mathbf{U}_n, \bm{r}_{0,n}}_{n}}_2 = 0.
    \end{equation}
    
    Consider $V=W=\ell^2\paren{\mathbb{N}}$, equipped with the canonical inner product, and set $T=I_V, A=D=B=\mathrm{R}_W$, and $ S=BU$, where $U=\operatorname{diag}\paren{\mathbf{U}_2, \mathbf{U}_3, \ldots}\in \mathcal{L}\paren{W}$ is a unitary operator. Since $B=B^{\, t}$, \eqref{eq: continuous OP} gives $L=PA = U$. Consider 
    $$
    V_h=W_h=\operatorname{span}\left\{\psi_1, \ldots, \psi_m\right\}, \qqq m = \sum_{j=2}^n j,
    $$
    where $\left\{\psi_1,\psi_2,\ldots\right\}$ is the canonical basis of $W$ and $n\to \infty$ as $h\to 0$. Using \eqref{eq: inner product in V}, we have
    \begin{equation}
        \label{eq: relation between Sh and U}
        \inprod{S_h w_h}{\eta_h}_{W_h^\prime, W_h} = \inprod{BU w_h}{\eta_h}_{W^\prime, W} = \paren{Uw_h, \eta_h}_W \qqq \forall w_h, \eta_h\in W_h.
    \end{equation}
    By construction, $U\paren{W_h}\subset W_h$. Choosing $\eta_h=U w_h\in W_h\setminus\left\{0_{W_h}\right\}$ thus yields
    \begin{align*}
        \sup_{\eta_h\in W_h\setminus\left\{0_{W_h}\right\}} \dfrac{\abs{\inprod{S_h w_h}{\eta_h}_{W_h^\prime, W_h}}}{\norm{\eta_h}_W} &= \sup_{\eta_h\in W_h\setminus\left\{0_{W_h}\right\}} \dfrac{\abs{\paren{Uw_h, \eta_h}_W}}{\norm{\eta_h}_W} \\
        &\ge \norm{U w_h}_W=\norm{w_h}_W,
    \end{align*}
    for all $w_h\in W_h$. Together with $V_h=W_h$ and $A_h=D_h=\mathrm{R}_{W_h}$, this verifies all the hypotheses of \Cref{lem: spectral condition number}.

    We use the subscript $0$ to denote matrices with respect to the canonical basis. Clearly, $\mathbf{A}_0 =\mathbf{D}_0=\mathbf{B}_0=\mathbf{I}_m$, and \eqref{eq: relation between Sh and U} gives $\mathbf{S}_0 =\operatorname{diag}\paren{\mathbf{U}_2, \ldots, \mathbf{U}_n}$. Hence,
    $$
    \mathbf{L}_0 = \mathbf{D}_0^{-1}\mathbf{S}_0\mathbf{D}_0^{-\mathrm{H}}\mathbf{A}_0 = \operatorname{diag}\paren{\mathbf{U}_2, \ldots, \mathbf{U}_n},
    $$
    which is unitary and so $\kappa_S\paren{\mathbf{L}_0} = 1$. Taking $\mathbfscr{r}_{0,h} = \paren{0,\ldots, 0, \bm{r}_{0,n}^\top}^\top$, we can prove that
    \begin{equation}
        \label{eq: relation between U and L0}
        \norm{r^{\mathbf{L}_0, \mathbfscr{r}_{0,h}}_{i}}_2 = \norm{r^{\mathbf{U}_n, \bm{r}_{0,n}}_{i}}_2 \qqq \forall i\in \mathbb{N}.
    \end{equation}
    
    Finally, consider weighted GMRES applied to Problem \eqref{eq: matrix problem statement} with respect to an arbitrary basis of $W_h$. Let $\mathbf{C}\in \mathbb{C}^{m\times m}$ be the change-of-basis matrix from this basis to the canonical one. Then, $\mathbf{B}=\mathbf{C}^{\mathrm{H}}\mathbf{C}$ and $\mathbf{L} = \mathbf{C}^{-1}\mathbf{L}_0\mathbf{C}$; see \cite[Sects. 9.2 and 3.4]{HK1971}. In particular, $\kappa_S\paren{\mathbf{L}}=1$. With $\mathbf{r}_{0,h} = \mathbf{C}^{-1}\mathbfscr{r}_{0,h}$, \cite[Sect. 3]{EMN2017} yields
    $$
    \norm{\mathbf{r}_{i,h}}_{\mathbf{B}} = \norm{r^{\mathbf{L}_0, \mathbfscr{r}_{0,h}}_{i}}_2 \qqq \forall i\in \mathbb{N}.
    $$
    Combining with \eqref{eq: stagnation with U} and \eqref{eq: relation between U and L0}, we obtain
    $$
    \norm{\mathbf{r}_{i, h}}_{\mathbf{B}} = \norm{\mathbf{r}_{0, h}}_{\mathbf{B}} \qqq \forall i\in \left\{1,2,\ldots, n-1\right\},
    $$
    which implies, since $n\to \infty$ as $h\to 0$,
    $$
    \sup_{h\in \mathcal{H}_\ast} \dfrac{\norm{\mathbf{r}_{i, h}}_{\mathbf{B}}}{\norm{\mathbf{r}_{0, h}}_{\mathbf{B}}} = 1 \qqq \forall i \in \mathbb{N}.
    $$
    Consequently, despite $\kappa_S\paren{\mathbf{L}}=1$ for all $h\in \mathcal{H}_\ast$, any mesh-independent convergence estimate of the form
    $$
    \sup_{h\in \mathcal{H}_\ast}\dfrac{\norm{\mathbf{r}_{i, h}}_{\mathbf{B}}}{\norm{\mathbf{r}_{0, h}}_{\mathbf{B}}} \le f\paren{i} \qqq \forall i\in \mathbb{N},
    $$
    must satisfy $f\paren{i}\ge 1$ for all $i\in \mathbb{N}$ and is thus trivial. 
\end{example}

In the present setting, it is unclear whether \cite[Assump. 3]{EJ2021} or any comparable condition can be expected to hold. Hence, the desired estimate cannot be deduced from \Cref{lem: spectral condition number} in this way. Alternatively, we use \Cref{theo: gmres convergence discrete level,cor: gmres convergence matrix level}. The next subsection turns to some of the assumptions needed for these results.

\subsection{Verification or reduction of assumptions}
\label{subsec: Verification or reduction of assumptions}

With $P$ in \eqref{eq: continuous OP} and $P_h$ in \eqref{eq: discrete OP}, we either verify \Cref{ass: T1,ass: P4,ass: P5,ass: P6,ass: P7} or reduce them to conditions involving $D, S, D_h$, and $S_h$. 

In analogy with $T\in \LL\paren{V}$, consider an isomorphism $\widetilde{T}\in \LL\paren{W}$. We begin with the following result:

\begin{lemma}[Reduction of \ref{ass: T1}]
    \label{lem: verification of T1}
    Assume that $\delta_{T, \pm \widetilde{T}^{\, t}}\paren{D}\in \KK\paren{V, W^\prime}$ for one choice of sign, and $\delta_{\widetilde{T}, \widetilde{T}^{\, t}}\paren{S}\in \KK\paren{W, W^\prime}$. Then, $\delta_{T^{\, t}, T}\paren{P}\in \KK\paren{V^\prime, V}$.
\end{lemma}

\begin{proof}
    Fix one choice of sign. We have $DT = \pm \widetilde{T}^{\, t} D \mod \KK\paren{V, W^\prime}$, and thus $T^{\, t} D^{\, t} = \pm D^{\, t} \widetilde{T} \mod \KK\paren{W, V^\prime}$. Therefore,
    \begin{align*}
        \delta_{T, T^{\, t}}\paren{P^{-1}} &= P^{-1}T - T^{\, t}P^{-1} \\
        &=D^{\, t} S^{-1} D T - T^{\, t} D^{\, t} S^{-1} D\\
        &= \pm \paren{D^{\, t} S^{-1}\widetilde{T}^{\, t} D - D^{\, t} \widetilde{T}S^{-1} D} \mod \KK\paren{V, V^\prime}\\
        &= \pm D^{\, t}\delta_{\widetilde{T}^{\, t}, \widetilde{T}}\paren{S^{-1}} D\mod \KK\paren{V, V^\prime}.
    \end{align*}
    The conclusion follows from $\delta_{\widetilde{T}, \widetilde{T}^{\, t}}\paren{S}\in \KK\paren{W, W^\prime}$ and two applications of \eqref{eq: generalized derivation 1}. 
\end{proof}

It follows from \eqref{eq: discrete OP} that $P_h - P_h^{\, t} = D_h^{-1}\paren{S_h - S_h^{\, t}}D_h^{-t}$. By using \Cref{lem: approximation number: b} and \Cref{ass: DS}, then taking the supremum over $h\in \mathcal{H}_\ast$, we get 
$$
\sup_{h\in \mathcal{H}_\ast} s_i\paren{P_h - P_h^{\, t}} \le C \sup_{h\in \mathcal{H}_\ast} s_i\paren{S_h - S_h^{\, t}} \qqq \forall i\in \N.
$$
Letting $i\to \infty$, we have
$$
\lim_{i\to \infty}\sup_{h\in \mathcal{H}_\ast} s_i\paren{P_h - P_h^{\, t}} \le C \lim_{i\to \infty} \sup_{h\in \mathcal{H}_\ast} s_i\paren{S_h - S_h^{\, t}}.
$$
\Cref{ass: P4} is thus satisfied if the right-hand side vanishes. The stronger result for $s_i\paren{S_h - S_h^{\, t}}$ holds, with the supremum taken over $h\in \mathcal{H}$ rather than only over $h\in \mathcal{H}_\ast$.

\begin{lemma}[Reduction of \ref{ass: P4}]
    \label{lem: verification of P4}
    Assume that $S-S^{\, t}\in \KK\paren{W, W^\prime}$. Then, we have $\sup_{h\in \mathcal{H}} s_i\paren{S_h - S_h^{\, t}}\to 0$ as $i\to \infty$.
\end{lemma}

\begin{proof}
    Due to \eqref{eq: galerkin discretization}, we have $S_h - S_h^{\, t} = \iota_{W_h}^{\, t}\paren{S - S^{\, t}}\iota_{W_h}$. Applying \Cref{lem: approximation number: b} then yields
    $$
    s_i\paren{S_h - S_h^{\, t}}\le s_i\paren{S - S^{\, t}} \qqq \forall i\in \N.
    $$
    The conclusion follows by taking the supremum over $h\in \mathcal{H}$, then letting $i\to \infty$ and using the hypothesis.
\end{proof}

\begin{remark}
    Due to \eqref{eq: continuous OP}, the condition $S- S^{\, t}\in \KK\paren{W, W^\prime}$ is equivalent to $P-P^{\, t}\in \KK\paren{V^\prime, V}$, as required in \Cref{lem: M(H^2)<1}.
\end{remark}

\begin{lemma}[Verification of \ref{ass: P5} and \ref{ass: P6}]
    \label{lem: verification of P5}
    Assume that \Cref{ass: W,ass: DS} hold. Then, with $P$ in \eqref{eq: continuous OP} and $P_h$ in \eqref{eq: discrete OP}, whenever $\norm{v_h-v}_V\to 0$ as $h\to 0$ for some $v\in V$, we have
    $$
    \lim_{h\to 0}\norm{P_h^{-1}v_h - \iota_{V_h}^{\, t}P^{-1}v_h}_{V_h^\prime} = 0,
    $$
    and
    $$
    \lim_{h\to 0}\norm{P_h^{-t}v_h - \iota_{V_h}^{\, t}P^{-t}v_h}_{V_h^\prime} = 0.
    $$
\end{lemma}

\begin{proof}
    We prove the first assertion. For any $v_h\in V_h$, denote $w\paren{v_h} := S^{-1}D v_h\in W$ and $w_h\paren{v_h} := S_h^{-1}D_h v_h\in W_h$. In particular, 
    \begin{align*}
        \inprod{S_h w_h\paren{v_h}}{w_h}_{W_h^\prime, W_h} = \inprod{D_h v_h}{w_h}_{W_h^\prime, W_h} &= \inprod{D v_h}{w_h}_{W^\prime, W} \\
        &= \inprod{S w\paren{v_h}}{w_h}_{W^\prime, W},
    \end{align*}
    for all $w_h\in W_h$. By \eqref{eq: defition of R_h}, this means that $w_h\paren{v_h} = \mathcal{R}_{S} w\paren{v_h}$. Next, we use \eqref{eq: galerkin discretization} to get $D_h^{\, t} = \iota_{V_h}^{\, t} D^{\, t} \iota_{W_h}$. Combining with \eqref{eq: continuous OP} and \eqref{eq: discrete OP}, we  obtain
    \begin{align*}
        &\inprod{P_h^{-1}v_h - \iota_{V_h}^{\, t}P^{-1}v_h}{u_h}_{V_h^\prime, V_h} \\
        &\q = \inprod{D_h^{\, t}S_h^{-1}D_h v_h - \iota_{V_h}^{\, t}D^{\, t}S^{-1}D v_h}{u_h}_{V_h^\prime, V_h}\\
        &\q = \inprod{D_h^{\, t} w_h\paren{v_h} - \iota_{V_h}^{\, t}D^{\, t}w\paren{v_h}}{u_h}_{V_h^\prime, V_h}\\
        &\q = \inprod{D_h^{\, t}\mathcal{R}_{S} w\paren{v_h}}{u_h}_{V_h^\prime, V_h} - \inprod{D^{\, t}w\paren{v_h}}{\iota_{V_h}u_h}_{V^\prime, V}\\
        &\q = \inprod{D^{\, t}\iota_{W_h}\mathcal{R}_{S} w\paren{v_h}}{\iota_{V_h}u_h}_{V^\prime, V} - \inprod{D^{\, t}w\paren{v_h}}{\iota_{V_h}u_h}_{V^\prime, V}\\
        &\q = \inprod{D^{\, t}\paren{\iota_{W_h}\mathcal{R}_{S} - I_W}w\paren{v_h}}{\iota_{V_h}u_h}_{V^\prime, V},
    \end{align*}
    for all $u_h\in V_h$. Therefore,
    \begin{align*}
        \norm{P_h^{-1}v_h - \iota_{V_h}^{\, t}P^{-1}v_h}_{V_h^\prime} &= \sup_{u_h\in V_h\setminus \left\{0_{V_h}\right\}} \dfrac{\abs{\inprod{P_h^{-1}v_h - \iota_{V_h}^{\, t}P^{-1}v_h}{u_h}_{V_h^\prime, V_h}}}{\norm{u_h}_V}\\
        &= \sup_{u_h\in V_h\setminus \left\{0_{V_h}\right\}} \dfrac{\abs{\inprod{D^{\, t}\paren{\iota_{W_h}\mathcal{R}_{S} - I_W}w\paren{v_h}}{\iota_{V_h}u_h}_{V^\prime, V}}}{\norm{u_h}_V}\\
        &\le C\norm{\paren{\iota_{W_h}\mathcal{R}_{S} - I_W}w\paren{v_h}}_W.
    \end{align*}
    Now, let $h\to 0$ and assume that $\norm{v_h - v}_V\to 0$ for some $v\in V$. Denote $w\paren{v}:= S^{-1}D v\in W$. Then, $w\paren{v}$ does not depend on $h$ and $\norm{w\paren{v_h} - w\paren{v}}_W \to 0$. Using the triangle inequality, we have
    \begin{align*}
        &\norm{\paren{\iota_{W_h}\mathcal{R}_{S} - I_W}w\paren{v_h}}_W \\
        &\q\le \norm{\paren{\iota_{W_h}\mathcal{R}_{S} - I_W}\left[w\paren{v_h} - w\paren{v}\right]}_W + \norm{\paren{\iota_{W_h}\mathcal{R}_{S} - I_W}w\paren{v}}_W\\
        &\q \le \paren{\norm{\mathcal{R}_S}_{\LL\paren{W, W_h}} + 1}\norm{w\paren{v_h} - w\paren{v}}_W + \norm{\paren{\iota_{W_h}\mathcal{R}_{S} - I_W}w\paren{v}}_W.
    \end{align*}
    Since $\mathcal{R}_S$ is uniformly bounded (\Cref{lem: basic properties of Rh: b}), the first term on the right-hand side tends to $0$. The second term tends to $0$ by \Cref{lem: R_h to I}. Indeed, all the hypotheses of that lemma are satisfied under \Cref{ass: W1,ass: DS}, together with
    $$
    \norm{S_h w_h - \iota_{W_h}^{\, t}S w_h}_{W_h^\prime} = 0 \qqq \forall w_h\in W_h.
    $$
    Hence, $\norm{\paren{\iota_{W_h}\mathcal{R}_{S} - I_W}w\paren{v_h}}_W\to 0$, and so $\norm{P_h^{-1}v_h - \iota_{V_h}^{\, t}P^{-1}v_h}_{V_h^\prime}\to 0$.

    For the second assertion, we apply the same argument with $S^{\, t}$ and $S_h^{\, t}$ in place of $S$ and $S_h$, respectively.
\end{proof}

Following \cite[Eq. (2.11)]{Goldstein1994}, the $D$-adjoint of $T$ is denoted by $T^{\ast_d}\in \LL\paren{W}$ and is defined as
\begin{equation}
    \label{eq: definition of Td 1}
    \inprod{D v}{T^{\ast_d}w}_{W^\prime, W} := \inprod{D Tv}{w}_{W^\prime, W} \qqq \forall\paren{v, w}\in V\times W.
\end{equation}
An equivalent form is
\begin{equation}
    \label{eq: definition of Td 2}
    \paren{T^{\ast_d}}^{t}D = DT,
\end{equation}
implying that $T^{\ast_d}$ is an isomorphism. This operator should be distinguished from $\widetilde{T}$. Both are isomorphisms on $W$, but the former is uniquely determined by $D$ and $T$, whereas the latter can be chosen independently of $D$ or $T$. 

\begin{lemma}
    \label{lem: relation between Td and T tilde}
    If $\delta_{T, \pm\widetilde{T}^{\, t}}\paren{D}\in \KK\paren{V, W^\prime}$ for one choice of sign, then $T^{\ast_d} \mp \widetilde{T} \in \KK\paren{W}$. In addition, if $\delta_{\widetilde{T}, \widetilde{T}^{\, t}}\paren{S}\in \KK\paren{W, W^\prime}$, then $\delta_{T^{\ast_d}, \paren{T^{\ast_d}}^{t}}\paren{S}\in \KK\paren{W, W^\prime}$.
\end{lemma}

\begin{proof}
    Fix one choice of sign. Using \eqref{eq: definition of Td 2}, we have
    $$
    \delta_{T, \pm \widetilde{T}^{\, t}}\paren{D} = DT \mp \widetilde{T}^{\, t} D = \left[\paren{T^{\ast_d}}^{t} \mp \widetilde{T}^{\, t}\right]D = \paren{T^{\ast_d} \mp \widetilde{T}}^{t}D.
    $$
    Since $\delta_{T, \pm\widetilde{T}^{\, t}}\paren{D}\in \KK\paren{V, W^\prime}$, it follows that $T^{\ast_d} \mp \widetilde{T} \in \KK\paren{W}$, and hence
    \begin{align*}
        \delta_{T^{\ast_d}, \paren{T^{\ast_d}}^{t}}\paren{S} = ST^{\ast_d} - \paren{T^{\ast_d}}^{t}S &= \pm \paren{S\widetilde{T} - \widetilde{T}^{\, t}S} \mod \KK\paren{W, W^\prime}\\
        &= \pm \delta_{\widetilde{T}, \widetilde{T}^{\, t}}\paren{S} \mod \KK\paren{W, W^\prime}.
    \end{align*}
    The second assertion follows from $\delta_{\widetilde{T}, \widetilde{T}^{\, t}}\paren{S}\in \KK\paren{W, W^\prime}$. 
\end{proof}

Similarly, let $T_h^{\ast_d}\in \LL\paren{W_h}$ denote the $D_h$-adjoint of $T_h$, i.e., 
\begin{equation}
    \label{eq: definition of Tdh 1}
    \inprod{D_h v_h}{T_h^{\ast_d}w_h}_{W_h^\prime, W_h} := \inprod{D_h T_hv_h}{w_h}_{W_h^\prime, W_h} \qqq \forall\paren{v_h, w_h}\in V_h\times W_h,
\end{equation}
or equivalently,
\begin{equation}
    \label{eq: definition of Tdh 2}
    \paren{T_h^{\ast_d}}^{t}D_h = D_hT_h.
\end{equation}
To proceed, we shall need the discrete counterpart $\widetilde{T}_h\in \LL\paren{W_h}$ of $\widetilde{T}$, together with the operator $\mathcal{R}_{D^{t}}\in \LL\paren{W, W_h}$ defined in \eqref{eq: defition of R_h} under \Cref{ass: W2,ass: DS}. As in the continuous case, $\widetilde{T}_h$ and $T_h^{\ast_d}$ need not coincide.

\begin{lemma}
    \label{lem: Tdh - Td tend to 0}
    Assume that \Cref{ass: W,ass: DS} hold, $\delta_{T, \pm\widetilde{T}^{\, t}}\paren{D}\in \KK\paren{V, W^\prime}$ for one choice of sign, and $\norm{\delta_{\widetilde{T}_h, \widetilde{T}}\paren{\iota_{W_h}}}_{\LL\paren{W_h, W}}\to 0$ as $h\to 0$. Then, we have
    \begin{enumerate}[label=(\alph*), ref=\thelemma(\alph*)]
        \item \label[lemma]{lem: Tdh - Td tend to 0: a}
        $\norm{\paren{\iota_{W_h}\mathcal{R}_{D^{t}} - I_W}T^{\ast_d}\iota_{W_h}}_{\LL\paren{W_h, W}}\to 0$ as $h\to 0$.
    \end{enumerate}
    \medskip
    In addition, if \Cref{ass: T3} holds, then
    \par\smallskip
    \begin{enumerate}[label=(\alph*), ref=\thelemma(\alph*), start = 2]
        \item \label[lemma]{lem: Tdh - Td tend to 0: b}
         $\norm{\delta_{T_h^{\ast_d}, T^{\ast_d}}\paren{\iota_{W_h}}}_{\LL\paren{W_h, W}} \to 0$ as $h\to 0$.
        \item \label[lemma]{lem: Tdh - Td tend to 0: c}
        $T_h^{\ast_d}$ induces a uniformly inf-sup stable sesquilinear form for all $h\in \mathcal{H}_\ast$, and $\norm{\delta_{T_h^{-\ast_d}, T^{-\ast_d}}\paren{\iota_{W_h}}}_{\LL\paren{W_h, W}} \to 0$ as $h\to 0$.
    \end{enumerate}
\end{lemma}

\begin{proof}
    \firstproofpart[proof: Tdh - Td tend to 0: a]
    By \Cref{lem: relation between Td and T tilde}, we may write $T^{\ast_d} = \pm \widetilde{T} + J$ for one choice of sign and some $J\in \KK\paren{W}$. Therefore, 
    \begin{equation}
        \label{eq: Tdh - Td tend to 0 1}
        \begin{aligned}
            &\norm{\paren{\iota_{W_h}\mathcal{R}_{D^{t}} - I_W}T^{\ast_d}\iota_{W_h}}_{\LL\paren{W_h, W}}\\
            &\q \le \norm{\paren{\iota_{W_h}\mathcal{R}_{D^{t}} - I_W}\widetilde{T}\iota_{W_h}}_{\LL\paren{W_h, W}} + \norm{\paren{\iota_{W_h}\mathcal{R}_{D^{t}} - I_W}J\iota_{W_h}}_{\LL\paren{W_h, W}}.
        \end{aligned}
    \end{equation}
    Consider the first term on the right-hand side of \eqref{eq: Tdh - Td tend to 0 1}. By \Cref{lem: basic properties of Rh: c}, $\mathcal{R}_{D^{t}}$ is a projection onto $W_h$, i.e., $\mathcal{R}_{D^{t}}\iota_{W_h} = I_{W_h}$, and thus
    $$
    \paren{\iota_{W_h}\mathcal{R}_{D^{t}} - I_W}\iota_{W_h}\widetilde{T}_h = 0_{\LL\paren{W_h, W}}.
    $$
    We imply that
    \begin{align*}
        \paren{\iota_{W_h}\mathcal{R}_{D^{t}} - I_W}\widetilde{T}\iota_{W_h} &= \paren{\iota_{W_h}\mathcal{R}_{D^{t}} - I_W}\paren{\widetilde{T}\iota_{W_h} - \iota_{W_h}\widetilde{T}_h}\\
        & = - \paren{\iota_{W_h}\mathcal{R}_{D^{t}} - I_W}\delta_{\widetilde{T}_h, \widetilde{T}}\paren{\iota_{W_h}},
    \end{align*}
    and hence
    \begin{align*}
        \norm{\paren{\iota_{W_h}\mathcal{R}_{D^{t}} - I_W}\widetilde{T}\iota_{W_h}}_{\LL\paren{W_h, W}} &= \norm{\paren{\iota_{W_h}\mathcal{R}_{D^{t}} - I_W}\delta_{\widetilde{T}_h, \widetilde{T}}\paren{\iota_{W_h}}}_{\LL\paren{W_h, W}} \\
        &\le \paren{\norm{\mathcal{R}_{D^{t}}}_{\LL\paren{W, W_h}} + 1}\norm{\delta_{\widetilde{T}_h, \widetilde{T}}\paren{\iota_{W_h}}}_{\LL\paren{W_h, W}}.
    \end{align*}
    Using the uniform boundedness of $\mathcal{R}_{D^{t}}$ (\Cref{lem: basic properties of Rh: b}) and the last hypothesis, we obtain 
    \begin{equation}
        \label{eq: Tdh - Td tend to 0 2}
        \lim_{h\to 0} \norm{\paren{\iota_{W_h}\mathcal{R}_{D^{t}} - I_W}\widetilde{T}\iota_{W_h}}_{\LL\paren{W_h, W}} = 0.
    \end{equation}
    For the second term on the right-hand side of \eqref{eq: Tdh - Td tend to 0 1}, it follows from \eqref{eq: galerkin discretization} that $D_h^{\, t} = \mathcal{G}_h\paren{D^{\, t}}$, and so
    $$
    \norm{D^{\, t}_h\, w_h - \iota_{V_h}^{\, t}D^{\, t}\, w_h}_{V_h^\prime} = 0 \qqq \forall w_h\in W_h.
    $$
    This, together with \Cref{ass: W1,ass: DS}, allows us to apply \Cref{lem: R_h to I}, which yields
    \begin{equation}
        \label{eq: Tdh - Td tend to 0 3}
        \lim_{h\to 0}\norm{\paren{\iota_{W_h}\mathcal{R}_{D^{t}} - I_W}w}_W = 0 \qqq \forall w\in W.
    \end{equation}
    Since $J\in \KK\paren{W}$, \Cref{lem: compact uniform covergence} applies and gives
    $$
    \lim_{h\to 0} \norm{\paren{\iota_{W_h}\mathcal{R}_{D^{t}} - I_W}J\iota_{W_h}}_{\LL\paren{W_h, W}} = 0.
    $$
    Combining this with \eqref{eq: Tdh - Td tend to 0 1} and \eqref{eq: Tdh - Td tend to 0 2}, we obtain the desired result.
    \nextproofpart[proof: Tdh - Td tend to 0: b]
    First, we use \eqref{eq: defition of R_h}, \eqref{eq: definition of Td 1}, and \eqref{eq: definition of Tdh 1} to get
    \begin{align*}
        &\inprod{D_h v_h}{T_h^{\ast_d} w_h - \mathcal{R}_{D^t}T^{\ast_d}w_h}_{W_h^\prime, W_h} \\
        &\q = \inprod{D_h v_h}{T_h^{\ast_d} w_h}_{W_h^\prime, W_h} - \inprod{D_h v_h}{\mathcal{R}_{D^t}T^{\ast_d}w_h}_{W_h^\prime, W_h}\\
        &\q = \inprod{D_h T_h v_h}{w_h}_{W_h^\prime, W_h} - \inprod{D v_h}{T^{\ast_d}w_h}_{W^\prime, W}\\
        &\q = \inprod{D T_h v_h}{w_h}_{W^\prime, W} - \inprod{D T v_h}{w_h}_{W^\prime, W}\\
        &\q = \inprod{D \paren{T_h - T} v_h}{w_h}_{W^\prime, W},
    \end{align*}
    for all $v_h\in V_h$ and all $w_h\in W_h$. Since the sesquilinear form induced by $D_h^{\, t}$ is uniformly inf-sup stable, we obtain
    \begin{align*}
        \norm{T_h^{\ast_d} w_h - \mathcal{R}_{D^t}T^{\ast_d}w_h}_W &\le C\sup_{v_h\in V_h\setminus\left\{0_{V_h}\right\}} \dfrac{\abs{\inprod{D_h v_h}{T_h^{\ast_d} w_h - \mathcal{R}_{D^t}T^{\ast_d}w_h}_{W_h^\prime, W_h}}}{\norm{v_h}_{V}}\\
        &= C\sup_{v_h\in V_h\setminus\left\{0_{V_h}\right\}} \dfrac{\abs{\inprod{D \paren{T_h - T} v_h}{w_h}_{W^\prime, W}}}{\norm{v_h}_V}\\
        &\le C \norm{\delta_{T_h, T}\paren{\iota_{V_h}}}_{\LL\paren{V_h, V}}\norm{w_h}_W,
    \end{align*}
    for all $w_h\in W_h$. Therefore,
    $$
    \norm{\iota_{W_h}T_h^{\ast_d} - \iota_{W_h}\mathcal{R}_{D^t}T^{\ast_d}\iota_{W_h}}_{\LL\paren{W_h, W}} \le C \norm{\delta_{T_h, T}\paren{\iota_{V_h}}}_{\LL\paren{V_h, V}}.
    $$
    Using \Cref{ass: T3}, we have $\norm{\iota_{W_h}T_h^{\ast_d} - \iota_{W_h}\mathcal{R}_{D^t}T^{\ast_d}\iota_{W_h}}_{\LL\paren{W_h, W}}\to 0$ as $h\to 0$. The conclusion follows from this, the first assertion, and the estimate
    \begin{align*}
        &\norm{\delta_{T_h^{\ast_d}, T^{\ast_d}}\paren{\iota_{W_h}}}_{\LL\paren{W_h, W}} \\
        &\q = \norm{\iota_{W_h}T_h^{\ast_d} - T^{\ast_d}\iota_{W_h}}_{\LL\paren{W_h, W}}\\
        &\q \le \norm{\iota_{W_h}T_h^{\ast_d} - \iota_{W_h}\mathcal{R}_{D^t}T^{\ast_d}\iota_{W_h}}_{\LL\paren{W_h, W}} + \norm{\paren{\iota_{W_h}\mathcal{R}_{D^{t}} - I_W}T^{\ast_d}\iota_{W_h}}_{\LL\paren{W_h, W}}.
    \end{align*}
    \nextproofpart[proof: Tdh - Td tend to 0: c]
    The proof proceeds as in \Cref{lem: properties of Th inverse}, with $V, V_h, T$, and $T_h$ replaced by $W, W_h, T^{\ast_d}$, and $T_h^{\ast_d}$, respectively. In that argument, the second assertion plays the role of \Cref{ass: T3}. 
\end{proof}

\begin{remark}
    The condition $\norm{\delta_{\widetilde{T}_h, \widetilde{T}}\paren{\iota_{W_h}}}_{\LL\paren{W_h, W}}\to 0$ as $h\to 0$ in \Cref{lem: Tdh - Td tend to 0} is precisely the analogue of \Cref{ass: T3} with $V, V_h, T$, and $T_h$ replaced by $W, W_h, \widetilde{T}$, and $\widetilde{T}_h$, respectively.
\end{remark}

Combining \Cref{lem: relation between Td and T tilde,lem: Tdh - Td tend to 0}, we can now prove that \Cref{ass: P7} holds under suitable assumptions. This subsection ends with the following result.

\begin{lemma}[Reduction of \ref{ass: P7}]
    \label{lem: verification of P7}
    Assume that all hypotheses of \Cref{lem: Tdh - Td tend to 0} hold. Then, with $P$ in \eqref{eq: continuous OP} and $P_h$ in \eqref{eq: discrete OP}, we have
    \begin{enumerate}[label=(\alph*), ref=\thelemma(\alph*)]
        \item \label[lemma]{lem: verification of P7: a}
        $\norm{\delta_{T_h^{-\ast_d}, \paren{T_h^{-\ast_d}}^{t}}\paren{S_h} - \mathcal{G}_h\paren{\delta_{T^{-\ast_d}, \paren{T^{-\ast_d}}^{t}}\paren{S}}}_{\LL\paren{W_h, W_h^\prime}} \to 0$ as $h\to 0$.
        \item \label[lemma]{lem: verification of P7: b}
        In addition, if $\delta_{\widetilde{T}, \widetilde{T}^{\, t}}\paren{S}\in \KK\paren{W, W^\prime}$, then
        $$
        \lim_{h\to 0}\norm{P_h\left[\delta_{T_h^{-1}, T_h^{-t}}\paren{P_h^{-1}} - \mathcal{G}_h\paren{\delta_{T^{-1}, T^{-t}}\paren{P^{-1}}}\right]}_{\LL\paren{V_h}} = 0.
        $$
    \end{enumerate}
\end{lemma}

\begin{proof}
    \firstproofpart[proof: verification of P7: a]
    By expanding $\delta_{T_h^{-\ast_d}, \paren{T_h^{-\ast_d}}^{t}}\paren{S_h}$ and $\delta_{T^{-\ast_d}, \paren{T^{-\ast_d}}^{t}}\paren{S}$, we have
    \begin{align*}
        &\inprod{\left[\delta_{T_h^{-\ast_d}, \paren{T_h^{-\ast_d}}^{t}}\paren{S_h} - \mathcal{G}_h\paren{\delta_{T^{-\ast_d}, \paren{T^{-\ast_d}}^{t}}\paren{S}}\right]w_h}{\eta_h}_{W_h^\prime, W_h} \\
        &\q = \inprod{\left[S_hT_h^{-\ast_d} - \paren{T_h^{-\ast_d}}^{t}S_h\right]w_h}{\eta_h}_{W_h^\prime, W_h} - \inprod{\delta_{T^{-\ast_d}, \paren{T^{-\ast_d}}^{t}}\paren{S} w_h}{\eta_h}_{W^\prime, W}\\
        &\q = \inprod{\left[S_hT_h^{-\ast_d} - \paren{T_h^{-\ast_d}}^{t}S_h\right]w_h}{\eta_h}_{W_h^\prime, W_h} - \inprod{\left[ST^{-\ast_d} - \paren{T^{-\ast_d}}^{t}S\right]w_h}{\eta_h}_{W^\prime, W}\\
        &\q = \inprod{S_hT_h^{-\ast_d} w_h}{\eta_h}_{W_h^\prime, W_h} - \inprod{S_hw_h}{T_h^{-\ast_d}\eta_h}_{W_h^\prime, W_h}- \inprod{ST^{-\ast_d} w_h}{\eta_h}_{W^\prime, W} \\
        &\qq + \inprod{Sw_h}{T^{-\ast_d}\eta_h}_{W^\prime, W}\\
        &\q = \inprod{S\paren{T_h^{-\ast_d} - T^{-\ast_d}}w_h}{\eta_h}_{W^\prime, W} - \inprod{Sw_h}{\paren{T_h^{-\ast_d} - T^{-\ast_d}}\eta_h}_{W^\prime, W},
    \end{align*}
    for all $w_h, \eta_h\in W_h$. This implies
    \begin{align*}
        &\abs{\inprod{\left[\delta_{T_h^{-\ast_d}, \paren{T_h^{-\ast_d}}^{t}}\paren{S_h} - \mathcal{G}_h\paren{\delta_{T^{-\ast_d}, \paren{T^{-\ast_d}}^{t}}\paren{S}}\right]w_h}{\eta_h}_{W_h^\prime, W_h}} \\
        &\q \le \abs{\inprod{S\paren{T_h^{-\ast_d} - T^{-\ast_d}}w_h}{\eta_h}_{W^\prime, W}} + \abs{\inprod{Sw_h}{\paren{T_h^{-\ast_d} - T^{-\ast_d}}\eta_h}_{W^\prime, W}}\\
        &\q \le C \norm{\delta_{T_h^{-\ast_d}, T^{-\ast_d}}\paren{\iota_{W_h}}}_{\LL\paren{W_h, W}}\norm{w_h}_W\norm{\eta_h}_W,
    \end{align*}
    for all $w_h, \eta_h\in W_h$. Therefore,
    \begin{align*}
        & \norm{\delta_{T_h^{-\ast_d}, \paren{T_h^{-\ast_d}}^{t}}\paren{S_h} - \mathcal{G}_h\paren{\delta_{T^{-\ast_d}, \paren{T^{-\ast_d}}^{t}}\paren{S}}}_{\LL\paren{W_h, W_h^\prime}}\\
        &\q = \sup_{w_h\in W_h\setminus\left\{0_{W_h}\right\}} \dfrac{\norm{\left[\delta_{T_h^{-\ast_d}, \paren{T_h^{-\ast_d}}^{t}}\paren{S_h} - \mathcal{G}_h\paren{\delta_{T^{-\ast_d}, \paren{T^{-\ast_d}}^{t}}\paren{S}}\right]w_h}_{W_h^\prime}}{\norm{w_h}_W}\\
        &\q = \sup_{\substack{
        w_h\in W_h\setminus\left\{0_{W_h}\right\}\\
        \eta_h\in W_h\setminus\left\{0_{W_h}\right\}
        }}\dfrac{\abs{\inprod{\left[\delta_{T_h^{-\ast_d}, \paren{T_h^{-\ast_d}}^{t}}\paren{S_h} - \mathcal{G}_h\paren{\delta_{T^{-\ast_d}, \paren{T^{-\ast_d}}^{t}}\paren{S}}\right]w_h}{\eta_h}_{W_h^\prime, W_h}}}{\norm{w_h}_W\norm{\eta_h}_W}\\
        &\q \le C\norm{\delta_{T_h^{-\ast_d}, T^{-\ast_d}}\paren{\iota_{W_h}}}_{\LL\paren{W_h, W}}.
    \end{align*}
    Together with \Cref{lem: Tdh - Td tend to 0: c}, this proves the first assertion.
    \nextproofpart[proof: verification of P7: b]
    By \eqref{eq: definition of Tdh 2}, we have $D_h T_h^{-1} = \paren{T_h^{-\ast_d}}^{t} D_h$, and hence $T_h^{-t} D_h^{\, t} = D_h^{\, t}T_h^{-\ast_d}$. Combining with \eqref{eq: discrete OP} and \eqref{eq: generalized derivation 1}, we obtain
    \begin{align*}
        \delta_{T_h^{-1}, T_h^{-t}}\paren{P_h^{-1}} &= P_h^{-1}T_h^{-1} - T_h^{-t}P_h^{-1}\\
        &= D_h^{\, t}S_h^{-1}D_hT_h^{-1} - T_h^{-t}D_h^{\, t}S_h^{-1}D_h\\
        &= D_h^{\, t}S_h^{-1}\paren{T_h^{-\ast_d}}^{t} D_h - D_h^{\, t}T_h^{-\ast_d}S_h^{-1}D_h\\
        &= D_h^{\, t}\delta_{\paren{T_h^{-\ast_d}}^{t}, T_h^{-\ast_d}}\paren{S_h^{-1}}D_h\\
        &= - D_h^{\, t}S_h^{-1}\delta_{T_h^{-\ast_d}, \paren{T_h^{-\ast_d}}^{t}}\paren{S_h} S_h^{-1}D_h.
    \end{align*}
    Now, take an arbitrary $v_h\in V_h$. As in the proof of \Cref{lem: verification of P5}, let $w\paren{v_h} := S^{-1}D v_h\in W$. Then, $\mathcal{R}_{S}w\paren{v_h} = S_h^{-1}D_h v_h\in W_h$, and so
    \begin{equation}
        \label{eq: verification of P7 1}
        \delta_{T_h^{-1}, T_h^{-t}}\paren{P_h^{-1}}v_h = - D_h^{\, t}S_h^{-1}\delta_{T_h^{-\ast_d}, \paren{T_h^{-\ast_d}}^{t}}\paren{S_h}\mathcal{R}_{S}w\paren{v_h}.
    \end{equation}
    Similarly,
    $$
    \delta_{T^{-1}, T^{-t}}\paren{P^{-1}} = - D^{\, t}S^{-1}\delta_{T^{-\ast_d}, \paren{T^{-\ast_d}}^{t}}\paren{S} S^{-1}D.
    $$
    Further denote $\widetilde{w}\paren{v_h}:= S^{-1}\delta_{T^{-\ast_d}, \paren{T^{-\ast_d}}^{t}}\paren{S}w\paren{v_h}\in W$. Due to the above identity and \eqref{eq: defition of R_h}, it follows that
    \begin{align*}
        \inprod{\mathcal{G}_h\paren{\delta_{T^{-1}, T^{-t}}\paren{P^{-1}}} v_h}{u_h}_{V_h^\prime, V_h} &= \inprod{\delta_{T^{-1}, T^{-t}}\paren{P^{-1}} v_h}{u_h}_{V^\prime, V}\\
        &=- \inprod{D^{\, t}S^{-1}\delta_{T^{-\ast_d}, \paren{T^{-\ast_d}}^{t}}\paren{S} S^{-1}D v_h}{u_h}_{V^\prime, V}\\
        &=- \inprod{D^{\, t}S^{-1}\delta_{T^{-\ast_d}, \paren{T^{-\ast_d}}^{t}}\paren{S}w\paren{v_h}}{u_h}_{V^\prime, V}\\
        &=- \inprod{D^{\, t}\widetilde{w}\paren{v_h}}{u_h}_{V^\prime, V}\\
        &= - \inprod{D_h ^{\, t}\mathcal{R}_{D^{t}}\widetilde{w}\paren{v_h}}{u_h}_{V_h^\prime, V_h},
    \end{align*}
    for all $u_h\in V_h$. Therefore, 
    $$
    \mathcal{G}_h\paren{\delta_{T^{-1}, T^{-t}}\paren{P^{-1}}} v_h = -D_h ^{\, t}\mathcal{R}_{D^{t}}\widetilde{w}\paren{v_h}.
    $$
    Combining with \eqref{eq: verification of P7 1}, \eqref{eq: discrete OP}, and \Cref{ass: DS}, we obtain
    \begin{align*}
        &\norm{P_h\left[\delta_{T_h^{-1}, T_h^{-t}}\paren{P_h^{-1}} - \mathcal{G}_h\paren{\delta_{T^{-1}, T^{-t}}\paren{P^{-1}}}\right]}_{\LL\paren{V_h}} \\
        &\q = \sup_{v_h\in V_h\setminus\left\{0_{V_h}\right\}} \dfrac{\norm{P_h\left[\delta_{T_h^{-1}, T_h^{-t}}\paren{P_h^{-1}} - \mathcal{G}_h\paren{\delta_{T^{-1}, T^{-t}}\paren{P^{-1}}}\right]v_h}_V}{\norm{v_h}_V} \\
        &\q = \sup_{v_h\in V_h\setminus\left\{0_{V_h}\right\}} \dfrac{\norm{D_h^{-1}S_hD_h^{-t}\left[\delta_{T_h^{-1}, T_h^{-t}}\paren{P_h^{-1}} - \mathcal{G}_h\paren{\delta_{T^{-1}, T^{-t}}\paren{P^{-1}}}\right]v_h}_V}{\norm{v_h}_V} \\
        &\q = \sup_{v_h\in V_h\setminus\left\{0_{V_h}\right\}} \dfrac{\norm{D_h^{-1}\delta_{T_h^{-\ast_d}, \paren{T_h^{-\ast_d}}^{t}}\paren{S_h}\mathcal{R}_{S}w\paren{v_h} - D_h^{-1} S_h \mathcal{R}_{D^{t}}\widetilde{w}\paren{v_h}}_V}{\norm{v_h}_V} \\
        &\q \le C\sup_{v_h\in V_h\setminus\left\{0_{V_h}\right\}}\dfrac{\norm{\delta_{T_h^{-\ast_d}, \paren{T_h^{-\ast_d}}^{t}}\paren{S_h}\mathcal{R}_{S}w\paren{v_h} - S_h \mathcal{R}_{D^{t}}\widetilde{w}\paren{v_h}}_{W_h^\prime}}{\norm{v_h}_V} \\
        &\q = C \sup_{\substack{
        v_h\in V_h\setminus\left\{0_{V_h}\right\}\\
        w_h\in W_h\setminus\left\{0_{W_h}\right\}
        }} \dfrac{\abs{\inprod{\delta_{T_h^{-\ast_d}, \paren{T_h^{-\ast_d}}^{t}}\paren{S_h}\mathcal{R}_{S}w\paren{v_h} - S_h \mathcal{R}_{D^{t}}\widetilde{w}\paren{v_h}}{w_h}_{W_h^\prime, W_h}}}{\norm{v_h}_V\norm{w_h}_W}. 
    \end{align*}
    Using \eqref{eq: galerkin discretization} and the definition of $\widetilde{w}\paren{v_h}$, we split
    \begin{align*}
        & \delta_{T_h^{-\ast_d}, \paren{T_h^{-\ast_d}}^{t}}\paren{S_h}\mathcal{R}_{S}w\paren{v_h} - S_h \mathcal{R}_{D^{t}}\widetilde{w}\paren{v_h}\\
        &\q = \left[\delta_{T_h^{-\ast_d}, \paren{T_h^{-\ast_d}}^{t}}\paren{S_h} - \mathcal{G}_h\paren{\delta_{T^{-\ast_d}, \paren{T^{-\ast_d}}^{t}}\paren{S}}\right]\mathcal{R}_{S}w\paren{v_h}\\
        &\qq + \mathcal{G}_h\paren{\delta_{T^{-\ast_d}, \paren{T^{-\ast_d}}^{t}}\paren{S}}\mathcal{R}_{S}w\paren{v_h} - \iota_{W_h}^{\, t}\delta_{T^{-\ast_d}, \paren{T^{-\ast_d}}^{t}}\paren{S}w\paren{v_h}\\
        &\qq + \iota_{W_h}^{\, t}\delta_{T^{-\ast_d}, \paren{T^{-\ast_d}}^{t}}\paren{S}w\paren{v_h} - S_h \mathcal{R}_{D^{t}}\widetilde{w}\paren{v_h}\\
        &\q = \left[\delta_{T_h^{-\ast_d}, \paren{T_h^{-\ast_d}}^{t}}\paren{S_h} - \mathcal{G}_h\paren{\delta_{T^{-\ast_d}, \paren{T^{-\ast_d}}^{t}}\paren{S}}\right]\mathcal{R}_{S}w\paren{v_h}\\
        &\qq + \iota_{W_h}^{\, t}\delta_{T^{-\ast_d}, \paren{T^{-\ast_d}}^{t}}\paren{S}\iota_{W_h}\mathcal{R}_{S}w\paren{v_h} - \iota_{W_h}^{\, t}\delta_{T^{-\ast_d}, \paren{T^{-\ast_d}}^{t}}\paren{S}w\paren{v_h}\\
        &\qq + \iota_{W_h}^{\, t}\delta_{T^{-\ast_d}, \paren{T^{-\ast_d}}^{t}}\paren{S}w\paren{v_h} - \iota_{W_h}^{\, t}S\iota_{W_h}\mathcal{R}_{D^{t}}S^{-1}\delta_{T^{-\ast_d}, \paren{T^{-\ast_d}}^{t}}\paren{S}w\paren{v_h}\\
        &\q = \left[\delta_{T_h^{-\ast_d}, \paren{T_h^{-\ast_d}}^{t}}\paren{S_h} - \mathcal{G}_h\paren{\delta_{T^{-\ast_d}, \paren{T^{-\ast_d}}^{t}}\paren{S}}\right]\mathcal{R}_{S}w\paren{v_h}\\
        &\qq + \iota_{W_h}^{\, t}\delta_{T^{-\ast_d}, \paren{T^{-\ast_d}}^{t}}\paren{S}\paren{\iota_{W_h}\mathcal{R}_{S} - I_W}w\paren{v_h}\\
        &\qq + \iota_{W_h}^{\, t} S\paren{I_W - \iota_{W_h}\mathcal{R}_{D^{t}}}S^{-1}\delta_{T^{-\ast_d}, \paren{T^{-\ast_d}}^{t}}\paren{S}w\paren{v_h}.
    \end{align*}
    On the other hand, \Cref{lem: basic properties of Rh: b} gives
    $$
    \norm{\mathcal{R}_{S} w\paren{v_h}}_W\le C\norm{w\paren{v_h}}_W \le C\norm{v_h}_V\qqq \forall v_h\in V_h.
    $$
    Altogether, we have
    \begin{align*}
        &\norm{P_h\left[\delta_{T_h^{-1}, T_h^{-t}}\paren{P_h^{-1}} - \mathcal{G}_h\paren{\delta_{T^{-1}, T^{-t}}\paren{P^{-1}}}\right]}_{\LL\paren{V_h}}\\
        &\q \le C \sup_{\substack{
        v_h\in V_h\setminus\left\{0_{V_h}\right\}\\
        w_h\in W_h\setminus\left\{0_{W_h}\right\}
        }} \dfrac{\abs{\inprod{\delta_{T_h^{-\ast_d}, \paren{T_h^{-\ast_d}}^{t}}\paren{S_h}\mathcal{R}_{S}w\paren{v_h} - S_h \mathcal{R}_{D^{t}}\widetilde{w}\paren{v_h}}{w_h}_{W_h^\prime, W_h}}}{\norm{v_h}_V\norm{w_h}_W}\\
        &\q \le C\norm{\delta_{T_h^{-\ast_d}, \paren{T_h^{-\ast_d}}^{t}}\paren{S_h} - \mathcal{G}_h\paren{\delta_{T^{-\ast_d}, \paren{T^{-\ast_d}}^{t}}\paren{S}}}_{\LL\paren{W_h, W_h^\prime}}\\
        &\qq + C\norm{\delta_{T^{-\ast_d}, \paren{T^{-\ast_d}}^{t}}\paren{S}\paren{\iota_{W_h}\mathcal{R}_{S} - I_W}}_{\LL\paren{W, W^\prime}} \\
        &\qq + C\norm{\paren{I_W - \iota_{W_h}\mathcal{R}_{D^{t}}}S^{-1}\delta_{T^{-\ast_d}, \paren{T^{-\ast_d}}^{t}}\paren{S}}_{\LL\paren{W}}\\
        &\q = C\norm{\delta_{T_h^{-\ast_d}, \paren{T_h^{-\ast_d}}^{t}}\paren{S_h} - \mathcal{G}_h\paren{\delta_{T^{-\ast_d}, \paren{T^{-\ast_d}}^{t}}\paren{S}}}_{\LL\paren{W_h, W_h^\prime}}\\
        &\qq + C\norm{\left[\paren{\iota_{W_h}\mathcal{R}_{S}}^\ast - I_W\right]\left[\delta_{T^{-\ast_d}, \paren{T^{-\ast_d}}^{t}}\paren{S}\right]^\ast}_{\LL\paren{W^\prime, W}} \\
        &\qq + C\norm{\paren{I_W - \iota_{W_h}\mathcal{R}_{D^{t}}}S^{-1}\delta_{T^{-\ast_d}, \paren{T^{-\ast_d}}^{t}}\paren{S}}_{\LL\paren{W}}.
    \end{align*}
    It follows from \Cref{lem: relation between Td and T tilde} that $\delta_{T^{\ast_d}, \paren{T^{\ast_d}}^{t}}\paren{S}\in \KK\paren{W, W^\prime}$. Applying \eqref{eq: generalized derivation 2} then yields $\delta_{T^{-\ast_d}, \paren{T^{-\ast_d}}^{t}}\paren{S}\in \KK\paren{W, W^\prime}$. Consequently,
    $$
    \left[\delta_{T^{-\ast_d}, \paren{T^{-\ast_d}}^{t}}\paren{S}\right]^\ast \in \KK\paren{W^\prime, W}, \qqq S^{-1}\delta_{T^{-\ast_d}, \paren{T^{-\ast_d}}^{t}}\paren{S}\in \KK\paren{W}.
    $$
    From \eqref{eq: galerkin discretization}, we get $S_h^{\, t} = \mathcal{G}_h\paren{S^{\, t}}$, and hence
    $$
    \norm{S^{\, t}_h\, w_h - \iota_{W_h}^{\, t}S^{\, t}\, w_h}_{W_h^\prime} = 0 \qqq \forall w_h\in W_h.
    $$
    Together with \Cref{ass: W1,ass: DS}, all the hypotheses of  \Cref{lem: R_h hilbert adjoint to I} are satisfied. Therefore, $\paren{\iota_{W_h}\mathcal{R}_{S}}^\ast\to I_W$ strongly as $h\to 0$. Recall from \eqref{eq: Tdh - Td tend to 0 3} that $\iota_{W_h}\mathcal{R}_{D^{t}}\to I_W$ strongly as $h\to 0$. \Cref{lem: compact uniform covergence} can thus be applied, giving
    \begin{align*}
        & \lim_{h\to 0} \norm{\left[\paren{\iota_{W_h}\mathcal{R}_{S}}^\ast - I_W\right]\left[\delta_{T^{-\ast_d}, \paren{T^{-\ast_d}}^{t}}\paren{S}\right]^\ast}_{\LL\paren{W^\prime, W}} = 0,\\
        & \lim_{h\to 0} \norm{\paren{I_W - \iota_{W_h}\mathcal{R}_{D^{t}}}S^{-1}\delta_{T^{-\ast_d}, \paren{T^{-\ast_d}}^{t}}\paren{S}}_{\LL\paren{W}} = 0.
    \end{align*}
    These limits, together with the first assertion, complete the proof.
\end{proof}

\subsection{GMRES convergence}
\label{subsec: GMRES convergence}

In this subsection, we collect all sufficient conditions for applying the theory in \Cref{sec: Discretization and mesh-independent convergence estimates} to operator preconditioning and state the corresponding specialization.

\begin{assumption}[Specialized assumptions]{OP}
    \label{ass: OP}
    \Cref{ass: B,ass: V,ass: T,ass: P,ass: W,ass: DS} are consolidated, specialized, and supplemented as follows:
    \begin{assumptionitems}
        \item\label{ass: OP2}
        $\inprod{B v}{v}_{V^\prime, V}\ge 0$ for all $v\in V$.
        \item\label{ass: OP4}
        $S- S^{\, t}\in \KK\paren{W, W^\prime}$.
        \item\label{ass: OP5}
        $\delta_{T, T^{-t}}\paren{B}\in \KK\paren{V, V^\prime}$.
        \item\label{ass: OP6}
        $\delta_{\widetilde{T}, \widetilde{T}^{\, t}}\paren{S}\in \KK\paren{W, W^\prime}$.
        \item\label{ass: OP7}
        $\delta_{T, \widetilde{T}^{\, t}}\paren{D}\in \KK\paren{V, W^\prime}$ or $\delta_{T, -\widetilde{T}^{\, t}}\paren{D}\in \KK\paren{V, W^\prime}$.
        \item\label{ass: OP8}
        There exists $d\in \N$ such that $\operatorname{dim} V_h \le C h^{-d}$ for all $h\in \mathcal{H}$.
        \item\label{ass: OP9}
        $\operatorname{dim} W_h = \operatorname{dim} V_h$ for all $h\in \mathcal{H}$.
    \end{assumptionitems}
    As $h\to 0$, assume that
    \begin{assumptionitems}[start = 10]
        \item\label{ass: OP10}
        $\inf_{v_h\in V_h} \norm{v_h - v}_{V} \to 0$ for all $v\in V$.
        \item\label{ass: OP11}
        $\inf_{w_h\in W_h} \norm{w_h - w}_{W} \to 0$ for all $w\in W$.
        \item\label{ass: OP12}
        $\norm{\delta_{T_h, T}\paren{\iota_{V_h}}}_{\LL\paren{V_h, V}}\to 0$.
        \item\label{ass: OP13}
        $\norm{\delta_{\widetilde{T}_h, \widetilde{T}}\paren{\iota_{W_h}}}_{\LL\paren{W_h, W}}\to 0$.
    \end{assumptionitems}
    Finally, 
    \begin{assumptionitems}[start = 14]
        \item\label{ass: OP14}
        The sesquilinear forms induced by $D_h$ and $S_h$ are uniformly inf-sup stable for all $h\in \mathcal{H}_\ast$.
    \end{assumptionitems}
\end{assumption}

\begin{corollary}[Specialization to operator preconditioning]
    \label{coro: gmres for OP}
    Let $A$ be the operator in \eqref{eq: weakly T coercive}, with $A_h, B_h$, and $K_h$ defined in \eqref{eq: galerkin discretizations}. Assume that \Cref{ass: OP} holds and $A$ is injective. Then, with $P_h$ in \eqref{eq: discrete OP} and $\mathbf{P} = \mathbf{D}^{-1}\mathbf{S}\mathbf{D}^{-\mathrm{H}}$, \Cref{theo: gmres convergence discrete level}, \Cref{rem: bounded iteration number}, \Cref{cor: gmres convergence matrix level}, and \Cref{cor: euclidean gmres} apply. 
\end{corollary}

\section{Examples from Maxwell problems}
\label{sec: Examples from Maxwell problems}

We now apply operator preconditioning to the systems arising from two Maxwell problems and show that \Cref{ass: OP} holds in both cases. Here, $V$ and $W$ admit the decompositions
$$
V = V^{r}\oplus V^0, \qqq W = W^{r}\oplus W^0,
$$
where $V^{r}$ and $W^r$ contain functions with enhanced regularity, while $V^0$ and $W^0$ lie in suitable operator kernels. Accordingly, $T$ and $\widetilde{T}$ are the sign-flip operators
$$
T\paren{v^r + v^0} = v^{r} - v^0,\qqq \widetilde{T}\paren{w^r + w^0} = w^{r} - w^0,
$$
for all $v^r\in V^r, v^0\in V^0$ and all $w^r\in W^r, w^0\in W^0$. It follows that $T^2=I_V$ and $\widetilde{T}^2=I_W$. Subsequently, the condition $A$ is weakly $T$-coercive is expressed through the generalized G{\aa}rding inequality; see \eqref{eq: weakly T coercive} and \eqref{eq: generalized garding inequality}. 

Consider the finite-dimensional subspaces $V_h$ and $W_h$. In the examples below, \Cref{ass: OP10,ass: OP11} follow from the density argument in \cite[Sect. 26.3.3]{EG2021} and the corresponding interpolation estimates. We also assume decompositions
$$
V_h=V_h^r\oplus V_h^0,\qqq W_h=W_h^r\oplus W_h^0,
$$
which define the discrete sign-flip operators $T_h$ and $\widetilde{T}_h$, respectively. For these sign-flip operators, the following lemma proves that \Cref{ass: OP12,ass: OP13} are equivalent to the corresponding gap properties: For any pair $\paren{Y_h, Y}$ exhibiting the considered decompositions, set
$$
\delta_\oplus\paren{Y_h, Y}:= \max\left\{\delta\paren{Y_h^r, Y^r}, \delta\paren{Y_h^0, Y^0}\right\},
$$
where
$$
\delta\paren{Y_h^i, Y^i}:= \sup_{y_h\in Y_h^i\setminus\left\{0_{Y_h}\right\}} \inf_{y\in Y^i} \dfrac{\norm{y_h - y}_Y}{\norm{y_h}_Y}\qqq i\in \left\{r, 0\right\}.
$$

\begin{lemma}
    \label{lem: GAP properties}
    \Cref{ass: OP12} is equivalent to $\delta_\oplus\paren{V_h, V}\to 0$ as $h\to 0$, while \Cref{ass: OP13} is equivalent to $\delta_\oplus\paren{W_h, W}\to 0$ as $h\to 0$. 
\end{lemma}

\begin{proof}
    We only prove the first assertion, as the second one is analogous. Let $\Pi_{V^r}\in \LL\paren{V}$ denote the projection onto $V^r$ along $V^0$, then $\Pi_{V^r}=\frac{1}{2}\paren{I_V+T}$. For the forward implication, take $v_h^r\in V_h^r$. Since $T_h v_h^r = v_h^r$, we have
    $$
    \inf_{v^r\in V^r}\norm{v_h^r - v^r}_V \le \norm{v_h^r - \Pi_{V^r} v_h^r}_V = \dfrac{1}{2}\norm{v_h^r - T v_h^r}_V = \dfrac{1}{2}\norm{\paren{T_h - T}v_h^r}_V,
    $$
    for all $v_h^r\in V_h^r$. Taking the supremum over $v_h^r\in V_h^r\setminus\left\{0_{V_h}\right\}$ yields
    $$
    \delta\paren{V_h^r, V^r} \le \dfrac{1}{2} \norm{\delta_{T_h, T}\paren{\iota_{V_h}}}_{\LL\paren{V_h, V}}.
    $$
    Similarly, $\delta\paren{V_h^0, V^0} \le \frac{1}{2} \norm{\delta_{T_h, T}\paren{\iota_{V_h}}}_{\LL\paren{V_h, V}}$. Hence, \Cref{ass: OP12} implies $\delta_\oplus\paren{V_h, V}\to 0$ as $h\to 0$.

    Conversely, take $v_h\in V_h$ and write $v_h= v_h^r + v_h^0$, where $v_h^r\in V_h^r$ and $v_h^0\in V_h^0$. Since $v_h = \Pi_{V^r} v_h + \paren{I_V- \Pi_{V^r}}v_h$, we have $v_h^r - \Pi_{V^r} v_h = \paren{I_V - \Pi_{V^r}}v_h - v_h^0$, and hence  
    $$
    T_h v_h - Tv_h = \paren{v_h^r - v_h^0} - \left[\Pi_{V^r} v_h - \paren{I_V - \Pi_{V^r}}v_h\right] = 2\paren{v_h^r - \Pi_{V^r} v_h}.
    $$
    Continue splitting $v_h^r - \Pi_{V^r} v_h = \paren{v_h^r - \Pi_{V^r} v_h^r} - \Pi_{V^r} v_h^0$. Together with \cite[Thm. 3.2]{Buffa2005} and its proof, this implies
    \begin{align*}
        \norm{T_h v_h - Tv_h}_V &\le 2 \paren{\norm{v_h^r - \Pi_{V^r} v_h^r}_V + \norm{\Pi_{V^r} v_h^0}_V}\\
        &\le C\delta_\oplus\paren{V_h, V}\paren{\norm{v_h^r}_V + \norm{v_h^0}_V}\\
        &\le C\delta_\oplus\paren{V_h, V}\norm{v_h}_V,
    \end{align*}
    for all $v_h\in V_h$ and all $h\in \mathcal{H}_\ast$. The converse implication follows.
\end{proof}

Following the terminology of \cite[Sect. 3]{Buffa2005}, we refer to the conditions in \Cref{lem: GAP properties} as (GAP)$_V$ and (GAP)$_W$, respectively. In the examples below, we verify them instead of \Cref{ass: OP12,ass: OP13}.

\begin{remark}
    The proof of \Cref{lem: GAP properties} invoked the fact that under (GAP)$_V$, the decomposition $V_h= V_h^r\oplus V_h^0$ is uniformly stable for all $h\in \mathcal{H}_\ast$ \cite[Thm. 3.2]{Buffa2005}, i.e.,
    $$
    \norm{v_h^r}_V + \norm{v_h^0}_V \le C \norm{v_h}_V \qqq \forall h\in \mathcal{H}_\ast.
    $$
    Analogously, (GAP)$_W$ yields the uniform stability of the decomposition $W_h=W_h^r\oplus W_h^0$ for all $h\in \mathcal{H}_\ast$. We also note that due to \Cref{lem: GAP properties}, \Cref{lem: well-posedness of discrete problem} recovers the results in \cite[Thm. 3.7]{Buffa2005} whenever $T$ and $T_h$ are sign-flip operators. 
\end{remark}

Next, let $\Om \subset \R^3$ be a bounded Lipschitz open set with connected complement $\Om_{\mathrm{c}}:= \R^3\setminus \overline{\Om}$, but possibly disconnected boundary $\Gm:= \partial\Om$. We refer to \cite[Sect. 2.4]{Hiptmair2002} and \cite[Sect. 2]{BH2003} for the standard Sobolev spaces arising in Maxwell problems and their associated norms. Let $\mathbf{n}\in \LLs^\infty\paren{\Gm}$ be the outward unit normal to $\Gm$, and $\gm$ be the classical trace operator defined on $\Om$. For $\vb\in \CCs^\infty\paren{\overline{\Om}}$, the Dirichlet trace operator is given by $\gm_D\, \vb := \gm\, \vb \times \mathbf{n}$. It then extends continuously to a bounded linear operator $\gm_D: \HHs\paren{\curlt, \Om}\to \HHs^{-1/2}_\times\paren{\operatorname{div}_\Gm, \Gm}$ \cite[Thm. 3]{Buffa2003}. Notably, $\HHs^{-1/2}_\times\paren{\operatorname{div}_\Gm, \Gm}$ is self-dual with respect to the continuous extension of the sesquilinear pairing
$$
\inprod{\ub}{\vb}_{\times, \Gm} := \int_\Gm \paren{\ub\times \mathbf{n}} \cdot \overline{\vb} \ds \qqq \forall \ub, \vb \in \LLs^2_{\tv}\paren{\Gm},
$$
see \cite[Thm. 2]{BH2003}. Given $\mu^{-1}\in \Ls^\infty\paren{\Om}$, we introduce
$$
\HHs_{\mu}\paren{\curlt^2, \Om} := \left\{\vb \in \HHs\paren{\curlt, \Om} \mid \curlt \, \mu^{-1} \curlt\, \vb \in \LLs^2\paren{\Om}\right\}
$$
as a natural domain of the Neumann trace operator $\gm_N\, \vb := \gm_D\paren{\mu^{-1} \curlt\, \vb}$. Then, $\gm_N: \HHs_{\mu}\paren{\curlt^2, \Om}\to \HHs^{-1/2}_\times\paren{\operatorname{div}_\Gm, \Gm}$ is a bounded linear operator; see \cite[Sect. 3]{Hiptmair2002B} for the case $\mu>0$. Analogously, $\gm_D^{\mathrm{c}}\, \vb = \gm^{\mathrm{c}}\, \vb\times \mathbf{n}$ where $\gm^{\mathrm{c}}$ is associated with $\Om_{\mathrm{c}}$, and $\gm_N^{\mathrm{c}} \vb := \gm_D^{\mathrm{c}}\paren{\mu_{\mathrm{c}}^{-1} \curlt\, \vb}$ with $\mu_{\mathrm{c}}> 0$. The former extends continuously to a continuous linear operator $\gm_D^{\mathrm{c}}: \HHs_{\text{loc}}\paren{\curlt, \Om_{\mathrm{c}}}\to \HHs^{-1/2}_\times\paren{\operatorname{div}_\Gm, \Gm}$, while the latter defines a continuous linear operator $\gm_N^{\mathrm{c}}: \HHs_{\text{loc}}\paren{\curlt^2, \Om_{\mathrm{c}}}\to \HHs^{-1/2}_\times\paren{\operatorname{div}_\Gm, \Gm}$.

Let $\kappa > 0$ and, for $\sigma\in \left\{0, \kappa, \operatorname{i}\kappa\right\}$, define $G_\sigma\paren{\xb, \yb}:= \operatorname{exp}\paren{\operatorname{i}\sigma \abs{\xb-\yb}}/ 4\pi\abs{\xb-\yb}$ with $\xb, \yb \in \R^3, \xb\ne \yb$. The scalar and vector single layer potentials are defined as
$$
\Psi_V^\sigma\paren{v}\paren{\xb}:= \int_\Gm G_\sigma\paren{\xb, \yb} v\paren{\yb} \ds \paren{\yb}, \q \bm{\Psi}_{\bm{A}}^\sigma\paren{\vb}\paren{\xb}:= \int_\Gm G_\sigma\paren{\xb, \yb} \vb\paren{\yb} \ds \paren{\yb},
$$
with $\xb \in \Om\cup \Om_{\mathrm{c}}$. Applying the average trace operators $\left\{\gm\right\}_\Gm:= \frac{1}{2}\paren{\gm + \gm^{\mathrm{c}}}$ and $\left\{\gm_D\right\}_\Gm:= \frac{1}{2}\paren{\gm_D + \gm_D^{\mathrm{c}}}$, we obtain 
$$
\operatorname{V}_\sigma := \left\{\gm\right\}_\Gm\bm{\Psi}_{V}^\sigma, \qqq \operatorname{A}_\sigma:= \left\{\gm_D\right\}_\Gm\bm{\Psi}_{\bm{A}}^\sigma.
$$
For $\sigma\in \left\{\kappa, \operatorname{i}\kappa\right\}$, the Maxwell single and double layer potentials are given by
$$
\bm{\Psi}^\sigma_{SL}\paren{\vb} := \dfrac{1}{\sigma^2}\mathbf{grad}\Psi_V^\sigma\paren{\operatorname{div}_\Gm \vb} + \bm{\Psi}_{\bm{A}}^\sigma\paren{\vb}, \qqq \bm{\Psi}^\sigma_{DL}\paren{\vb} := \curlt \bm{\Psi}_{\bm{A}}^\sigma \paren{\vb}.
$$
The corresponding Maxwell single and double layer boundary integral operators are
$$
\operatorname{S}_\sigma := \left\{\gm_D\right\}_\Gm \bm{\Psi}^\sigma_{SL},\qqq \operatorname{C}_\sigma := \left\{\gm_D\right\}_\Gm \bm{\Psi}^\sigma_{DL}.
$$
All the integral operators are linear and continuous, with $\operatorname{V}_\sigma : \Hs^{-1/2}\paren{\Gm}\to \Hs^{1/2}\paren{\Gm}$ and $\operatorname{A}_\sigma : \HHs^{-1/2}_\times\paren{\Gm}\to \HHs^{1/2}_\times\paren{\Gm}$, while $\operatorname{S}_\sigma, \operatorname{C}_\sigma: \HHs^{-1/2}_\times\paren{\operatorname{div}_\Gm, \Gm}\to \HHs^{-1/2}_\times\paren{\operatorname{div}_\Gm, \Gm}$. For $\sigma\in \left\{\kappa, \operatorname{i}\kappa\right\}$, these properties are stated in \cite[Thm. 3.1]{LC2024B}. For $\operatorname{V}_0$ and $\operatorname{A}_0$, they follow from \cite[Thm. 3.8]{BHVS2003} and the continuity of the trace operators. 

Now, assume that $\Om$ is a polyhedron. Let $\left\{\Om_h\right\}_{h\in \mathcal{H}}$ and $\left\{\Gm_h\right\}_{h\in \mathcal{H}}$ be quasi-uniform families of meshes of $\Om$ and $\Gm$, respectively \cite[Def. 22.20]{EG2021a}. The two families may be independent; whenever they are used together, $\Gm_h$ is induced from $\Om_h$, and hence inherits its shape regularity and quasi-uniformity. Denoting the cardinality by $\#$, we have
$$
\# \Om_h \le C h^{-3}, \qqq \# \Gm_h \le C h^{-2} \qqq \forall h\in \mathcal{H}.
$$
In the examples below, $V_h$ is constructed on $\Om_h$ or $\Gm_h$. Since the polynomial degrees are fixed, these estimates imply \Cref{ass: OP8}.

It thus remains to verify \Cref{ass: OP2,ass: OP4,ass: OP5,ass: OP6,ass: OP7}, \ref{ass: OP9}, (GAP)$_V$, (GAP)$_W$, and \ref{ass: OP14}. Finally, for Maxwell problems, the injectivity of $A$ is expressed by one of the following assumptions:

\begin{assumption}{A}
    \label{ass: A}
    Assume that $\omega > 0$. Depending on the problem, one of the following is imposed:
    \begin{assumptionitems}
        \item\label{ass: A1}
        $\mu, \varepsilon\in \Ls^\infty\paren{\Om}$ and satisfy $0< c\le \mu, \varepsilon\le C$ almost everywhere in $\Om$. The problem $\curlt\, \mu^{-1}\curlt\, \ub - \omega^2 \varepsilon \ub = \bm{0}$ in $\Om$ subject to $\gm_D \, \ub = \bm{0}$ on $\Gm$ admits only a trivial solution.
        \item\label{ass: A2}
        $\mu_{\mathrm{c}}, \varepsilon_{\mathrm{c}}> 0$. The problem $\curlt\, \mu_{\mathrm{c}}^{-1}\curlt\, \ub - \omega^2 \varepsilon_{\mathrm{c}} \ub = \bm{0}$ in $\Om$ subject to $\gm_D \, \ub = \bm{0}$ on $\Gm$ admits only a trivial solution.
    \end{assumptionitems}
\end{assumption}

\subsection{The Maxwell source problem}
\label{subsec: The Maxwell source problem}

In this section, we consider the boundary value problem
$$
\left\{
    \begin{array}{@{}r@{\;}c@{\;}l@{\qqq}l@{\;}l@{}l@{}}
    \curlt\, \mu^{-1}\curlt\, \eb - \omega^2 \varepsilon \eb
    & = & \bm{f}
    & \text{in} & \Om, & \\
    \gm_D\, \eb & = & \bm{0} & \text{on} & \Gm. &
\end{array}
\right.
$$
Its variational formulation reads: Find $\eb\in \HHs_0\paren{\curlt, \Om}$ such that
$$
\paren{\mu^{-1}\curlt\, \eb, \curlt\, \vb}_{\LLs^2\paren{\Om}} - \omega^2 \paren{\varepsilon  \eb, \vb}_{\LLs^2\paren{\Om}} = \paren{\bm{f}, \vb}_{\LLs^2\paren{\Om}} \q \forall \vb\in \HHs_0\paren{\curlt, \Om}, 
$$
where $\bm{f}\in \LLs^2\paren{\Om}$. See \cite[Thm. 4.1]{Buffa2005} for its well-posedness under \Cref{ass: A1}. Choose $V=\HHs_0\paren{\curlt, \Om}$, then 
$$
\inprod{A\ub}{\vb}_{V^\prime, V} = \paren{\mu^{-1}\curlt\, \ub, \curlt\, \vb}_{\LLs^2\paren{\Om}} - \omega^2 \paren{\varepsilon  \ub, \vb}_{\LLs^2\paren{\Om}}.
$$
Recall from \cite[Eq. (5.6)]{Hiptmair2002} the choice $V^0 = \HHs_0\paren{\curlt\, 0, \Om}$ and
$$
V^r = \left\{\vb^r\in V\mid \paren{\vb^r, \vb^0}_{\LLs^2\paren{\Om}} = 0 \text{ for all } \vb^0 \in V^0\right\}\hookrightarrow\hookrightarrow \LLs^2\paren{\Om}.
$$
Consider
\begin{equation}
    \label{eq: B in Maxwell source}
    \inprod{B\ub}{\vb}_{V^\prime, V} = \paren{\mu^{-1}\curlt\, \ub, \curlt\, \vb}_{\LLs^2\paren{\Om}} + \omega^2 \paren{\varepsilon  \ub, \vb}_{\LLs^2\paren{\Om}}.
\end{equation}
Under \Cref{ass: A1}, $B$ is coercive with respect to the standard $\HHs\paren{\curlt, \Om}$-norm and satisfies \Cref{ass: OP2}. Since $\curlt\,  T\vb = \curlt\, \vb$ for all $\vb\in V$, we have
\begin{align*}
    \inprod{T^{\, t}A \ub}{\vb}_{V^\prime, V} &= \inprod{A\ub}{T\vb}_{V^\prime, V} \\
    &= \paren{\mu^{-1}\curlt\, \ub, \curlt\, \vb}_{\LLs^2\paren{\Om}} - \omega^2 \paren{\varepsilon \ub, \vb^r-\vb^0}_{\LLs^2\paren{\Om}}\\
    &= \inprod{B\ub}{\vb}_{V^\prime, V} - 2\omega^2\paren{\varepsilon \ub, \vb^r }_{\LLs^2\paren{\Om}},
\end{align*}
and hence $A$ is weakly $T$-coercive with $\inprod{K\ub}{\vb}_{V^\prime, V} = 2\omega^2\paren{\varepsilon \ub, \vb^r }_{\LLs^2\paren{\Om}}$. Moreover, combining \eqref{eq: weakly T coercive} with $A=A^{\, t}$ and $B=B^{\, t}$ yields
$$
\paren{B-K}T = T^{\, t}AT= T^{\, t}\paren{B-K^{\, t}},
$$
and so $BT-T^{\, t}B=KT-T^{\, t}K^{\, t}\in \mathcal{K}\paren{V, V^\prime}$. Together with $T^2=I_V$, this verifies \Cref{ass: OP5}. 

We take $W=V$ and, following the principle in \cite[Sect. 3]{Hiptmair2006}, consider the canonical preconditioner
\begin{equation}
    \label{eq: S in maxwell source problem}
    S=D=B.
\end{equation}
\Cref{ass: OP4} is immediate. With $\widetilde{T} =T$, we also have $S\widetilde{T}-\widetilde{T}^{\, t}S = DT-\widetilde{T}^{\, t}D = BT-T^{\, t}B \in \mathcal{K}\paren{V, V^\prime}$, as required by \Cref{ass: OP6,ass: OP7}. 

For discretization, let $V_h=W_h$ be the space of N{\' e}d{\' e}lec elements of the first family of fixed degree $i$ with homogeneous boundary conditions, built on $\Om_h$ with $i\in \left\{0\right\}\cup \N$ \cite[Sect. 19.2.2]{EG2021a}. Clearly, \Cref{ass: OP9} is satisfied. As in \cite[Sect. 4.2]{Hiptmair2002}, we set $V_h^0 = V_h\cap \operatorname{ker}\curlt$ and
$$
V_h^r = \left\{\vb^r_h\in V_h\mid \paren{\vb^r_h, \vb^0_h}_{\LLs^2\paren{\Om}} = 0 \text{ for all } \vb^0_h \in V^0_h\right\}.
$$

\begin{lemma}
    \label{lem: GAP_V for ND}
    The above decompositions of $V$ and $V_h$ satisfy (GAP)$_V$.
\end{lemma}

\begin{proof}
    Recall from \cite[Eq. (4.8)]{Hiptmair2002} the Hodge mapping $\mathsf{H}: V\to V^r$, defined by $\curlt\, \mathsf{H}\vb = \curlt\, \vb$ for all $\vb\in V$. Combining with \eqref{eq: inner product in V} and \eqref{eq: B in Maxwell source}, we have
    $$
    \norm{\vb_h^r - \mathsf{H}\vb_h^r}_V = \omega\norm{\varepsilon^{1/2}\paren{\vb_h^r - \mathsf{H}\vb_h^r}}_{\LLs^2\paren{\Om}} \qqq \forall \vb_h^r\in V_h^r.
    $$
    Applying \cite[Lem. 4.5]{Hiptmair2002}, we obtain
    $$
    \norm{\vb_h^r - \mathsf{H}\vb_h^r}_V \le \omega\norm{\varepsilon}^{1/2}_{\Ls^\infty\paren{\Om}}\norm{\vb_h^r - \mathsf{H}\vb_h^r}_{\LLs^2\paren{\Om}} \le C h^s\norm{\curlt\, v_h^r}_{\LLs^2\paren{\Om}}\le C h^s\norm{v_h^r}_V,
    $$
    for some $s>\frac{1}{2}$ and all $v_h^r\in V_h^r$. Since $\mathsf{H}\vb_h^r\in V^r$, it follows that
    $$
    \inf_{v^r\in V^r}\norm{v_h^r-v^r}_V\le \norm{\vb_h^r - \mathsf{H}\vb_h^r}_V\le  C h^s\norm{v_h^r}_V\qqq \forall v_h^r\in V_h^r.
    $$
    Then, $\delta\paren{V_h^r, V^r}\to 0$ as $h\to 0$. On the other hand, $V_h^0\subset V^0$ by construction, and therefore $\delta\paren{V_h^0, V^0} =0$. This completes the proof. 
\end{proof}

\begin{remark}
    The decompositions verifying (GAP)$_V$ are not unique. For instance, we may use those in \cite[Sect. 4.1]{Buffa2005}. A minor topological point is that the argument there uses the identity $V_h\cap \operatorname{ker}\curlt = \mathbf{grad}\, \mathcal{P}_{i+1}\paren{\Om_h}$, with $\mathcal{P}_{i+1}\paren{\Om_h}\subset \Hs^1_0\paren{\Om}$ being the space of Lagrange elements of fixed degree $i+1$. This identity holds, in particular, when $\Om$ and $\Gm$ are connected; see \cite[Sect. 5.6]{AFW2006} and \cite[Ex. 9]{Licht2017}. For general topology, this argument can be supplemented by standard treatments of harmonic fields. With the decomposition adopted from \cite[Sect. 4.2]{Hiptmair2002}, however, \Cref{lem: GAP_V for ND} applies without requiring $\Om$ or $\Gm$ to be connected.
\end{remark}

Finally, \Cref{ass: OP14} holds due to \eqref{eq: S in maxwell source problem} and the coercivity of $B$, completing the verification of \Cref{ass: OP}. To apply \Cref{cor: euclidean gmres: b}, we further prove the following bound on $\kappa_2\paren{\mathbf{B}}$:

\begin{lemma}
    \label{lem: euclidean condition number for maxwell source}
    Let $\mathbf{B}$ be the Gram matrix of the canonical basis of $V_h$. If $\Om_h$ is quasi-uniform, then $\kappa_2\paren{\mathbf{B}} \le Ch^{-2}$ for all $h\in \mathcal{H}_\ast$.
\end{lemma}

\begin{proof}
    By \eqref{eq: B in Maxwell source} and the inverse inequality \cite[Sect. 3.6]{Hiptmair2002}, we have
    \begin{align*}
        c\norm{\vb_h}^2_{\LLs^2\paren{\Om}} &\le \inprod{B_h \vb_h}{\vb_h}_{V_h^\prime, V_h} \\
        &\le C\paren{\norm{\curlt\, \vb_h}^2_{\LLs^2\paren{\Om}} + \norm{\vb_h}^2_{\LLs^2\paren{\Om}}}\le Ch^{-2}\norm{\vb_h}^2_{\LLs^2\paren{\Om}},
    \end{align*}
    for all $h\in \mathcal{H}_\ast$. Let $\mathbf{v}\in \mathbb{C}^m$ be the coefficient vector of $\vb_h$, \cite[Eqs. (28.11) and (28.5)]{EG2021} hence give
    $$
    \lambda_{\min}\paren{\mathbf{M}}\norm{\mathbf{v}}^2_2\le \norm{\vb_h}^2_{\LLs^2\paren{\Om}}\le \lambda_{\max}\paren{\mathbf{M}}\norm{\mathbf{v}}^2_2,
    $$
    where $\mathbf{M}$ is the mass matrix. Since $\Om_h$ is quasi-uniform, \cite[Prop. 28.6 and Rem. 28.8]{EG2021} apply and yield
    $$
    ch\le \lambda_{\min}\paren{\mathbf{M}}\le \lambda_{\max}\paren{\mathbf{M}}\le Ch.
    $$
    Combining these estimates with \eqref{eq: B weighted inner product}, we obtain
    $$
    ch \norm{\mathbf{v}}^2_2\le \inprod{B_h \vb_h}{\vb_h}_{V_h^\prime, V_h} = \norm{\mathbf{v}}^2_{\mathbf{B}} \le Ch^{-1} \norm{\mathbf{v}}^2_2\qqq \forall h\in \mathcal{H}_\ast.
    $$
    Due to \eqref{eq: norm equivalence}, this means that for any $h\in \mathcal{H}_\ast$, $\lambda_{\min}\paren{\mathbf{B}}\ge ch$ and $\lambda_{\max}\paren{\mathbf{B}}\le Ch^{-1}$. The conclusion follows.
\end{proof}

By \eqref{eq: discrete OP} and \eqref{eq: S in maxwell source problem}, we have $P_h=B_h^{-1}$, and hence $G_h=H_h= I_{V_h}$. As in \Cref{ex: second kind operator equations}, the construction of $F_h$ yields $M_\ast=0$. The conclusion $\lim_{i\to\infty} \varrho_i = 0$ can also be derived by combining the classical bound in \cite[Prop. 4]{SC1986} with spectral correctness of the Galerkin approximation of the Maxwell eigenvalue problem \cite[Chap. 4]{Hiptmair2002}.

\begin{corollary}
    \label{cor: results for maxwell source}
    Assume that \Cref{ass: A1} holds and $\Om_h$ is quasi-uniform. Then, with $S$ and $D$ in \eqref{eq: S in maxwell source problem}, \Cref{coro: gmres for OP} applies with $M_\ast = 0$. In particular, \Cref{cor: euclidean gmres: b} holds with $\alpha = 1$.
\end{corollary}

\subsection{The electric field integral equation}
\label{subsec: The electric field integral equation}

Let $\kappa = \omega \sqrt{\mu_{\mathrm{c}}\varepsilon_{\mathrm{c}}}$ be the wavenumber in $\Om_{\mathrm{c}}$. Consider the problem
$$
\left\{
\begin{array}{@{}r@{\;}c@{\;}l@{\qqq}l@{\;}l@{}l@{}}
    \curlt\, \mu_{\mathrm{c}}^{-1}\curlt\, \eb - \omega^2 \varepsilon_{\mathrm{c}}\, \eb
    & = & \bm{0}
    & \text{in} & \Om_{\mathrm{c}}, & \\
    \gm_D^{\mathrm{c}}\, \eb & = & -\gm_D^{\mathrm{c}}\, \eb^{\text{inc}} & \text{on} & \Gm, &\\
    \multicolumn{5}{@{}l@{}}{%
    \displaystyle
    \lim_{r\to \infty}\int_{\partial \mathcal{B}_r}\abs{\curlt\, \eb \times\, \mathbf{n}_r - \operatorname{i}\kappa\paren{\mathbf{n}_r \times \eb}\times \mathbf{n}_r}^2\ds = 0,} &
\end{array}
\right.
$$
where $\mathcal{B}_r$ is the ball of radius $r>0$ centered at the origin and $\mathbf{n}_r$ is the outward unit normal to $\partial\mathcal{B}_r$. The EFIE then reads
$$
\inprod{\operatorname{S_\kappa} \bm{\lambda}}{\vb}_{\times, \Gm} = \mu_{\mathrm{c}}^{-1}\inprod{\gm_D^{\mathrm{c}}\, \eb^{\text{inc}}}{\vb}_{\times, \Gm} \qqq \forall \vb \in \HHs^{-1/2}_\times\paren{\operatorname{div}_\Gm, \Gm},
$$
given that $\left.\eb^{\text{inc}}\right._{\mid\, \mathcal{D}} \in \HHs\paren{\curlt, \mathcal{D}}$, where $\mathcal{D}\subset \Om_{\mathrm{c}}$ is a bounded Lipschitz domain containing an exterior neighborhood of $\Gm$. Under \Cref{ass: A2}, the operator $\operatorname{S_\kappa}$ is an isomorphism \cite[Cor. 5.5]{BHVS2003}, so this problem is well-posed. Following the representation in \cite[Thm. 6]{BH2003}, define $\bm{E} := -\mu_{\mathrm{c}}\bm{\Psi}_{SL}^\kappa\paren{\bm{\lambda}}\in \HHs_{\text{loc}}\paren{\curlt^2, \Om\cup\Om_{\mathrm{c}}}$, then $\eb =\bm{E}_{\, \mid\, \Om_{\mathrm{c}}}$. 

We set $V= \HHs^{-1/2}_\times\paren{\operatorname{div}_\Gm, \Gm}$ and
\begin{align*}
    \inprod{A \ub}{\vb}_{V^\prime, V} &= \inprod{\operatorname{S}_\kappa \ub}{\vb}_{\times, \Gm} \\
    &= \dfrac{1}{\kappa^2}\inprod{\operatorname{V}_{\kappa} \operatorname{div}_\Gm \ub}{\operatorname{div}_\Gm \vb}_{\Hs^{1/2}\paren{\Gm}, \Hs^{-1/2}\paren{\Gm}} + \inprod{\operatorname{A}_\kappa \ub}{\vb}_{\times, \Gm}.
\end{align*}
As in \cite[Thm. 3.4]{BHVS2003}, choose $V^0 = \HHs^{-1/2}_\times\paren{\operatorname{div}_\Gm 0, \Gm}$ and
$$
V^r = \left\{\vb^r\in V\cap \LLs^2_{\tv}\paren{\Gm}\mid \paren{\vb^r, \vb^0}_{\LLs^2\paren{\Gm}} = 0 \text{ for all } \vb^0 \in V^0\cap \LLs^2_{\tv}\paren{\Gm}\right\}.
$$
Note that $V^r \hookrightarrow\hookrightarrow \LLs^2_{\tv}\paren{\Gm}$. The proof of \cite[Lem. 10]{BH2003} then gives
\begin{equation}
    \label{eq: B in EFIE}
    \inprod{B\ub}{\vb}_{V^\prime, V}= \dfrac{1}{\kappa^2}\inprod{\operatorname{V}_0 \operatorname{div}_\Gm \ub^r}{\operatorname{div}_\Gm \vb^r}_{\Hs^{1/2}\paren{\Gm}, \Hs^{-1/2}\paren{\Gm}} - \inprod{\operatorname{A}_0\ub^0}{\vb^0}_{\times, \Gm},
\end{equation}
which is, by \cite[Lem. 8]{BH2003}, coercive with respect to the standard $\HHs^{-1/2}_\times\paren{\operatorname{div}_\Gm, \Gm}$-norm and satisfies \Cref{ass: OP2}. In view of \cite[Thm. 5.4]{BHVS2003} or \cite[Lem. 10]{BH2003}, $A$ is weakly $T$-coercive. We also have
\begin{align*}
    \inprod{BT\ub}{\vb}_{V^\prime, V} &= \dfrac{1}{\kappa^2}\inprod{\operatorname{V}_0 \operatorname{div}_\Gm \ub^r}{\operatorname{div}_\Gm \vb^r}_{\Hs^{1/2}\paren{\Gm}, \Hs^{-1/2}\paren{\Gm}} + \inprod{\operatorname{A}_0 \ub^0}{\vb^0}_{\times, \Gm} \\
    &= \inprod{B\ub}{T\vb}_{V^\prime, V}.
\end{align*}
Together with $T^2=I_V$, this verifies \Cref{ass: OP5}. Choose $W=V$ and consider 
\begin{equation}
    \label{eq: S in EFIE}
    \inprod{S\wb}{\bm{\eta}}_{W^\prime, W} =\inprod{\operatorname{S}_{\sigma}\wb}{\bm{\eta}}_{\times, \Gm} \qqq \sigma\in \left\{\kappa^\prime, \operatorname{i}\kappa^\prime\right\},
\end{equation}
where $\kappa^\prime>0$ may differ from $\kappa$, and 
\begin{equation}
    \label{eq: D in EFIE}
    \inprod{D\vb}{\wb}_{W^\prime, W} = \inprod{\vb}{\wb}_{\times, \Gm}.
\end{equation}
The choice $\sigma=\kappa^\prime$ mildly extends the standard preconditioner for the system arising from the EFIE \cite{CN2000, CN2002}, known in computational electromagnetics as a Calder{\' o}n preconditioner \cite{ACB+2008}. The choice $\sigma = \operatorname{i}\kappa^\prime$ likewise extends the resonance-free variant in \cite{CHE+2002}. 

We verify \Cref{ass: OP4}. For $\sigma=\kappa^\prime$, let $\operatorname{S}_0$ denote the operator obtained from $\operatorname{S}_{\kappa^\prime}$ by replacing $G_{\kappa^\prime}$ with $G_0$ while keeping $\frac{1}{\paren{\kappa^\prime}^2}$ unchanged. Since $\inprod{\operatorname{S}_0 \wb}{\bm{\eta}}_{\times, \Gm} = \overline{\inprod{\operatorname{S}_0\bm{\eta}}{\wb}_{\times, \Gm}}$, we have
\begin{align*}
    \inprod{\paren{S-S^{\, t}}\wb}{\bm{\eta}}_{W^\prime, W} &= \inprod{\operatorname{S}_{\kappa^\prime} \wb}{\bm{\eta}}_{\times, \Gm} - \overline{\inprod{\operatorname{S}_{\kappa^\prime}\bm{\eta}}{\wb}_{\times, \Gm}}\\
    &= \inprod{\paren{\operatorname{S}_{\kappa^\prime} - \operatorname{S}_0} \wb}{\bm{\eta}}_{\times, \Gm} - \overline{\inprod{\paren{\operatorname{S}_{\kappa^\prime} - \operatorname{S}_0}\bm{\eta}}{\wb}_{\times, \Gm}}.
\end{align*}
Applying \cite[Cor. 4]{BH2003}, we obtain the result. For $\sigma=\operatorname{i}\kappa^\prime$, the argument underlying \cite[Thm. 2.5]{SW2009}, adapted to our convention, yields $\inprod{\operatorname{S}_{\operatorname{i}\kappa^\prime} \wb}{\bm{\eta}}_{\times, \Gm} = \overline{\inprod{\operatorname{S}_{\operatorname{i}\kappa^\prime}\bm{\eta}}{\wb}_{\times, \Gm}}$, and hence $S=S^{\, t}$. Next, choose $\widetilde{T}=T$ and compute
\begin{align*}
    &\inprod{\paren{S\widetilde{T} - \widetilde{T}^{\, t}S}\wb}{\bm{\eta}}_{W^\prime, W}\\
    &\q = \inprod{\operatorname{S}_{\sigma}\paren{\wb^r - \wb^0}}{\bm{\eta}^r + \bm{\eta}^0}_{\times, \Gm} - \inprod{\operatorname{S}_{\sigma}\paren{\wb^r + \wb^0}}{\bm{\eta}^r - \bm{\eta}^0}_{\times, \Gm}\\
    &\q = \dfrac{2}{\sigma^2}\inprod{\operatorname{V}_{\sigma} \operatorname{div}_\Gm \wb^r}{\operatorname{div}_\Gm \bm{\eta}^0}_{\Hs^{1/2}\paren{\Gm}, \Hs^{-1/2}\paren{\Gm}} + 2\inprod{\operatorname{A}_\sigma \wb^r}{\bm{\eta}^0}_{\times, \Gm}\\
    &\qq -\dfrac{2}{\sigma^2}\inprod{\operatorname{V}_{\sigma} \operatorname{div}_\Gm \wb^0}{\operatorname{div}_\Gm \bm{\eta}^r}_{\Hs^{1/2}\paren{\Gm}, \Hs^{-1/2}\paren{\Gm}} - 2\inprod{\operatorname{A}_\sigma \wb^0}{\bm{\eta}^r}_{\times, \Gm}\\
    &\q = 2\left[\inprod{\operatorname{A}_\sigma \wb^r}{\bm{\eta}^0}_{\times, \Gm} - \inprod{\operatorname{A}_\sigma \wb^0}{\bm{\eta}^r}_{\times, \Gm}\right].
\end{align*}
By the continuity of $\operatorname{A}_\sigma$ and that $V^r \hookrightarrow\hookrightarrow \LLs^2_{\tv}\paren{\Gm}$, both terms in the final line induce compact operators; see also \cite[Lem. 9]{BH2003} for the case $\sigma = \kappa^\prime$. \Cref{ass: OP6} is hence verified. We continue with
\begin{align*}
    \inprod{\paren{DT +\widetilde{T}^{\, t}D}\vb}{\wb}_{W^\prime, W} & = \inprod{\vb^r - \vb^0}{\wb^r + \wb^0}_{\times, \Gm} + \inprod{\vb^r + \vb^0}{\wb^r - \wb^0}_{\times, \Gm} \\
    &= 2\left[\inprod{\vb^r}{\wb^r}_{\times, \Gm} - \inprod{\vb^0}{\wb^0}_{\times, \Gm}\right]. 
\end{align*}
The proof of \cite[Prop. 3.13]{BHVS2003} establishes $\inprod{\vb^r}{\wb^r}_{\times, \Gm} = 0$ and shows that $\inprod{\vb^0}{\wb^0}_{\times, \Gm}$ induces a compact operator. \Cref{ass: OP7} is thus satisfied.

On $\Gm_h$, let $V_h$ be the space of lowest-order Raviart--Thomas elements \cite[Sect. 19.2.3]{EG2021a}, and take $W_h$ to be the Buffa--Christiansen space obtained by rotating the $\HHs^{-1/2}_\perp\paren{\operatorname{curl}_\Gm, \Gm}$-conforming space in \cite[Sect. 2]{BC2007}. \Cref{ass: OP9} is immediate. For $V_h$, we adopt the decomposition in \cite[Eq. (4.3)]{BHVS2003}. Together with the above splitting of $V$, this yields (GAP)$_V$ \cite[Thm. 4.2]{BHVS2003}. Likewise, (GAP)$_W$ follows by adapting the same argument to the $\HHs^{-1/2}_\perp\paren{\operatorname{curl}_\Gm, \Gm}$-conforming case. Precisely, we have the following result:

\begin{lemma}
    \label{lem: GAP_W for BC}
    There exist decompositions $W=W^r\oplus W^0$ and $W_h= W_h^r \oplus W_h^0$ such that (GAP)$_W$ holds.
\end{lemma}

\begin{proof}
    We take the spaces $\operatorname{Y}_h^1$ and $\operatorname{Y}_h^2$ and their canonical interpolation operators $\operatorname{I}_h^1$ and $\operatorname{I}_h^2$ from \cite{BC2007}, together with the spaces $\Hs^{-1/2}_\star\paren{\Gm}$, $\mathcal{H}\paren{\Gm}$, and $\mathbb{H}$ and the Hodge decomposition from \cite{Buffa2001}, without repeating their definitions. 
    
    If $\Gm$ is disconnected, then each of its connected components is the entire boundary of a bounded connected polyhedron, which is either a component of $\Om$ or $\Om_{\mathrm{c}}$, or an appropriate union of such components \cite[Sect. 2]{Buffa2001}. It thus suffices to consider the case where $\Om$ and $\Gm$ are connected. Denote $\operatorname{Y}^1:= \HHs^{-1/2}_\perp\paren{\operatorname{curl}_\Gm, \Gm}$. By \cite[Eq. (3.14)]{Buffa2001}, it admits the splitting $\operatorname{Y}^1 = \operatorname{Y}^{1, r} \oplus\operatorname{Y}^{1, 0}$, where
    $$
    \operatorname{Y}^{1, 0} := \mathbf{grad}_\Gm\Hs^{1/2}\paren{\Gm}\oplus\mathbb{H}, \qqq \operatorname{Y}^{1, r} := \curlt_\Gm\mathcal{H}\paren{\Gm}.
    $$
    In particular, $\operatorname{Y}^{1, 0} = \HHs^{-1/2}_\perp\paren{\operatorname{curl}_\Gm 0, \Gm}$ and
    $$
    \operatorname{Y}^{1, r} = \left\{\yb^r\in \operatorname{Y}^1\cap \LLs^2_{\tv}\paren{\Gm}\mid \paren{\yb^r, \yb^0}_{\LLs^2\paren{\Gm}} = 0 \text{ for all } \yb^0 \in \operatorname{Y}^{1, 0}\cap \LLs^2_{\tv}\paren{\Gm}\right\}.
    $$
    Analogously, $\operatorname{Y}_h^1$ is decomposed as $\operatorname{Y}_h^1 = \operatorname{Y}_h^{1, r}\oplus \operatorname{Y}_h^{1, 0}$, where
    \begin{align*}
        \operatorname{Y}_h^{1, 0} &:= \left\{\yb_h^0 \in \operatorname{Y}_h^1\mid \operatorname{curl}_\Gm \yb_h^0 = 0\right\},\\
        \operatorname{Y}_h^{1, r} &:= \left\{\yb_h^r\in \operatorname{Y}_h^1\mid \paren{\yb_h^r, \yb_h^0}_{\LLs^2\paren{\Gm}} = 0 \text{ for all } \yb_h^0\in \operatorname{Y}_h^{1, 0}\right\}.
    \end{align*}
    Clearly, $\operatorname{Y}_h^{1, 0}\subset \operatorname{Y}^{1, 0}$. We take $\yb_h^r\in \operatorname{Y}_h^{1, r}$, then $\operatorname{curl}_\Gm \yb_h^r\in \Hs^{-1/2}_\star\paren{\Gm}$. By \cite[Thm. 8]{BCS2002}, there exists a unique $p\in \Hs^1\paren{\Gm}/\C$ that satisfies
    \begin{equation}
        \label{eq: GAP_W for BC 1}
        \operatorname{curl}_\Gm\curlt_\Gm p = \operatorname{curl}_\Gm \yb_h^r,
    \end{equation}
    and $\norm{p}_{\Hs^{1+s}\paren{\Gm}/\C}\le C\norm{\operatorname{curl}_\Gm \yb_h^r}_{\Hs^{-1/2}\paren{\Gm}}$ for all $s\in \paren{0, s^\ast}$, where $s^\ast<\frac{1}{2}$ depends only on the geometry of $\Gm$. Together with the continuity of $\curlt_\Gm$, this gives
    \begin{equation}
        \label{eq: GAP_W for BC 2}
        \norm{\curlt_\Gm p}_{\HHs^s\paren{\Gm}}\le C\norm{\operatorname{curl}_\Gm \yb_h^r}_{\Hs^{-1/2}\paren{\Gm}} \qqq \forall s\in \paren{0, s^\ast}.
    \end{equation}
    Moreover, \eqref{eq: GAP_W for BC 1} yields $\Delta_\Gm p \in \Hs^{-1/2}_\star\paren{\Gm}$, so $p\in \mathcal{H}\paren{\Gm}$ and hence $\curlt_\Gm p\in \operatorname{Y}^{1, r}$. We also have $\operatorname{curl}_\Gm \operatorname{I}_h^1 = \operatorname{I}_h^2 \operatorname{curl}_\Gm$ \cite[Prop. 2.4]{BC2007} and $\operatorname{curl}_\Gm \yb_h^r \in \operatorname{Y}_h^2$ \cite[Prop. 2.3]{BC2007}. Using \eqref{eq: GAP_W for BC 1} again, we obtain
    $$
    \operatorname{curl}_\Gm \operatorname{I}_h^1 \paren{\curlt_\Gm p} = \operatorname{I}_h^2 \paren{\operatorname{curl}_\Gm\curlt_\Gm p} =  \operatorname{I}_h^2 \paren{\operatorname{curl}_\Gm \yb_h^r} = \operatorname{curl}_\Gm \yb_h^r,
    $$
    and thus $\operatorname{I}_h^1 \paren{\curlt_\Gm p} - \yb_h^r \in \operatorname{Y}_h^{1, 0}$. This yields
    $$
    \paren{\yb_h^r - \curlt_\Gm p,\, \operatorname{I}_h^1 \paren{\curlt_\Gm p} - \yb_h^r}_{\LLs^2\paren{\Gm}} = 0,
    $$
    which implies
    $$
    \norm{\yb_h^r - \curlt_\Gm p}_{\LLs^2\paren{\Gm}}\le \norm{\operatorname{I}_h^1 \paren{\curlt_\Gm p} - \curlt_\Gm p}_{\LLs^2\paren{\Gm}}.
    $$
    On the other hand, it follows from \eqref{eq: GAP_W for BC 1} and $\LLs^2_{\tv}\paren{\Gm}\hookrightarrow  \HHs^{-1/2}_\perp\paren{\Gm}$ that
    $$
    \norm{\yb_h^r - \curlt_\Gm p}_{\operatorname{Y}^1} = \norm{\yb_h^r - \curlt_\Gm p}_{\HHs^{-1/2}_\perp\paren{\Gm}}\le C \norm{\yb_h^r - \curlt_\Gm p}_{\LLs^2\paren{\Gm}}.
    $$
    Combining the last two inequalities, then using \cite[Cor. 3.3]{BC2007} and \eqref{eq: GAP_W for BC 2}, we obtain
    \begin{align*}
        \norm{\yb_h^r - \curlt_\Gm p}_{\operatorname{Y}^1} \le C\norm{\operatorname{I}_h^1 \paren{\curlt_\Gm p} - \curlt_\Gm p}_{\LLs^2\paren{\Gm}} &\le C h^s\norm{\curlt_\Gm p}_{\HHs^s\paren{\Gm}}\\
        &\le Ch^s \norm{\operatorname{curl}_\Gm \yb_h^r}_{\Hs^{-1/2}\paren{\Gm}} \\
        &\le Ch^s\norm{\yb_h^r}_{\operatorname{Y}^1},
    \end{align*}
    for all $\yb_h^r\in \operatorname{Y}_h^{1, r}$. Consequently,
    $$
    \inf_{\yb^r\in \operatorname{Y}^{1, r}} \norm{\yb_h^r - \yb^r}_{\operatorname{Y}^1} \le \norm{\yb_h^r - \curlt_\Gm p}_{\operatorname{Y}^1} \le Ch^s\norm{\yb_h^r}_{\operatorname{Y}^1} \qqq \forall \yb_h^r\in \operatorname{Y}_h^{1, r}.
    $$
    Hence, $\delta\paren{\operatorname{Y}_h^{1, r}, \operatorname{Y}^{1, r}}\to 0$ as $h\to 0$. Since $\delta\paren{\operatorname{Y}_h^{1, 0}, \operatorname{Y}^{1, 0}}=0$, we conclude that $\delta_\oplus\paren{\operatorname{Y}_h^1, \operatorname{Y}^1}\to 0$ as $h\to 0$.

    Finally, define the surface twist operator $\mathsf{R}\in \LL\paren{\operatorname{Y}^1, V}$ by $\mathsf{R}\paren{\yb} := \mathbf{n}\times \yb$. Then, $\mathsf{R}$ is an isomorphism and $\mathsf{R}^{-1}\vb =- \mathbf{n}\times \vb$ for all $\vb\in V$. Moreover,
    $$
    \curlt_\Gm v = - \mathsf{R}\paren{\mathbf{grad}_\Gm v} \qqq \forall v\in \Hs^{1/2}\paren{\Gm},
    $$
    see \cite[Props. 3.4 and 3.6]{BCS2002B}. Together with \cite[Thm. 3]{Buffa2001}, this ensures rotating $\operatorname{Y}^{1, r}$ and $\operatorname{Y}^{1, 0}$ gives exactly the decomposition in \cite[Thm. 3.4]{BHVS2003}. Choose $W_h =\mathsf{R}\paren{\operatorname{Y}_h^1}$. The conclusion follows by taking $W_h^r =\mathsf{R}\paren{\operatorname{Y}_h^{1, r}}$ and $W_h^0 =\mathsf{R}\paren{\operatorname{Y}_h^{1, 0}}$.
\end{proof}

\begin{remark}
    The proof of \Cref{lem: GAP_W for BC} draws on the argument of \cite[Prop. 3.5]{BC2007}, which was developed assuming trivial topology. By accounting for harmonic fields in the splittings of $\operatorname{Y}^1$ and $\operatorname{Y}_h^1$, we extend this argument to general topology. Thus, \Cref{lem: GAP_W for BC} provides the Buffa--Christiansen counterpart of \cite[Thm. 4.2]{BHVS2003}.
\end{remark}

It remains to verify \Cref{ass: OP14}: For $\sigma=\kappa^\prime$, \cite[Thm. 5.6]{BHVS2003} applies if $\operatorname{S}_{\kappa^\prime}$ is injective. When $\kappa^\prime=\kappa$, this injectivity coincides with \Cref{ass: A2}. For $\sigma=\operatorname{i}\kappa^\prime$, translating \cite[Thm. 2.5]{SW2009} into our convention gives
$$
\inprod{-\operatorname{S}_{\operatorname{i}\kappa^\prime}\wb}{\wb}_{\times, \Gm}\ge c\norm{\wb}^2_{\HHs^{-1/2}_\times\paren{\operatorname{div}_\Gm, \Gm}} \qqq \forall \wb\in W.
$$
Thus, in both cases, the sesquilinear form induced by $S_h$ is uniformly inf-sup stable. Finally, if $\Gm_h$ is quasi-uniform, then the sesquilinear form induced by $D_h$ is uniformly inf-sup stable \cite[Prop. 3.14]{BC2007}. Precisely, the proof first establishes the result for all $h\in \mathcal{H}_\ast$ and explicitly notes that the argument extends to non-trivial topologies, while the trivial topology is only assumed to extend the result to all $h\in \mathcal{H}$. Hence, \Cref{ass: OP} is verified. 

The following lemma further shows a bound on $\kappa_2\paren{\mathbf{B}}$, allowing us to specialize \Cref{cor: euclidean gmres: b} to the EFIE.

\begin{lemma}
    \label{lem: euclidean condition number for the EFIE}
    Let $\mathbf{B}$ be the Gram matrix of the canonical basis of $V_h$. If $\Gm_h$ is quasi-uniform, then $\kappa_2\paren{\mathbf{B}} \le Ch^{-2}$ for all $h\in \mathcal{H}_\ast$.
\end{lemma}

\begin{proof}
    The proof is similar to that of \Cref{lem: euclidean condition number for maxwell source}. Consider $\vb_h = \vb^r+\vb^0\in V_h$, where $\vb^r\in V^r$ and $\vb^0\in V^0$. Clearly, $\operatorname{div}_\Gm \vb_h = \operatorname{div}_\Gm \vb^r$. We thus have
    \begin{equation}
        \label{eq: euclidean condition number for the EFIE 1}
        \begin{aligned}
            \norm{\vb_h}^2_V &= \inprod{B_h \vb_h}{\vb_h}_{V_h^\prime, V_h} \\
            &= \dfrac{1}{\kappa^2}\inprod{\operatorname{V}_0 \operatorname{div}_\Gm \vb_h}{\operatorname{div}_\Gm \vb_h}_{\Hs^{1/2}\paren{\Gm}, \Hs^{-1/2}\paren{\Gm}} - \inprod{\operatorname{A}_0\vb^0}{\vb^0}_{\times, \Gm}.
        \end{aligned}
    \end{equation}
    On one hand, by the inverse inequality \cite[Rem. 4.4.4(b)]{SS2011} and that $\HHs^{-1/2}_\times\paren{\Gm}\hookrightarrow \HHs^{-1/2}\paren{\Gm}$, we get
    $$
    ch^{1/2}\norm{\vb_h}_{\LLs^2\paren{\Gm}}\le \norm{\vb_h}_{\HHs^{-1/2}\paren{\Gm}} \le C\norm{\vb_h}_{\HHs^{-1/2}_\times\paren{\Gm}},
    $$
    and hence
    \begin{equation}
        \label{eq: euclidean condition number for the EFIE 2}
        ch\norm{\vb_h}^2_{\LLs^2\paren{\Gm}}\le \norm{\vb_h}^2_{\HHs^{-1/2}_\times\paren{\Gm}}\le C\norm{\vb_h}^2_V.
    \end{equation}
    On the other hand, the interpolation argument \cite[Sect. 2.1.7 and Prop. 2.4.3]{SS2011}, the inverse inequality \cite[Rem. 4.4.4(b)]{SS2011}, and the continuity of $\operatorname{div}_\Gm$ \cite[Eq. (22)]{BCS2002B} give
    \begin{align*}
        \norm{\operatorname{div}_\Gm \vb_h}^2_{\Hs^{-1/2}\paren{\Gm}} \le C\norm{\operatorname{div}_\Gm \vb_h}_{\Hs^{-1}\paren{\Gm}}\norm{\operatorname{div}_\Gm \vb_h}_{\Ls^{2}\paren{\Gm}}&\le Ch^{-1}\norm{\operatorname{div}_\Gm \vb_h}^2_{\Hs^{-1}\paren{\Gm}}\\
        &\le Ch^{-1}\norm{\vb_h}^2_{\LLs^2\paren{\Gm}}.
    \end{align*}
    Together with $\norm{\vb^0}_{\HHs^{-1/2}_\times\paren{\Gm}}\le C\norm{\vb^0}_{\LLs^2\paren{\Gm}}\le C\norm{\vb_h}_{\LLs^2\paren{\Gm}}$, this implies
    $$
    \inprod{B_h \vb_h}{\vb_h}_{V_h^\prime, V_h} \le Ch^{-1} \norm{\vb_h}^2_{\LLs^2\paren{\Gm}} \qqq \forall h\in \mathcal{H}_\ast.
    $$
    Substituting \eqref{eq: euclidean condition number for the EFIE 2} and this into \eqref{eq: euclidean condition number for the EFIE 1}, we obtain
    \begin{equation}
        \label{eq: euclidean condition number for the EFIE 3}
        ch\norm{\vb_h}^2_{\LLs^2\paren{\Gm}}\le \inprod{B_h \vb_h}{\vb_h}_{V_h^\prime, V_h} \le Ch^{-1}\norm{\vb_h}^2_{\LLs^2\paren{\Gm}}\qqq \forall h\in \mathcal{H}_\ast.
    \end{equation}
    Now, let $\mathbf{v}\in \mathbb{C}^m$ denote the coefficient vector of $\vb_h$ and $\mathbf{M}$ be the mass matrix. Recall from \cite[Eqs. (28.11) and (28.5)]{EG2021} that
    $$
    \lambda_{\min}\paren{\mathbf{M}}\norm{\mathbf{v}}^2_2\le \norm{\vb_h}^2_{\LLs^2\paren{\Gm}}\le \lambda_{\max}\paren{\mathbf{M}}\norm{\mathbf{v}}^2_2.
    $$
    The quasi-uniformity of $\Gm_h$ and the computations gathered from \cite[Sect. 11.1 and Eq. (14.10)]{EG2021a} allow us to apply \cite[Prop. 28.6]{EG2021}, resulting in $c\le \lambda_{\min}\paren{\mathbf{M}}\le \lambda_{\max}\paren{\mathbf{M}}\le C$. Consequently,
    $$
    c\norm{\mathbf{v}}^2_2\le \norm{\vb_h}^2_{\LLs^2\paren{\Gm}}\le C\norm{\mathbf{v}}^2_2.
    $$
    This, \eqref{eq: euclidean condition number for the EFIE 3}, and \eqref{eq: B weighted inner product} hence give
    $$
    ch\norm{\mathbf{v}}^2_2\le \inprod{B_h \vb_h}{\vb_h}_{V_h^\prime, V_h} = \norm{\mathbf{v}}^2_{\mathbf{B}} \le Ch^{-1} \norm{\mathbf{v}}^2_2 \qqq \forall h\in \mathcal{H}_\ast.
    $$
    Combining with \eqref{eq: norm equivalence}, we obtain the result.
\end{proof}

\begin{corollary}
    \label{cor: results for efie}
    Assume that \Cref{ass: A2} holds and $\Gm_h$ is quasi-uniform. If $\sigma = \kappa^\prime$ with $\kappa^\prime\ne\kappa$, suppose moreover that $\operatorname{S}_{\kappa^\prime}$ is injective. Then, with $S$ in \eqref{eq: S in EFIE} and $D$ in \eqref{eq: D in EFIE}, \Cref{coro: gmres for OP} applies. In particular, \Cref{cor: euclidean gmres: b} holds with $\alpha = 1$.
\end{corollary}

\section{Numerical experiments}
\label{sec: Numerical experiments}

This section presents numerical examples illustrating the convergence of weighted and Euclidean GMRES applied to preconditioned systems arising from the Maxwell source problem and the EFIE. In all examples, $\Om_{\mathrm{c}}$ is occupied by air, with $\mu_{\mathrm{c}} = 4\pi\times 10^{-7}\ \mathrm{H}/\mathrm{m}$ and $\varepsilon_{\mathrm{c}} = 8.85\times 10^{-12}\ \mathrm{F}/\mathrm{m}$. For the Maxwell source problem, the material coefficients in $\Om$ are
$$
\mu\paren{\xb} = \mu_{\mathrm{c}},\qqq \varepsilon\paren{\xb} = \varepsilon_{\mathrm{c}}\paren{2 + \dfrac{x_1^2}{2\mathrm{L}^2}}\qqq \forall \xb = \paren{x_1, x_2, x_3}^\top \in \Om,
$$
where $\mathrm{L}>0$ is the characteristic length of $\Om$. These coefficients satisfy the first part of \Cref{ass: A1}. Take the source term to be
$$
\bm{f}\paren{\xb} = \operatorname{i}\omega\paren{1+\dfrac{x_2}{\mathrm{L}}, 1+\dfrac{2x_1}{\mathrm{L}}, 1+\dfrac{x_3}{\mathrm{L}}}^\top \qqq \forall \xb = \paren{x_1, x_2, x_3}^\top \in \Om.
$$
For the EFIE, set $\kappa^\prime = \kappa$ in \eqref{eq: S in EFIE} and consider both $\sigma = \kappa$ and $\sigma = \operatorname{i}\kappa$.

We use the canonical basis $\left\{\phi_1, \phi_2, \ldots, \phi_m\right\}$ of $V_h$ in both problems, with the N{\'e}d{\'e}lec space in \Cref{subsec: The Maxwell source problem} taken at lowest order. For computational convenience, we choose an inner product on $\mathbb{C}^m$ with Gram matrix $\mathbf{B}^\prime := \mathbf{B}$ for the Maxwell source problem, or
$$
\left[\mathbf{B}^\prime\right]_{ij} := -\inprod{\operatorname{S}_{\operatorname{i}\kappa} \phi_j}{\phi_i}_{\times, \Gm}
$$
for the EFIE. In the latter case, $\mathbf{B}^\prime$ can be assembled without using the decomposition as in \eqref{eq: B in EFIE}, and $\norm{\cdot}_{\mathbf{B}^\prime}$ is uniformly equivalent to $\norm{\cdot}_{\mathbf{B}}$ on $\mathbb{C}^m$. Mesh-independent results in \Cref{theo: gmres convergence discrete level} and its corollaries hence carry over to this inner product. Following \cite[Sect. 3]{EMN2017}, weighted GMRES applied to the system \eqref{eq: matrix problem statement} is realized as Euclidean GMRES applied to the system whose matrix is obtained by a similarity transformation. For this, we use the Cholesky factorization of $\mathbf{B}^\prime$. 

\begin{figure}[!htp]
    \centering
    \includegraphics[
        trim={0.62cm 3.90cm 3.25cm 2.92cm},
        clip,
        height=0.22\linewidth
    ]{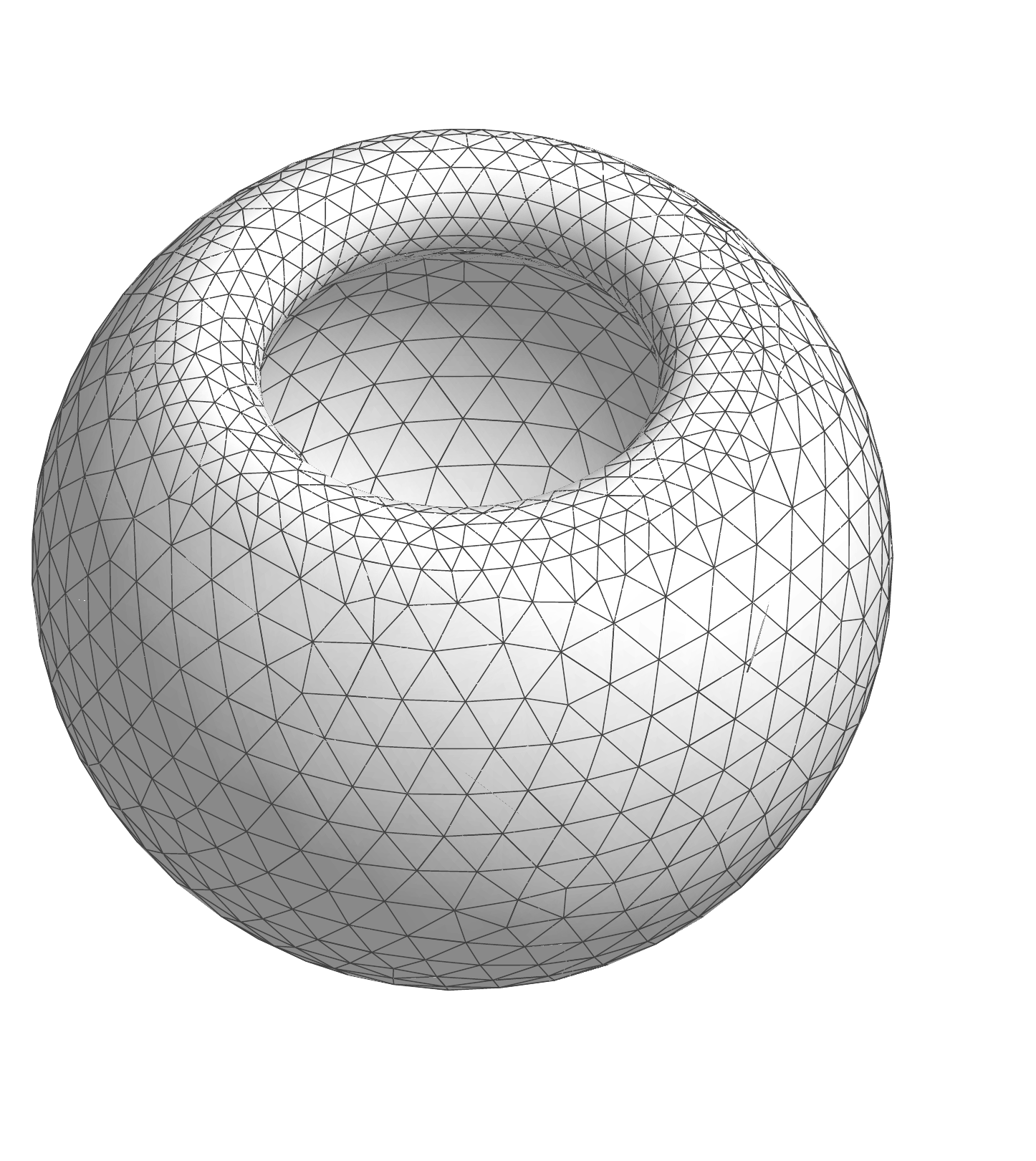}%
    \hspace{1.2cm}%
    \includegraphics[
        trim={0.44cm 5.37cm 10.78cm 1.78cm},
        clip,
        height=0.190\linewidth
    ]{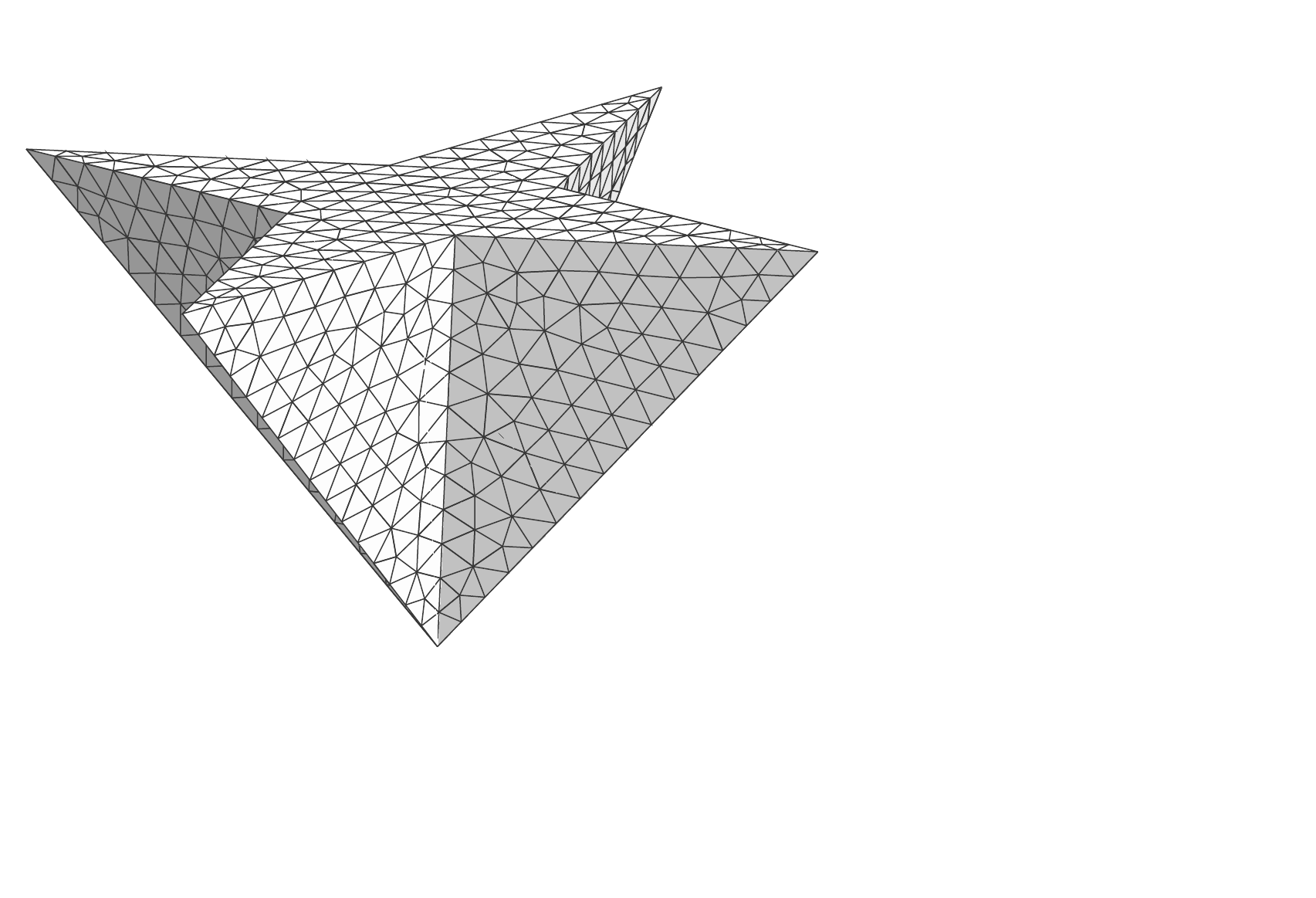}
    \hspace{0.2cm}
    \includegraphics[
        trim={0.48cm 2.15cm 1.71cm 2.09cm},
        clip,
        height=0.190\linewidth
    ]{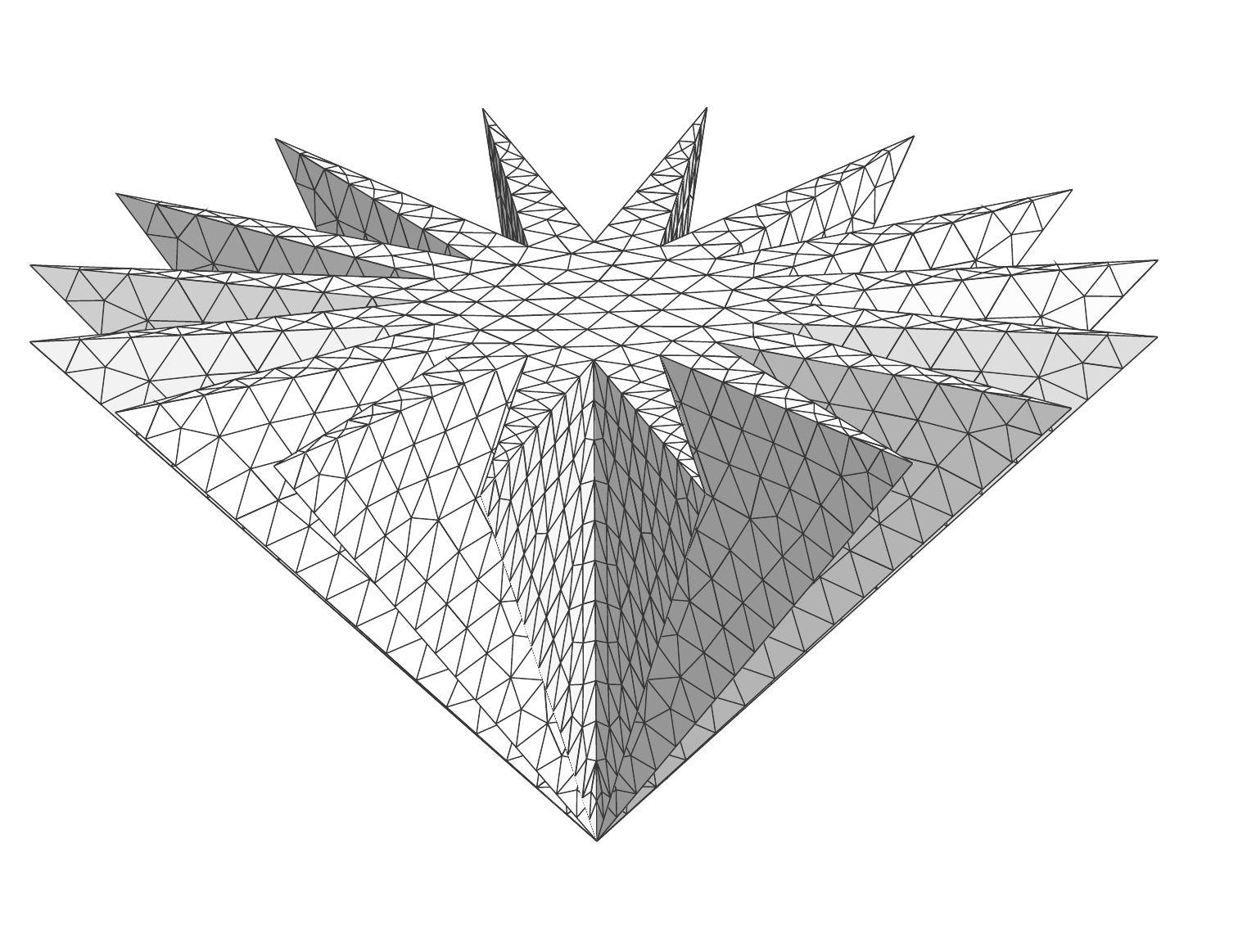}
    \caption{Surface triangulations of the cavity (left) and the two pyramids with $4$-pointed (middle) and $16$-pointed (right) star-shaped bases. For visualization, both pyramids are shown upside down.}
    \label{fig: meshes}
\end{figure}

All computations are performed using BEAST.jl \cite{Kristof2026}, with the initial guess $\mathbf{u}_0 = \bm{0}$ and a relative residual tolerance $\varepsilon_{\mathrm{tol}} = 10^{-8}$ chosen for both weighted and Euclidean GMRES.

\subsection{Cavity}
\label{subsec: Cavity}

We revisit the cavity studied by Christiansen and N{\' e}d{\' e}lec \cite[Sect. 5.2]{CN2002}, retaining its geometry, incident wave, and wavelengths. The cavity is bounded by portions of two concentric spheres of radii $5/6\ \mathrm{m}$ and $7/6\ \mathrm{m}$, truncated at a polar angle of $\pi/4$ and joined along their circular edges by a toroidal patch of minor radius $1/6\ \mathrm{m}$; see \Cref{fig: meshes} (left). For the EFIE, the incident wave is
$$
\bm{e}^{\mathrm{inc}}\paren{\xb} = \bm{e}_2\operatorname{exp}\paren{\operatorname{i}\kappa\, \dfrac{x_1 - x_3}{\sqrt{2}}}\qqq \forall \xb = \paren{x_1, x_2, x_3}^\top \in \mathbb{R}^3,
$$
where $\bm{e}_2$ denotes the unit vector in the $x_2$-direction. The wavelengths $8\ \mathrm{m}$ and $2\ \mathrm{m}$ correspond to $\om \approx 2.36\times 10^8\ \mathrm{rad}/\mathrm{s}$ and $\om \approx 9.42\times 10^8\ \mathrm{rad}/\mathrm{s}$, respectively.

\begin{figure}[htbp]
    \centering
    \includegraphics[width=\linewidth]{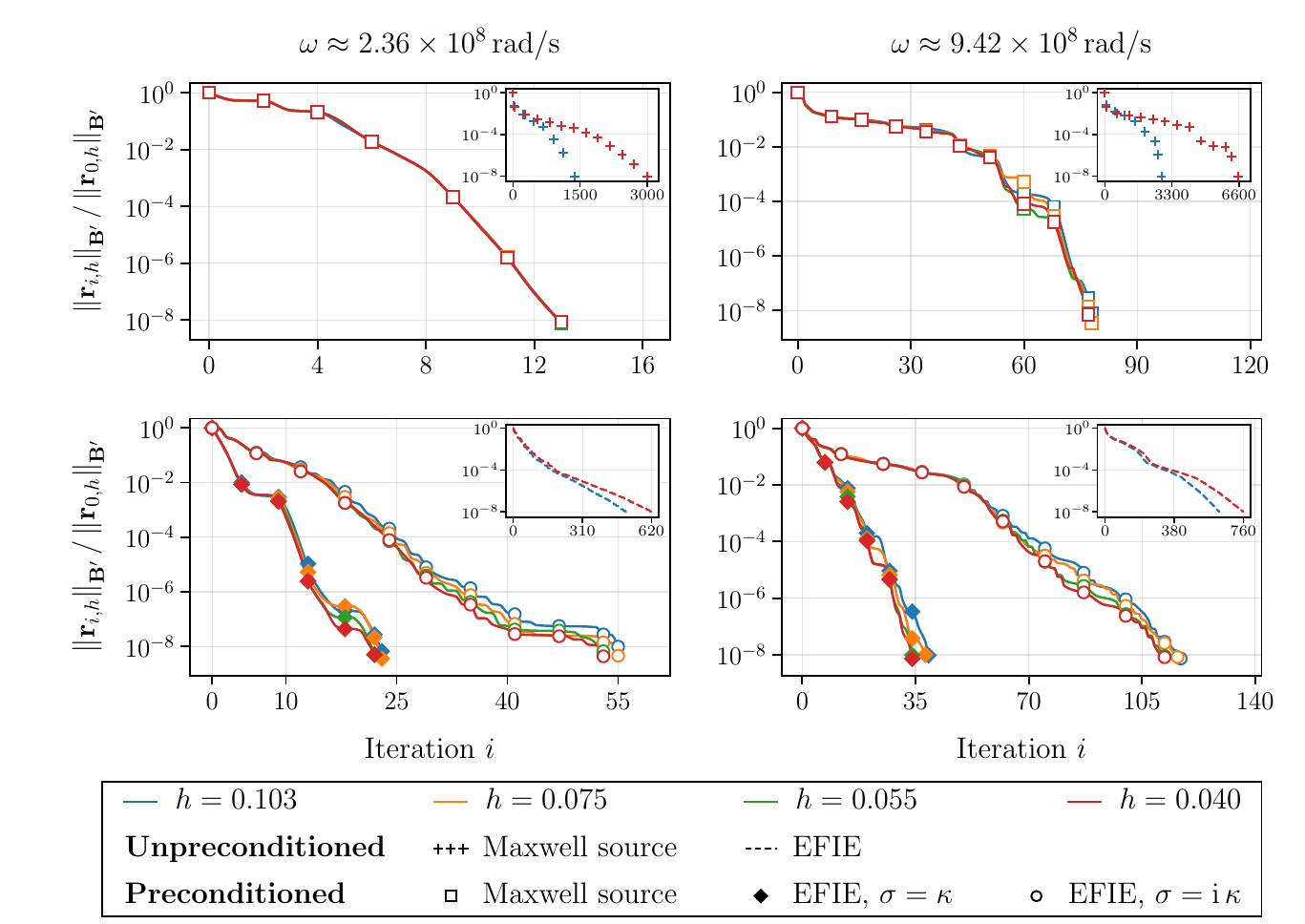}%
    \caption{(Cavity) Decay of the relative residual norm of weighted GMRES applied with and without preconditioning to the systems arising from the Maxwell source problem and the EFIE, for angular frequencies $\om \approx 2.36\times 10^8\ \mathrm{rad}/\mathrm{s}$ and $\om \approx 9.42\times 10^8\ \mathrm{rad}/\mathrm{s}$.}
    \label{fig: convergence history for cavity}
\end{figure}

\Cref{fig: convergence history for cavity} shows that preconditioning substantially accelerates the decay of the relative residual norm of weighted GMRES. At each fixed $\omega$, the curves corresponding to different mesh sizes nearly coincide in all three preconditioned cases, consistent with \Cref{cor: gmres convergence matrix level}. For the preconditioned system arising from the Maxwell source problem, the increasingly rapid decay of the relative residual norm also agrees with $M_\ast = 0$ in \Cref{cor: results for maxwell source}. \Cref{tab: iteration counts for cavity} further shows that the numbers of iterations required by weighted and Euclidean GMRES either remain constant or vary only slightly as $h$ decreases, consistent with \Cref{rem: bounded iteration number} and \Cref{cor: euclidean gmres: b}. Although the latter bound involves the Euclidean condition number of the Gram matrix, which is $\mathcal{O}\paren{h^{-2}}$ in this case, the difference between the two numbers of iterations is at most one for all considered $h$.

For preconditioned systems arising from the EFIE, both weighted and Euclidean GMRES require fewer iterations when the preconditioner uses $\sigma=\kappa$ than when it uses $\sigma=\operatorname{i}\kappa$. A further observation, common to all three preconditioned cases, is that the numbers of iterations required by both GMRES variants differ appreciably between the two angular frequencies, suggesting a dependence on the wavenumber $\kappa$. In the literature, wavenumber-explicit convergence estimates for the two GMRES variants remain a topic of ongoing research. We refer to \cite{GMS2019} for related results on Euclidean GMRES applied to the systems arising from second-kind combined field integral equations.

\begin{table}[htbp]
\centering
\caption{(Cavity) Numbers of iterations required by weighted and Euclidean GMRES applied to the preconditioned systems arising from the Maxwell source problem and the EFIE over a range of mesh sizes, for angular frequencies $\om \approx 2.36\times 10^8\ \mathrm{rad}/\mathrm{s}$ and $\om \approx 9.42\times 10^8\ \mathrm{rad}/\mathrm{s}$.}
\label{tab: iteration counts for cavity}

\setlength{\tabcolsep}{4pt}
\renewcommand{\arraystretch}{1.05}
\sisetup{
    group-digits = integer,
    group-separator = {\,},
    group-minimum-digits = 4
}

\begin{adjustbox}{max width=\textwidth}
\begin{tabular}{
    c
    S[table-format=6.0, table-number-alignment=right]
    S[table-format=3.0]
    S[table-format=3.0]
    S[table-format=5.0, table-number-alignment=right]
    S[table-format=3.0]
    S[table-format=3.0]
    S[table-format=3.0]
    S[table-format=3.0]
}
\toprule

\multirow{3}{*}[-5.5pt]{Mesh size $h$}
& \multicolumn{3}{c}{Preconditioned Maxwell source}
& \multicolumn{5}{c}{Preconditioned EFIE} \\

\cmidrule(lr){2-4}
\cmidrule(lr){5-9}

& \multicolumn{1}{c}{\multirow{2}{*}{dof}}
& \multicolumn{1}{c}{\multirow{2}{*}{weighted}}
& \multicolumn{1}{c}{\multirow{2}{*}{Euclidean}}
& \multicolumn{1}{c}{\multirow{2}{*}{dof}}
& \multicolumn{2}{c}{$\sigma=\kappa$ in \eqref{eq: S in EFIE}}
& \multicolumn{2}{c}{$\sigma=\operatorname{i}\kappa$ in \eqref{eq: S in EFIE}} \\

\cmidrule(lr){6-7}
\cmidrule(lr){8-9}

& & & &
& \multicolumn{1}{c}{weighted}
& \multicolumn{1}{c}{Euclidean}
& \multicolumn{1}{c}{weighted}
& \multicolumn{1}{c}{Euclidean} \\

\midrule
\multicolumn{9}{c}{$\om \approx 2.36\times 10^8\ \mathrm{rad}/\mathrm{s}$} \\
\addlinespace[2pt]

$0.120$ & 11584  & 13 & 13 & 8184  & 23 & 24 & 55 & 54 \\
$0.103$ & 19736  & 13 & 13 & 11124 & 23 & 24 & 55 & 56 \\
$0.088$ & 29822  & 13 & 13 & 15063 & 23 & 24 & 56 & 56 \\
$0.075$ & 46479  & 13 & 13 & 18840 & 23 & 23 & 55 & 54 \\
$0.064$ & 71702  & 13 & 13 & 23931 & 22 & 23 & 52 & 52 \\
$0.055$ & 115599 & 13 & 13 & 30909 & 22 & 23 & 53 & 53 \\
$0.047$ & 179142 & 13 & 13 & 40509 & 22 & 23 & 53 & 53 \\
$0.040$ & 292045 & 13 & 13 & 54351 & 22 & 22 & 53 & 52 \\

\midrule
\multicolumn{9}{c}{$\om \approx 9.42\times 10^8\ \mathrm{rad}/\mathrm{s}$} \\
\addlinespace[2pt]

$0.120$ & 11584  & 83 & 82 & 8184  & 40 & 40 & 117 & 117 \\
$0.103$ & 19736  & 78 & 78 & 11124 & 39 & 40 & 117 & 117 \\
$0.088$ & 29822  & 78 & 77 & 15063 & 39 & 39 & 117 & 116 \\
$0.075$ & 46479  & 78 & 77 & 18840 & 38 & 39 & 116 & 116 \\
$0.064$ & 71702  & 77 & 77 & 23931 & 36 & 37 & 112 & 111 \\
$0.055$ & 115599 & 77 & 77 & 30909 & 34 & 35 & 112 & 111 \\
$0.047$ & 179142 & 77 & 77 & 40509 & 34 & 35 & 113 & 113 \\
$0.040$ & 292045 & 77 & 77 & 54351 & 34 & 35 & 112 & 111 \\

\bottomrule
\end{tabular}
\end{adjustbox}
\end{table}

\subsection{Star-based pyramid}
\label{subsec: Star-based pyramid}

Consider two variants of the star-based pyramid used by Le and Cools in \cite[Sect. 7.2]{LC2024}. Both pyramids have their bases in the plane $x_3=0$, with apices on the $x_3$-axis at a height of $0.5\ \mathrm{m}$. The bases are formed by alternately joining $4$ or $16$ equally spaced points on each of the two concentric circles of radii $0.3\ \mathrm{m}$ and $1\ \mathrm{m}$; see \Cref{fig: meshes} (middle and right). The resulting geometries hence define non-convex polyhedra with reentrant corners and reentrant edges. For the EFIE, we choose the incident wave
$$
\bm{e}^{\mathrm{inc}} \paren{\xb} = \bm{e}_{1}\operatorname{exp}\paren{-\operatorname{i}\kappa\, x_3} \qqq \forall \xb = \paren{x_1, x_2, x_3}^\top\in \R^3,
$$
where $\bm{e}_{1}$ is the unit vector in the $x_1$-direction. Finally, choose $\om \approx 3.77\times 10^7\ \mathrm{rad}/\mathrm{s}$.

\begin{figure}[htbp]
    \centering
    \includegraphics[width=\linewidth]{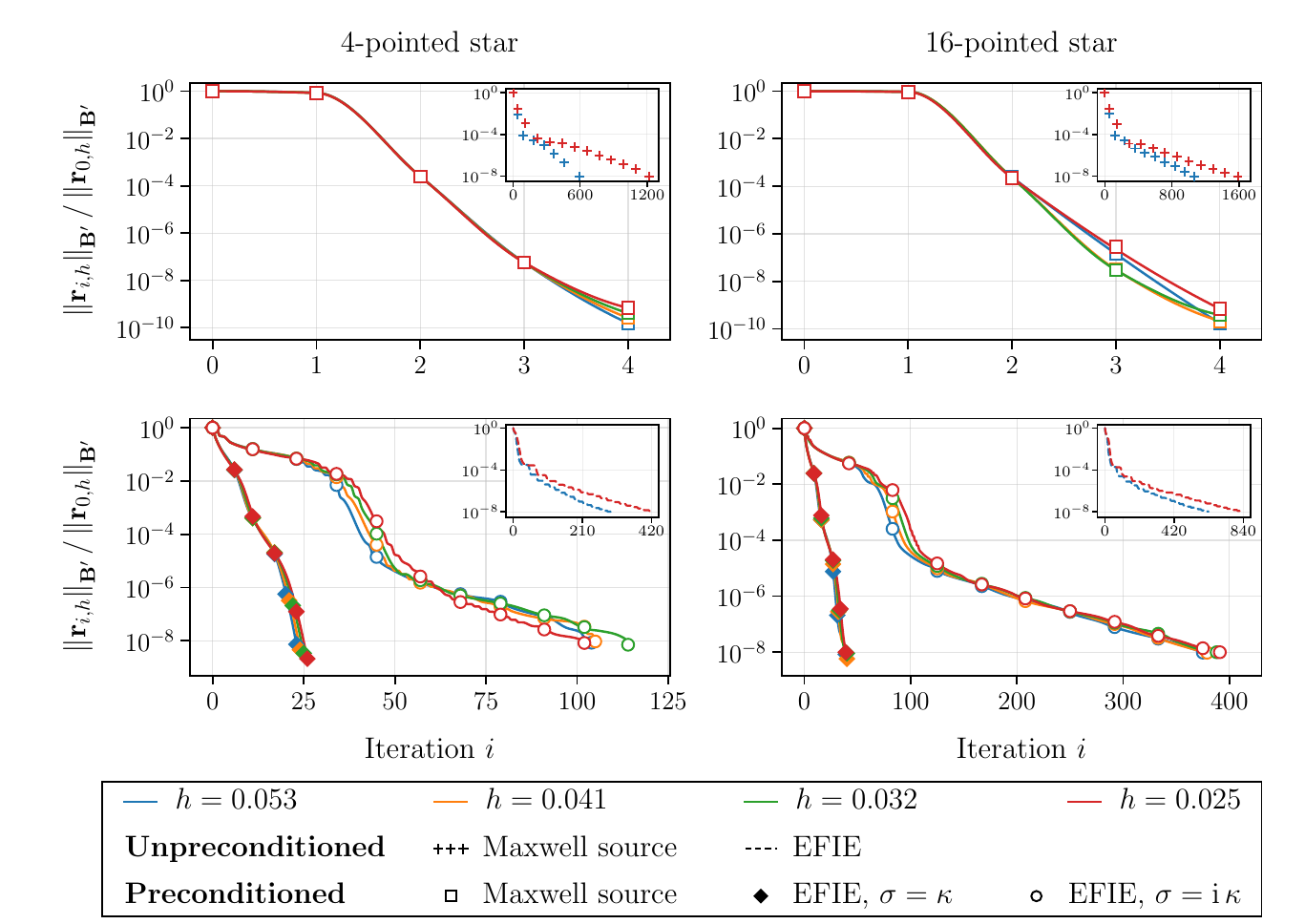}%
    \caption{(Star-based pyramid) Decay of the relative residual norm of weighted GMRES applied with and without preconditioning to the systems arising from the Maxwell source problem and the EFIE, for the two pyramids with $4$-pointed and $16$-pointed star-shaped bases.}
    \label{fig: convergence history for pyramid}
\end{figure}

In all three preconditioned cases shown in \Cref{fig: convergence history for pyramid}, the relative residual norm of weighted GMRES decays along almost overlapping curves for the four mesh sizes considered on each pyramid, consistent with \Cref{cor: gmres convergence matrix level}. \Cref{tab: iteration counts for pyramid} further reports the numbers of iterations required by weighted and Euclidean GMRES as $h$ decreases. For the preconditioned system arising from the Maxwell source problem, the two methods require only $4$ and $3$ iterations, respectively, at all mesh sizes and on both pyramids. For that arising from the EFIE, both GMRES variants require more iterations on the pyramid whose base is a $16$-pointed star. The increase is considerably larger when the preconditioner uses $\sigma=\operatorname{i}\kappa$ rather than $\sigma=\kappa$. Altogether, the observed numbers of iterations are compatible with \Cref{rem: bounded iteration number} for weighted GMRES, while again provide evidence complementing \Cref{cor: euclidean gmres: b} for Euclidean GMRES. 

The differences in numbers of iterations between the two pyramids suggest that the influence of geometry on convergence may depend on the problem and the choice of preconditioner. Quantifying this influence for the two Maxwell problems remains an open question. In a related setting, geometry of the domain was recently quantified in convergence estimates for weighted GMRES applied to preconditioned systems arising from convection-diffusion equations \cite{FKLR2026}.

\begin{table}[htbp]
\centering
\caption{(Star-based pyramid) Numbers of iterations required by weighted and Euclidean GMRES applied to the preconditioned systems arising from the Maxwell source problem and the EFIE over a range of mesh sizes, for two pyramids with $4$-pointed and $16$-pointed star-shaped bases.}
\label{tab: iteration counts for pyramid}

\setlength{\tabcolsep}{4pt}
\renewcommand{\arraystretch}{1.05}
\sisetup{
    group-digits = integer,
    group-separator = {\,},
    group-minimum-digits = 4
}

\begin{adjustbox}{max width=\textwidth}
\begin{tabular}{
    c
    S[table-format=6.0, table-number-alignment=right]
    S[table-format=3.0]
    S[table-format=3.0]
    S[table-format=5.0, table-number-alignment=right]
    S[table-format=3.0]
    S[table-format=3.0]
    S[table-format=3.0]
    S[table-format=3.0]
}
\toprule

\multirow{3}{*}[-5.5pt]{Mesh size $h$}
& \multicolumn{3}{c}{Preconditioned Maxwell source}
& \multicolumn{5}{c}{Preconditioned EFIE} \\

\cmidrule(lr){2-4}
\cmidrule(lr){5-9}

& \multicolumn{1}{c}{\multirow{2}{*}{dof}}
& \multicolumn{1}{c}{\multirow{2}{*}{weighted}}
& \multicolumn{1}{c}{\multirow{2}{*}{Euclidean}}
& \multicolumn{1}{c}{\multirow{2}{*}{dof}}
& \multicolumn{2}{c}{$\sigma=\kappa$ in \eqref{eq: S in EFIE}}
& \multicolumn{2}{c}{$\sigma=\operatorname{i}\kappa$ in \eqref{eq: S in EFIE}} \\

\cmidrule(lr){6-7}
\cmidrule(lr){8-9}

& & & &
& \multicolumn{1}{c}{weighted}
& \multicolumn{1}{c}{Euclidean}
& \multicolumn{1}{c}{weighted}
& \multicolumn{1}{c}{Euclidean} \\

\midrule
\multicolumn{9}{c}{$4$-pointed star} \\
\addlinespace[2pt]

$0.060$ & 3144  & 4 & 3 & 2931  & 23 & 23 & 103 & 96  \\
$0.053$ & 4767  & 4 & 3 & 3831  & 23 & 23 & 104 & 97  \\
$0.047$ & 6918  & 4 & 3 & 4746  & 24 & 23 & 98  & 87  \\
$0.041$ & 9934  & 4 & 3 & 6033  & 24 & 24 & 105 & 101 \\
$0.036$ & 14759 & 4 & 3 & 7701  & 24 & 24 & 108 & 103 \\
$0.032$ & 20720 & 4 & 3 & 9729  & 25 & 24 & 114 & 106 \\
$0.028$ & 29242 & 4 & 3 & 12240 & 25 & 25 & 118 & 115 \\
$0.025$ & 42982 & 4 & 3 & 15597 & 26 & 25 & 102 & 92  \\

\midrule
\multicolumn{9}{c}{$16$-pointed star} \\
\addlinespace[2pt]

$0.060$ & 4847  & 4 & 3 & 7806  & 38 & 41 & 356 & 325 \\
$0.053$ & 7197  & 4 & 3 & 10422 & 39 & 42 & 375 & 342 \\
$0.047$ & 9117  & 4 & 3 & 12213 & 39 & 43 & 389 & 350 \\
$0.041$ & 13092 & 4 & 3 & 16104 & 40 & 43 & 379 & 349 \\
$0.036$ & 18294 & 4 & 3 & 19821 & 41 & 44 & 407 & 378 \\
$0.032$ & 25019 & 4 & 3 & 25086 & 40 & 44 & 388 & 349 \\
$0.028$ & 33092 & 4 & 3 & 30867 & 41 & 41 & 385 & 349 \\
$0.025$ & 48968 & 4 & 3 & 39921 & 39 & 42 & 391 & 355 \\

\bottomrule
\end{tabular}
\end{adjustbox}
\end{table}

Motivated by the EFIE results, we further examine the influence of geometry using spherical wedges (also called ungulas) with different dihedral angles.

\subsection{Spherical wedge}
\label{subsec: Spherical wedge}

\begin{figure}[!htp]
    \centering
    \includegraphics[
        trim={0.28cm 5.39cm 6.34cm 8.70cm},
        clip,
        height=0.18\linewidth
    ]{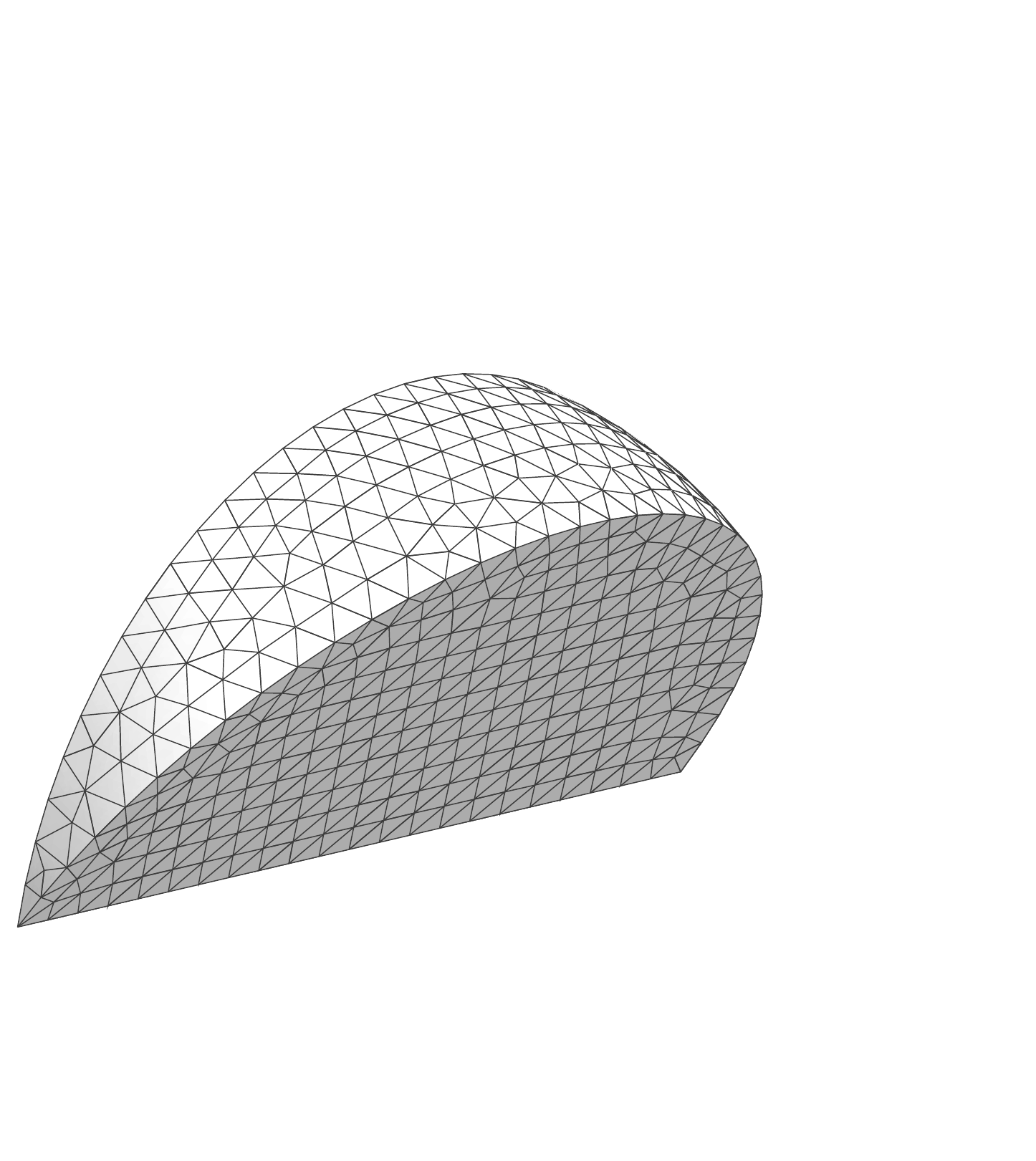}%
    \hspace{1.5cm}%
    \includegraphics[
        trim={0.08cm 5.47cm 6.53cm 10.62cm},
        clip,
        height=0.155\linewidth
    ]{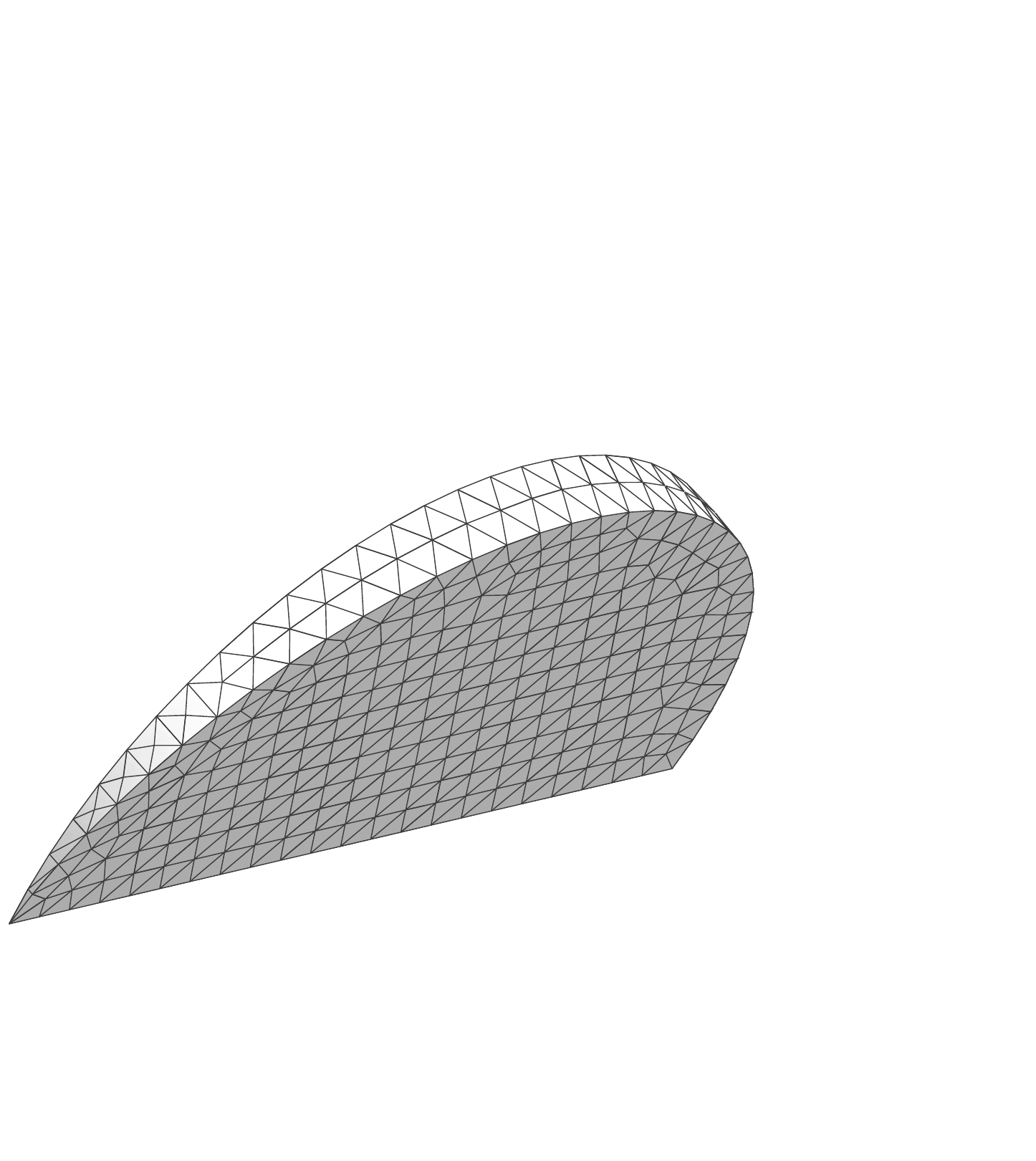}
    \caption{Surface triangulations of the spherical wedges with dihedral angles of approximately $30.14^\circ$ (left) and $9.48^\circ$ (right). The viewpoints are chosen for clarity.}
    \label{fig: meshes spherical wedges}
\end{figure}

Consider two spherical wedges formed by rotating a half-disk of radius $1\ \mathrm{m}$ about its diameter along the $x_1$-axis. Starting from the half-plane $x_3=0$ with $x_2\ge 0$, the disk is swept towards negative $x_3$ through dihedral angles of approximately $30.14^\circ$ and $9.48^\circ$; see \Cref{fig: meshes spherical wedges}. These angles coincide with the interior angles at the outer vertices of the $4$-pointed and $16$-pointed star-shaped bases of the two pyramids, respectively. We restrict attention to preconditioned systems arising from the EFIE, using the same $\omega$ and incident wave as in \Cref{subsec: Star-based pyramid}.

\Cref{tab: iteration counts for spherical wedges} shows that, as the dihedral angle decreases from approximately $30.14^\circ$ to $9.48^\circ$, the numbers of iterations required by both weighted and Euclidean GMRES increase by a factor of about $2.8$ when $\sigma=\operatorname{i}\kappa$, compared with about $1.8$ when $\sigma=\kappa$. Combining with the results in \Cref{subsec: Star-based pyramid}, we believe that sharp angles may be among the geometric factors influencing the number of iterations, particularly when the preconditioner uses $\sigma=\operatorname{i}\kappa$.  

\begin{table}[htbp]
\centering
\caption{(Spherical wedge) Numbers of iterations required by weighted and Euclidean GMRES applied to the preconditioned systems arising from the EFIE over a range of mesh sizes, for two spherical wedges with dihedral angles of approximately $30.14^\circ$ and $9.48^\circ$.}
\label{tab: iteration counts for spherical wedges}

\begingroup
\footnotesize
\setlength{\tabcolsep}{4pt}
\renewcommand{\arraystretch}{1.05}
\sisetup{
    group-digits = integer,
    group-separator = {\,},
    group-minimum-digits = 4
}
\begin{adjustbox}{max width=\textwidth}
\begin{tabular}{
    S[table-format=1.3]
    S[table-format=6.0]
    S[table-format=3.0]
    S[table-format=3.0]
    S[table-format=3.0]
    S[table-format=3.0]
}
\toprule
\multicolumn{1}{c}{\multirow{3}{*}[-5.5pt]{Mesh size $h$}}
& \multicolumn{5}{c}{Preconditioned EFIE} \\
\cmidrule(lr){2-6}
& \multicolumn{1}{c}{\multirow{2}{*}{dof}}
& \multicolumn{2}{c}{$\sigma=\kappa$ in \eqref{eq: S in EFIE}}
& \multicolumn{2}{c}{$\sigma=\operatorname{i}\kappa$ in \eqref{eq: S in EFIE}} \\
\cmidrule(lr){3-4}\cmidrule(lr){5-6}
& & \multicolumn{1}{c}{weighted} & \multicolumn{1}{c}{Euclidean}
    & \multicolumn{1}{c}{weighted} & \multicolumn{1}{c}{Euclidean} \\
\midrule
\multicolumn{6}{c}{Dihedral angle $\approx30.14^\circ$} \\
\addlinespace[2pt]
0.028 & 19470 & 19 & 19 & 74 & 71 \\
0.024 & 26622 & 19 & 20 & 75 & 72 \\
0.020 & 36474 & 19 & 20 & 76 & 73 \\
0.017 & 49698 & 19 & 20 & 78 & 74 \\
0.015 & 68103 & 19 & 20 & 78 & 74 \\
0.013 & 92937 & 19 & 20 & 76 & 72 \\
0.011 & 127416 & 19 & 20 & 80 & 76 \\
\midrule
\multicolumn{6}{c}{Dihedral angle $\approx9.48^\circ$} \\
\addlinespace[2pt]
0.028 & 16143 & 33 & 34 & 208 & 197 \\
0.024 & 22029 & 33 & 34 & 209 & 199 \\
0.020 & 30171 & 34 & 36 & 210 & 200 \\
0.017 & 41094 & 34 & 35 & 220 & 207 \\
0.015 & 56277 & 34 & 35 & 222 & 210 \\
0.013 & 76866 & 34 & 35 & 223 & 212 \\
0.011 & 105285 & 34 & 36 & 226 & 214 \\
\bottomrule
\end{tabular}
\end{adjustbox}
\endgroup
\end{table}

\section{Conclusions}
\label{sec: Conclusions}

For a weakly $T$-coercive operator, the squared preconditioned operator can be an invertible compact perturbation of a coercive operator, although the preconditioned operator itself need not be. Blechta's result \cite{Blechta2021} then applies, leading to a 2-step Q-linear or 2-step Q-superlinear convergence estimate for GMRES applied to the preconditioned problem. At the discrete level, sufficient conditions for a mesh-independent convergence estimate for GMRES applied to the preconditioned discrete problem are satisfied when \Cref{ass: B,ass: V,ass: T,ass: P} hold and $A$ is injective. At the algebraic level, corresponding bounds for weighted and Euclidean GMRES are obtained. For operator preconditioning \cite{Hiptmair2006}, \Cref{ass: B,ass: V,ass: T,ass: P,ass: W,ass: DS} are consolidated in \Cref{ass: OP}, involving compactness of certain operators, approximating and gap properties, and uniform inf-sup stability of relevant sesquilinear forms. We analyze the canonical preconditioner and two variants of the Calder{\' o}n preconditioner for the systems arising from the Maxwell source problem and the EFIE, respectively. Our results complement the known uniform bound on the spectral condition number of the preconditioned matrix.

In general, however, \Cref{theo: gmres convergence discrete level} and its corollaries do not give $M_\ast$ or an upper bound on the number of iterations in computable form. The estimates also do not explicitly depend on the wavenumber $\kappa$ or the regularity of the coefficients, as in \cite{GMS2019, MGSS2022} and \cite{CK2024}, respectively. Sharper bounds may follow from alternative choices of $F$ in \Cref{lem: M(H^2)<1} and $F_h$ in \Cref{lem: M(F) < 1}, with appropriately adapted assumptions, that reduce $M_F$ and $M_\ast$ while preserving \eqref{eq: requirment on F} and \eqref{eq: sup norm L_h^-2}--\eqref{eq: final term before proving}. A further question is whether \Cref{ass: B} can be relaxed to allow $B$ to split into a coercive Hermitian part and a non-compact skew-Hermitian part. Such a relaxation potentially extends the theory to operator preconditioning for systems arising from other Maxwell problems, such as the Costabel FEM-BEM coupling \cite{Hiptmair2003}, the Poggio--Miller--Chang--Harrington--Wu--Tsai formulation for a single homogeneous scatterer \cite{BHVS2003}, and the global multi-trace formulation \cite{CH2012}. Another direction is to investigate whether \Cref{ass: P7} can be relaxed while preserving \eqref{eq: sup norm L_h^-2}--\eqref{eq: final term before proving}.

\section*{Disclosure of AI assistance}

We began with operator preconditioning for the EFIE, choosing to build on Blechta's result \cite{Blechta2021} and the discrete analysis of Axelsson et al. \cite{AKM2018, AKM2023}. We used ChatGPT 5.2, 5.4, and 5.5 as tools to explore various strategies for applying this approach to $P_h = D^{-1}_hS_hD_h^{-t}$. To address difficulties in our chosen strategy, we drew on its knowledge of the literature and mathematical derivations involving the $D$-adjoint of $T$ \cite{Goldstein1994} and generalized Ritz operators. We then extended the theory beyond operator preconditioning. ChatGPT 5.6 and 6 assisted with the construction of one counterexample (\Cref{ex: counter example for spectral condition number in OP}) and with manuscript editing and revision. We developed and rigorously verified the final proofs, taking full responsibility for the mathematical content, exposition, and references.

\appendix

\section{Generalized Ritz operators and their adjoints}
\label{sec: Generalized Ritz operators and their adjoints}
Let $Y,Z$ be complex Hilbert spaces and $Y_h\subset Y, Z_h\subset Z$ be finite-dimensional subspaces equipped with the inherited norms. Assume that $\operatorname{dim} Y_h = \operatorname{dim} Z_h$. Consider $\mathcal{A}\in \LL\paren{Y,Z^\prime}$ and $\mathcal{A}_h\in \LL\paren{Y_h, Z_h^\prime}$. For any $h\in \mathcal{H}_\ast$ and any $y\in Y$, let $\mathcal{R}_{\mathcal{A}}\, y$ denote the unique element of $Y_h$, if it exists, such that
\begin{equation}
    \label{eq: defition of R_h}
    \inprod{\mathcal{A}_h \mathcal{R}_{\mathcal{A}}\, y}{z_h}_{Z_h^\prime, Z_h} = \inprod{\mathcal{A}\, y}{z_h}_{Z^\prime, Z} \qqq \forall z_h\in Z_h.
\end{equation}
When $Y=Z$, $Y_h=Z_h$, and $\mathcal{A}_h = \mathcal{G}_h\paren{\mathcal{A}}$, this is the well-known Ritz projection. We now present the results needed in \Cref{sec: Discretization and mesh-independent convergence estimates,sec: Operator preconditioning}.

\begin{lemma}
    \label{lem: basic properties of Rh}
    Assume that $\mathcal{A}_h$ is an isomorphism for all $h\in \mathcal{H}_\ast$. Then,
    \begin{enumerate}[label=(\alph*), ref=\thelemma(\alph*)]
        \item \label[lemma]{lem: basic properties of Rh: a}
        For any $h\in \mathcal{H}_\ast$, Problem \eqref{eq: defition of R_h} is well-posed. Thus, $\mathcal{R}_{\mathcal{A}}\in \LL\paren{Y, Y_h}$ is well-defined. Moreover, $\mathcal{R}_{\mathcal{A}} = \mathcal{A}_h^{-1}\iota_{Z_h}^{\, t}\mathcal{A}$.
        \item \label[lemma]{lem: basic properties of Rh: b}
        Furthermore, if the sesquilinear form induced by $\mathcal{A}_h$ is uniformly inf-sup stable for all $h\in \mathcal{H}_\ast$, then $\mathcal{R}_{\mathcal{A}}$ is uniformly bounded for all $h\in \mathcal{H}_\ast$.
        \item \label[lemma]{lem: basic properties of Rh: c}
        $\mathcal{R}_{\mathcal{A}}$ is a projection onto $Y_h$ for all $h\in \mathcal{H}_\ast$ if and only if $\mathcal{A}_h = \mathcal{G}_h\paren{\mathcal{A}}$. 
    \end{enumerate}
\end{lemma}

\begin{lemma}
    \label{lem: R_h to I}
    Assume that $\inf_{y_h\in Y_h} \norm{y_h - y}_Y \to 0$ as $h\to 0$ for all $y \in Y$, the sesquilinear form induced by $\mathcal{A}_h$ is uniformly inf-sup stable for all $h\in \mathcal{H}_\ast$, and whenever $\norm{y_h-y}_Y\to 0$ as $h\to 0$ for some $y\in Y$, one has
    $$
    \lim_{h\to 0}\norm{\mathcal{A}_h\, y_h - \iota_{Z_h}^{\, t}\mathcal{A}\, y_h}_{Z_h^\prime} = 0.
    $$
    Then, $\iota_{Y_h}\mathcal{R}_{\mathcal{A}}\to I_{Y}$ strongly as $h\to 0$.
\end{lemma}

\begin{proof}
    Consider $y\in Y$. Due to the uniform inf-sup stability of the sesquilinear form induced by $\mathcal{A}_h$ and the Strang lemma \cite[Lem. 27.12]{EG2021}, we have
    $$
    \norm{\paren{\iota_{Y_h}\mathcal{R}_{\mathcal{A}} - I_{Y}} y}_Y \le C\paren{\norm{y_h-y}_Y + \norm{\mathcal{A}_h\, y_h - \iota_{Z_h}^{\, t}\mathcal{A}\, y_h}_{Z_h^\prime}} \qqq \forall y_h\in Y_h.
    $$
    On the other hand, for any $\epsilon_h>0$, it is clear that there exists $y_h\in Y_h$ such that
    $$
    \norm{y_h-y}_Y \le \inf_{x_h\in Y_h} \norm{x_h-y}_Y + \epsilon_h.
    $$
    Let $h\to 0$. By choosing the sequence $\left\{\epsilon_h\right\}_{h\in \mathcal{H}_\ast}$ such that $\epsilon_h\to 0$, the condition $\inf_{x_h\in Y_h} \norm{x_h-y}_Y\to 0$ gives $\norm{y_h-y}_Y\to 0$. Together with the last hypothesis, this implies $\norm{\paren{\iota_{Y_h}\mathcal{R}_{\mathcal{A}} - I_{Y}} y}_Y\to 0$.
\end{proof}

We next identify the (Banach) adjoint of $\mathcal{R}_{\mathcal{A}}$ and the (Hilbert) adjoint of $\iota_{Y_h}\mathcal{R}_{\mathcal{A}}$. For $y_h^\prime\in Y_h^\prime$, let $z_h\paren{y_h^\prime}\in Z_h$ be the solution of the problem
\begin{equation}
    \label{eq: equation for banach adjoint Rh}
    \inprod{\mathcal{A}_h^{\, t}\, z_h\paren{y_h^\prime}}{x_h}_{Y_h^\prime, Y_h} = \inprod{y_h^\prime}{x_h}_{Y_h^\prime, Y_h} \qqq \forall x_h\in Y_h.
\end{equation}
For $y\in Y$, denote by $\tilde{z}_h\paren{y}\in Z_h$ the solution of the problem
\begin{equation}
    \label{eq: equation for hilbert adjoint Rh}
    \inprod{\mathcal{A}_h^{\, t}\, \tilde{z}_h\paren{y}}{x_h}_{Y_h^\prime, Y_h} = \paren{y, x_h}_Y \qqq \forall x_h\in Y_h.
\end{equation}
If $\mathcal{A}_h$ is an isomorphism for all $h\in \mathcal{H}_\ast$, then so is $\mathcal{A}_h^{\, t}$. Hence both problems are well-posed for all $h\in \mathcal{H}_\ast$ \cite[Thm. 26.6]{EG2021}. We have the following lemma:

\begin{lemma}
    \label{lem: banach and hilbert adjoint of Rh}
    Assume that $\mathcal{A}_h$ is an isomorphism for all $h\in \mathcal{H}_\ast$. Then, for any $h\in \mathcal{H}_\ast$, we have
    \begin{enumerate}[label=(\alph*), ref=\thelemma(\alph*)]
        \item \label[lemma]{lem: banach and hilbert adjoint of Rh: a}
        $\mathcal{R}_{\mathcal{A}}^{\, t}\, y_h^\prime = \mathcal{A}^{\, t}\, z_h\paren{y_h^\prime}$ for all $y_h^\prime\in Y_h^\prime$.
        \item \label[lemma]{lem: banach and hilbert adjoint of Rh: b}
        $\paren{\iota_{Y_h}\mathcal{R}_{\mathcal{A}}}^\ast y = \mathrm{R}_Y^{-1}\mathcal{A}^{\, t}\, \tilde{z}_h\paren{y}$ for all $y\in Y$.
    \end{enumerate}
\end{lemma}

\begin{proof}
    \firstproofpart[proof: banach and hilbert adjoint of Rh: a]
    Fix $y\in Y$ and $y_h^\prime\in Y_h^\prime$. By using \eqref{eq: equation for banach adjoint Rh} with $x_h=\mathcal{R}_{\mathcal{A}}\, y$ and then \eqref{eq: defition of R_h} with $z_h = z_h\paren{y_h^\prime}$, we obtain
    \begin{align*}
        \inprod{\mathcal{R}_{\mathcal{A}}^{\, t}\, y_h^\prime}{y}_{Y^\prime, Y} = \inprod{y_h^\prime}{\mathcal{R}_{\mathcal{A}}\, y}_{Y_h^\prime, Y_h} &= \inprod{\mathcal{A}_h^{\, t}\, z_h\paren{y_h^\prime}}{\mathcal{R}_{\mathcal{A}}\, y}_{Y_h^\prime, Y_h}\\
        &= \overline{\inprod{\mathcal{A}_h \mathcal{R}_{\mathcal{A}}\, y}{z_h\paren{y_h^\prime}}_{Z_h^\prime, Z_h}}\\
        &= \overline{\inprod{\mathcal{A}\, y}{z_h\paren{y_h^\prime}}_{Z^\prime, Z}}\\
        &= \inprod{\mathcal{A}^{\, t} z_h\paren{y_h^\prime}}{y}_{Y^\prime, Y}.
    \end{align*}
    By varying $y$ over $Y$ and $y_h^\prime$ over $Y_h^\prime$, we obtain the first assertion.
    \nextproofpart[proof: banach and hilbert adjoint of Rh: b]
    From \eqref{eq: relation between two adjoints}, we have $\paren{\iota_{Y_h}\mathcal{R}_{\mathcal{A}}}^\ast = \mathrm{R}_Y^{-1} \mathcal{R}_{\mathcal{A}}^{\, t} \iota_{Y_h}^{\, t} \mathrm{R}_Y$. Now, fix $y\in Y$ and put $y_h^\prime = \iota_{Y_h}^{\, t} \mathrm{R}_Y y \in Y_h^\prime$. The first assertion then gives
    \begin{equation}
        \label{eq: banach and hilbert adjoint of Rh 1}
        \paren{\iota_{Y_h}\mathcal{R}_{\mathcal{A}}}^\ast y = \mathrm{R}_Y^{-1} \mathcal{A}^{\, t}\, z_h\paren{y_h^\prime}.
    \end{equation}
    It remains to determine $z_h\paren{y_h^\prime}$. Using \eqref{eq: equation for banach adjoint Rh} with $y_h^\prime = \iota_{Y_h}^{\, t} \mathrm{R}_Y y$, we obtain
    $$
    \inprod{\mathcal{A}_h^{\, t}\, z_h\paren{y_h^\prime}}{x_h}_{Y_h^\prime, Y_h} = \inprod{\iota_{Y_h}^{\, t} \mathrm{R}_Y y}{x_h}_{Y_h^\prime, Y_h} = \inprod{\mathrm{R}_Y y}{\iota_{Y_h} x_h}_{Y^\prime, Y} = \paren{y, x_h}_Y,
    $$
    for all $x_h\in Y_h$. Therefore, $z_h\paren{y_h^\prime} = \tilde{z}_h\paren{y}$, and hence \eqref{eq: banach and hilbert adjoint of Rh 1} becomes $\paren{\iota_{Y_h}\mathcal{R}_{\mathcal{A}}}^\ast y = \mathrm{R}_Y^{-1}\mathcal{A}^{\, t}\, \tilde{z}_h\paren{y}$. The conclusion follows by varying $y$ over $Y$.
\end{proof}

Finally, we prove that $\paren{\iota_{Y_h}\mathcal{R}_{\mathcal{A}}}^\ast \to I_Y$ strongly as $h\to 0$. We need the continuous counterpart of Problem \eqref{eq: equation for hilbert adjoint Rh}: For any $y\in Y$, find $\tilde{z}\paren{y}\in Z$ such that
\begin{equation}
    \label{eq: equation for hilbert adjoint Rh convergence}
    \inprod{\mathcal{A}^{\, t}\tilde{z}\paren{y}}{x}_{Y^\prime, Y} = \paren{y, x}_Y \qqq \forall x\in Y.
\end{equation}
If $\mathcal{A}$ is an isomorphism, then so is $\mathcal{A}^{\, t}$, and hence this problem is well-posed.

\begin{lemma}
    \label{lem: R_h hilbert adjoint to I}
    Assume that $\inf_{z_h\in Z_h} \norm{z_h - z}_Z \to 0$ as $h\to 0$ for all $z \in Z$, $\mathcal{A}$ is an isomorphism, the sesquilinear form induced by $\mathcal{A}_h$ is uniformly inf-sup stable for all $h\in \mathcal{H}_\ast$, and when $\norm{z_h-z}_Z\to 0$ as $h\to 0$ for some $z\in Z$, one has
    $$
    \lim_{h\to 0}\norm{\mathcal{A}_h^{\, t}\, z_h - \iota_{Y_h}^{\, t}\mathcal{A}^{\, t} z_h}_{Y_h^\prime} = 0.
    $$
    Then, $\paren{\iota_{Y_h}\mathcal{R}_{\mathcal{A}}}^\ast\to I_{Y}$ strongly as $h\to 0$.
\end{lemma}

\begin{proof}
    Fix $y\in Y$. Observe that Problem \eqref{eq: equation for hilbert adjoint Rh convergence} is equivalent to $y = \mathrm{R}_Y^{-1}\mathcal{A}^{\, t}\, \tilde{z}\paren{y}$. Combining \Cref{lem: banach and hilbert adjoint of Rh: b} with this, we hence obtain 
    $$
    \norm{\left[\paren{\iota_{Y_h}\mathcal{R}_{\mathcal{A}}}^\ast - I_Y\right] y}_Y = \norm{\mathrm{R}_Y^{-1}\mathcal{A}^{\, t}\left[\tilde{z}_h\paren{y} - \tilde{z}\paren{y}\right]}_Y \le C\norm{\tilde{z}_h\paren{y} - \tilde{z}\paren{y}}_Z.
    $$
    On the other hand, it follows directly from \eqref{eq: equation for hilbert adjoint Rh} and \eqref{eq: equation for hilbert adjoint Rh convergence} that $\tilde{z}_h\paren{y} = \mathcal{R}_{\mathcal{A}^{\, t}}\, \tilde{z}\paren{y}$. Thus, we imply that
    $$
    \norm{\left[\paren{\iota_{Y_h}\mathcal{R}_{\mathcal{A}}}^\ast - I_Y\right] y}_Y\le C \norm{\mathcal{R}_{\mathcal{A}^{\, t}} \tilde{z}\paren{y} - \tilde{z}\paren{y}}_Z.
    $$
    The conclusion follows by varying $y$ over $Y$ and then applying \Cref{lem: R_h to I}.
\end{proof}

\bibliographystyle{aomplain}
\bibliography{references}

\end{document}